%% file: main.tex
\pdfoutput=1
\documentclass[11pt]{article}
\usepackage[T1]{fontenc}
\usepackage{lmodern}
\usepackage[margin=1in]{geometry}
\usepackage{amsmath,amssymb,amsthm}
\usepackage{enumitem}
\usepackage{booktabs}
\usepackage{graphicx}
\usepackage{tikz}
\usepackage[colorlinks=true,linkcolor=blue,urlcolor=blue,citecolor=blue,anchorcolor=blue,hypertexnames=false]{hyperref}
\numberwithin{equation}{section}
\theoremstyle{plain}
\newtheorem{lemma}{Lemma}[section]
\newtheorem{theorem}[lemma]{Theorem}
\newtheorem{proposition}[lemma]{Proposition}
\newtheorem{corollary}[lemma]{Corollary}
\newtheorem{mainthm}{Theorem}

\newtheorem*{thmK}{Construction Theorem}
\newtheorem*{thmNC}{Barrier Theorem}
\newtheorem{conjecture}{Conjecture}
\theoremstyle{definition}
\newtheorem{remark}[lemma]{Remark}

\newcommand{\R}{\mathbb{R}}
\newcommand{\Z}{\mathbb{Z}}
\newcommand{\E}{\mathbb{E}}
\renewcommand{\Pr}{\mathbb{P}}
\newcommand{\eps}{\varepsilon}
\newcommand{\ball}{\mathbb{B}}
\newcommand{\Sph}{\mathbb{S}}
\newcommand{\ind}{\mathbf{1}}
\newcommand{\ip}[2]{\langle #1,#2\rangle}
\newcommand{\norm}[1]{\lVert #1\rVert}
\newcommand{\abs}[1]{\lvert #1\rvert}
\newcommand{\bangc}{\mathfrak{b}}%
\DeclareMathOperator{\sd}{sd}%
\DeclareMathOperator{\dist}{dist}
\DeclareMathOperator{\vol}{vol}
\DeclareMathOperator{\conv}{conv}
\DeclareMathOperator{\inter}{int}
\DeclareMathOperator{\aff}{aff}
\DeclareMathOperator{\diam}{diam}
\DeclareMathOperator{\lcm}{lcm}
\DeclareMathOperator{\adj}{adj}

\newcommand{\figorbox}[2]{\includegraphics[width=#1]{#2}}

\title{Planks through points:\\ covering by spanned flats, optimal and random}
\author{Michael Werman\\[2pt]
\small School of Computer Science and Engineering, The Hebrew University of Jerusalem,\\
\small Edmond J. Safra Campus, Givat Ram, Jerusalem 9190401, Israel\\
\small Email address: \texttt{michael.werman@mail.huji.ac.il}\\
\small ORCID: \href{https://orcid.org/0000-0002-0665-967X}{0000-0002-0665-967X}}
\date{}

\begin{document}
\maketitle

\begin{abstract}
We study coverings of a body by equal neighbourhoods of the flats spanned by points in it. For hyperplanes in the unit
ball $\ball^d$, let $\lambda_d(n)$ be the least half-width for which planks centred on the hyperplanes spanned by
$d$-subsets of some $n$ points of $\ball^d$ cover $\ball^d$. Bang's plank theorem gives $\binom nd\lambda_d(n)\ge1$; we
prove $\binom nd\lambda_d(n)\ge1+\frac1{36}$ for all $n>d\ge2$. We conjecture that, as $n\to\infty$ and for simplices,
spanned hyperplanes do no better than equally many hyperplanes through the centre, the optimum of the zone theorem. For
simplices this value, $\sin(\pi/(2(d+1)))$, is an upper bound for all $d$ and exact for $d=2,3$ ($d=3$
computer-assisted, in exact arithmetic). Beating either conjectured bound by a fixed factor needs spanned hyperplanes
bounded away from the centre. A moment-curve construction gives asymptotic upper bounds via restricted additive bases of
cyclic groups; random seeds come within a factor $(2+o(1))\,d\log d$ of the conjectured value $\frac\pi2$. For $j$-flats
spanned by $n$ points, the least covering radius of any compact set with nonempty interior has order
$n^{-(j+1)/(d-j)}$. Random points do worse by a factor of exact order $(\log n)^{1/(d-j)}$: for independent points with
a continuous density on a convex body, $n^{j+1}\rho_n^{d-j}/\log n$ converges almost surely to a constant set by the
points near which the flats pass least often, which the deepest points approach; for Lipschitz densities the relative
error is $O(\log\log n/\log n)$. The constant agrees with a Poisson heuristic that treats the flats as independent, and
is explicit for the ball and for lines in a square.
\end{abstract}



\section{Introduction}\label{sec:intro}

Choose $n$ points in the unit ball $\ball^d$. How small can the largest distance from a point of the ball to the
nearest hyperplane spanned by $d$ of them be? A \emph{plank}, or \emph{slab}, is the closed region between two parallel
hyperplanes; its \emph{width} is their distance, and its \emph{half-width} is half of that. So this is a plank problem
with each plank centred on a hyperplane spanned by $d$ of the points.

\paragraph{Notation.} We write $\ball^d$ for the closed unit ball, $\Sph^{d-1}$ for the unit sphere and $\Z_N=\Z/N\Z$;
logarithms are natural. A \emph{$j$-flat} is a $j$-dimensional affine subspace. Let $P\subset\R^d$ be finite. A
$d$-subset of $P$ is \emph{independent} if it is affinely independent, and \emph{dependent} otherwise. The
\emph{spanned hyperplanes} of $P$ are the hyperplanes through its independent $d$-subsets, and $\mathcal H_P$ is the
set of them. For affine subspaces $H_1,\dots,H_k$ and compact $\Omega\subset\R^d$, the \emph{covering radius} of
$H_1,\dots,H_k$ \emph{in} $\Omega$ is $\max_{x\in\Omega}\min_i\dist(x,H_i)$; for $\Omega=\ball^d$ we call it simply
their \emph{covering radius}. For $P\subset\ball^d$, $\rho(P)$ is the covering radius of $\mathcal H_P$, with
$\rho(P)=\infty$ if $\mathcal H_P$ is empty. The maximum is attained, so $\rho(P)$ is the least $\eps$ such that
the closed slabs of half-width $\eps$ around the spanned hyperplanes cover $\ball^d$. Let
$\lambda_d(n)=\inf\{\rho(P):P\subset\ball^d,\ |P|=n\}$ and $K=\binom nd$.

\subsection{Bang's bound, pencils and two conjectures}

Planks covering a disk have total width at least its diameter (Tarski~\cite[Theorem~A]{Tarski}, with Moese's
proof~\cite{Moese}). Planks covering a convex body have total width at least its minimal width, the least distance
between two parallel supporting hyperplanes, which is $2$ for $\ball^d$ (Bang~\cite{Bang50,Bang}). See~\cite{Ball} for
relative widths in symmetric bodies, and the survey~\cite{Verreault}. So closed slabs of half-width $\eps$ around $k$
hyperplanes cover $\ball^d$ only if $\eps\ge1/k$, and $\eps=1/k$ suffices for $k$ parallel, equally spaced slabs.
Since at most $K$ hyperplanes are spanned, $K\lambda_d(n)\ge1$; we call this \emph{Bang's bound}. For large $n$ we
state bounds on $\lambda_d(n)$ as bounds on $K\lambda_d(n)$; for simplices, $n=d+1$, we bound $\lambda_d(d+1)$ itself.

Unless the points lie in a hyperplane, some two spanned hyperplanes meet: replacing one of $d$ independent points by a
point off their hyperplane gives a spanned hyperplane meeting theirs. So spanned hyperplanes are never all
parallel, unlike the equally spaced slabs that attain equality in Bang's plank theorem; this alone does not give
$K\lambda_d(n)>1$, since $\lambda_d(n)$ is an infimum and points may merge in the limit. A hyperplane, or a slab, is \emph{central} if it, or its middle hyperplane,
passes through the centre. The natural alternative to parallel slabs is a \emph{pencil}: central hyperplanes through a
common $(d-2)$-flat (for $d=2$, lines through the centre). A pencil of $k$ hyperplanes is \emph{regular} if
consecutive ones meet at angle $\pi/k$. Since $\dist(tx,H)=t\dist(x,H)$ for $t\ge0$ and central $H$, central slabs
cover $\ball^d$ if and only if they cover the sphere. A \emph{zone} is the part of the sphere between two parallel
hyperplanes symmetric about the centre; a central slab of half-width $\eps$ meets the sphere in a zone of angular width
$2\arcsin\eps$. Zones covering the sphere have total angular width at least $\pi$: this is Fejes T\'oth's zone
conjecture~\cite{FT}, proved by Jiang and Polyanskii~\cite[Theorem~1]{JP}, which we call the \emph{zone theorem} (for
equal zones see also~\cite{OM,Zhao}). So $k$ central hyperplanes have covering radius at least $\sin(\pi/(2k))$,
attained by the regular pencil. Since $k\sin(\pi/(2k))\to\frac\pi2$, this is asymptotically a factor $\frac\pi2$ worse
than parallel slabs. We conjecture that, as $n\to\infty$ and for simplices ($n=d+1$), spanned hyperplanes do no better
than the regular pencil of $K$ hyperplanes; in both cases Bang's bound gives only $K\lambda_d(n)\ge1$.

\begin{conjecture}\label{conj:asymp}
For every $d\ge2$, $\liminf_{n\to\infty}\binom nd\lambda_d(n)\ge\frac\pi2$.
\end{conjecture}

\begin{conjecture}\label{conj:simplex}
For every $d\ge2$, $\lambda_d(d+1)={\sin(\pi/(2(d+1)))}$.
\end{conjecture}

Conjecture~\ref{conj:asymp} compares $\lambda_d(n)$ with the regular pencil only to first order, as $K\sin(\pi/(2K))\to\frac\pi2$;
Conjecture~\ref{conj:simplex} asserts an exact value; its upper bound holds for all $d$ (Theorem~\ref{thm:A}(c) below),
and its lower bound is open for $d\ge4$.

Why only $n\to\infty$ and $n=d+1$? For fixed $n>d+1$, $\sin(\pi/(2K))$ is not in general a lower bound: for $d=2$ and
$n=4$, a suitably scaled centred square has $\rho<\sin(\pi/12)$ (Remark~\ref{rem:square}). The inscribed regular simplex is extremal for
$d=2$ but not for $d\ge3$: the antipode of a vertex is at distance
$1-1/d\ge2/d$ from the hyperplane of the opposite facet and $2/d$ from the others, so
$\rho\ge2/d>\pi/(2(d+1))>{\sin(\pi/(2(d+1)))}\ge\lambda_d(d+1)$, the last by Theorem~\ref{thm:A}(c) below.

\subsection{Upper bounds: clusters and additive bases}\label{sec:intro-upper}

\begin{figure}[t]
\centering
\figorbox{0.68\textwidth}{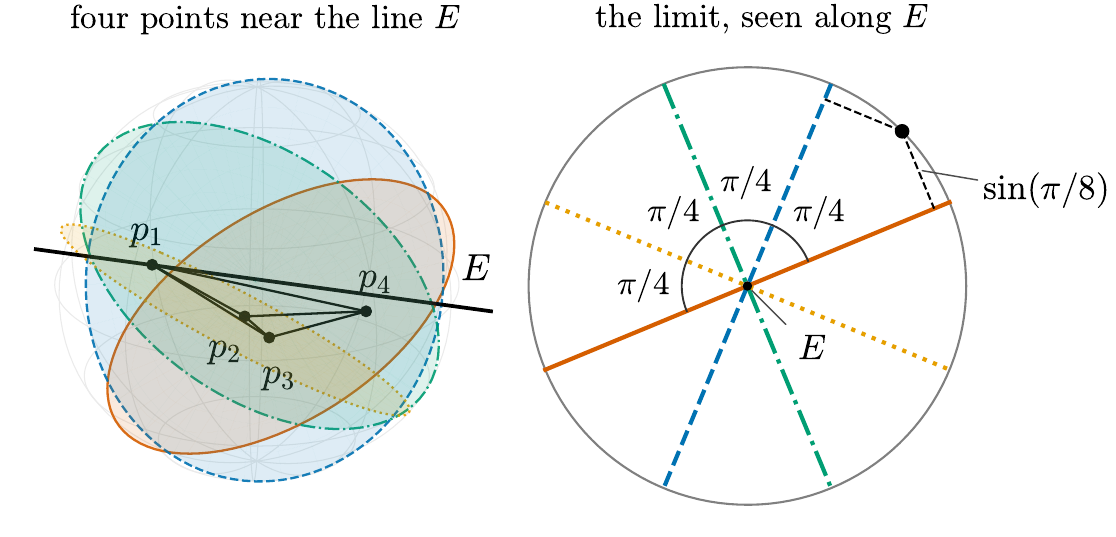}
\caption{Four points in $\ball^3$ near a line $E$ through the centre, with their facet planes (left), and the limits of
these planes as the points approach $E$ (right, seen along $E$): four planes through $E$ at angles $\pi/4$, a regular
pencil. The marked point is at distance $\sin(\pi/8)$ from the two nearest planes. This is
Corollary~\ref{cor:simplex} for $d=3$.}\label{fig:d3}
\end{figure}

Let $E$ be a $(d-2)$-flat through the centre. For $d\ge3$, a \emph{cluster} near $E$ is a point set whose orthogonal
projections onto $E$ are in general position in $E$, that is, any $d-1$ of them are affinely independent, and whose
distances from $E$ are small compared with the spacing of these projections (Figure~\ref{fig:d3}). For $d=2$, $E$ is
the centre, and a cluster is a set of points near the centre. Each spanned hyperplane of a cluster is then close to a hyperplane containing $E$. Such a hyperplane meets the
plane $E^\perp$ in a line through the centre, its \emph{trace}, and is determined by the direction of its trace, an
angle mod $\pi$. The \emph{largest gap} $G$ of finitely many angles mod $\pi$ is the length of the longest arc into
which their distinct values cut the circle $\R/\pi\Z$ ($G=\pi$ if all agree). If the traces have largest gap $G$, the
spanned hyperplanes have covering radius close to $\sin(G/2)$ (Lemma~\ref{lem:B-lemma2-flats}).

\begin{figure}[t]
\centering
\figorbox{0.74\textwidth}{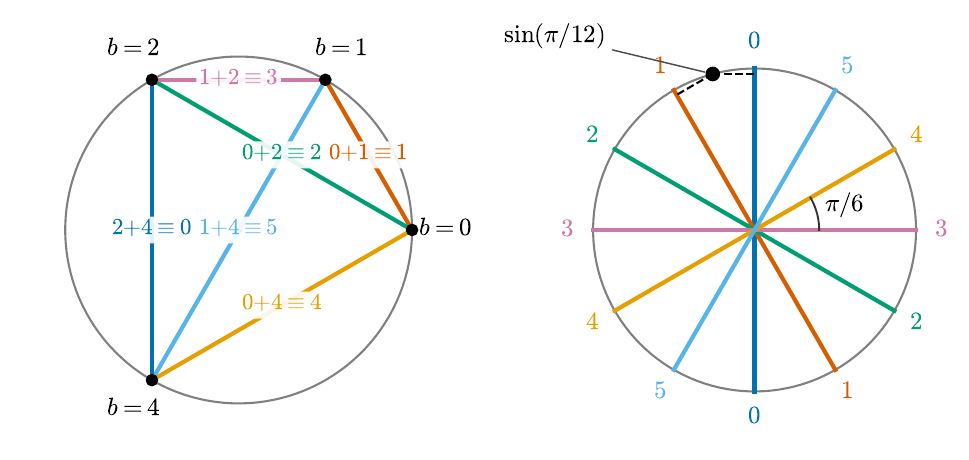}
\caption{Left: points at angles $2\pi b_k/6$, $(b_1,\dots,b_4)=(0,1,2,4)$, on a circle about the centre; in
Lemma~\ref{lem:B-moment} the circle passes through the centre. The chord through the points labelled $b$ and $b'$ has
direction $\pi(b+b')/6+\pi/2$ mod $\pi$ and label $b+b'$ mod $6$; the six pair sums are all the residues mod $6$.
Right: as the points shrink to the centre, the six lines tend to the regular pencil; each is labelled at both ends by
its residue, in its chord's colour. The marked point is at distance $\sin(\pi/12)$ from the two nearest lines. In
the notation of the Construction Theorem, $N=6$ and $\theta_k=\pi b_k/6$, up to shift and sign.}%
\label{fig:sums}
\end{figure}

Our construction (Lemma~\ref{lem:B-moment}) prescribes the traces. Given distinct $\theta_1,\dots,\theta_n\in(0,\pi)$,
it places the points so that, as they approach $E$, the hyperplane spanned by a $d$-subset $F$ tends to the hyperplane
containing $E$ whose trace has direction $-\sum_{k\in F}\theta_k$ mod $\pi$. A common shift or a change of sign of the
$\theta_k$ leaves the gaps of these sums unchanged. For $d=2$ this comes from the \emph{chord rule}: on any circle, the
chord between the points at angles $\alpha$ and $\beta$, measured about the circle's own centre, has direction
$\frac{\alpha+\beta}2+\frac\pi2$ mod $\pi$ (Figure~\ref{fig:sums}).

So good constructions come from angles whose \emph{$d$-sums}, the sums $\sum_{k\in F}\theta_k$ over $d$-subsets $F$,
are spread evenly mod $\pi$. For $n>d$, let $p_d(n)$ be the
largest $N$ such that some $n$-subset of $\Z_N$ has every residue as a sum of $d$ distinct elements, that is, is a
\emph{restricted additive basis} of order $d$ of $\Z_N$~\cite{Bajnok}. By Proposition~\ref{prop:B-blowup}(a),
$n\le p_d(n)\le K$. For such a basis $\{b_1,\dots,b_n\}$ with $N=p_d(n)$ and $0\le b_k<N$, the angles
$\theta_k=\pi b_k/N+\theta_0$, $0<\theta_0<\pi/N$, have $N$ equally spaced $d$-sums mod $\pi$, so $G=\pi/p_d(n)$. The
following is proved in Section~\ref{sec:hyperplanes}.

\begin{thmK}
Let $d\ge2$, $n\ge d$, and let $\theta_1,\dots,\theta_n\in(0,\pi)$ be distinct. If the sums $\sum_{k\in F}\theta_k$ over the
$d$-subsets $F$ have largest gap $G$ mod $\pi$, then $\lambda_d(n)\le\sin(G/2)$. In particular,
$\lambda_d(n)\le\sin(\pi/(2p_d(n)))$ for $n>d$.
\end{thmK}

We do not know whether unequally spaced $d$-sums can give a largest gap below $\pi/p_d(n)$. Clusters
on a circle built from additive bases are not always best: a five-point cluster off a circle gives
$\lambda_2(5)\le0.1705<\sin(\pi/18)$ (Section~\ref{sec:comp}).

Let $\sigma_d=\lim_{n\to\infty}p_d(n)/\binom nd$. This limit exists and equals $\sup_{n>d}d!\,p_d(n)/n^d\le1$, by
Proposition~\ref{prop:B-blowup}(c). It is not $\sup_{n>d}p_d(n)/\binom nd$, which is $1$, attained at $n=d+1$. An $n_0$-subset of $\Z_{N_0}$ whose sums of $d$ distinct elements cover
$\Z_{N_0}$ is a \emph{seed} $(n_0,N_0)$. If $n_0>d$, then $p_d(n_0)\ge N_0$, so $\sigma_d\ge d!\,N_0/n_0^d$.

\subsection{Results}\label{sec:intro-results}

\begin{mainthm}\label{thm:A}
Let $d\ge2$.
\begin{enumerate}[label=(\alph*)]
  \item For all $n>d$, $\binom nd\lambda_d(n)\ge1+\frac1{36}$.
  \item $\limsup_{n\to\infty}\binom nd\lambda_d(n)\le\pi/(2\sigma_d)$.
  \item $\lambda_d(d+1)\le{\sin(\pi/(2(d+1)))}$.
  \item $\lambda_2(3)=\frac12$ and, by a computer-assisted proof in exact arithmetic, $\lambda_3(4)=\sin(\pi/8)$; that is, Conjecture~\ref{conj:simplex} holds for $d=2$ and
    $d=3$.
\end{enumerate}
\end{mainthm}

The constant in (b) satisfies $\pi/(2\sigma_d)\le\frac{\pi(d+1)^{d-1}}{2\,d!}$, since $p_d(d+1)=d+1$;
$\pi/(2\sigma_2)\le\frac{9\pi}{14}\approx2.02$, by Haanp\"a\"a's seed $(12,56)$~\cite{Haanpaa} (Lemma~\ref{lem:B-seed});
and $\pi/(2\sigma_d)\le(\pi+o(1))\,d\log d$ as $d\to\infty$. If $\sigma_d=1$ and Conjecture~\ref{conj:asymp} holds, then $\lim_n\binom nd\lambda_d(n)=\frac\pi2$.

Part~(a) is Proposition~\ref{prop:alld}. Corollary~\ref{cor:bang-large-n} improves it asymptotically to
$\liminf_nK\lambda_d(n)\ge\bangc_d$, where the constant $\bangc_d$ increases with $d$ and $\bangc_d\ge\bangc_2>1+\frac1{36}$. Even
$K\lambda_d(n)>1$ is not automatic, since points may merge in the limit: $(d,n)=(2,3)$ is the only case with $n>d$ in
which we know that $\lambda_d(n)$ is attained (Proposition~\ref{prop:three}). Part~(b) and the bounds on $\sigma_d$ are proved in
Section~\ref{sec:pd}, and (c) is Corollary~\ref{cor:simplex}. Part~(d) is Proposition~\ref{prop:three} with the
computer-assisted Theorem~\ref{thm:tetra} (Appendix~\ref{app:tetra}).

\paragraph{The near-central barrier.} A sequence $(P_i)$ of point sets in $\ball^d$ is \emph{near-central} if all
spanned hyperplanes of $P_i$ pass within $\delta_i$ of the centre, for some $\delta_i\to0$.

\begin{thmNC}
Let $d\ge2$.
\begin{enumerate}[label=(\alph*)]
  \item If $n>d$ and $(P_i)$ is a near-central sequence of $n$-point sets in $\ball^d$, then
    $\liminf_i\rho(P_i)\ge\sin(\pi/(2\binom nd))$.
  \item Let $n_i\to\infty$, $0\le\delta<1$, and let $P_i\subset\ball^d$ be $n_i$-point sets of which at most
    $o(n_i^{d/2})$ spanned hyperplanes are farther than $\delta$ from the centre. Then
    $\liminf_i\binom{n_i}d\rho(P_i)\ge\frac\pi2\sqrt{1-\delta^2}$.
  \item Let $n_i\to\infty$, $0\le\delta<1$, and let $P_i\subset\ball^d$ be $n_i$-point sets all of whose spanned
    hyperplanes pass within $\delta_i$ of the centre, where $\limsup_i\delta_i\le\delta$. Then
    $\liminf_i\binom{n_i}d\rho(P_i)\ge\frac\pi2\sqrt{1-\delta^2}$.
\end{enumerate}
\end{thmNC}

The exponent $d/2$ arises since $\rho(P_i)$ is of order $n_i^{-d}$, while a slab of half-width $\eps$ far from the
centre can meet the sphere in a segment of width up to $2\arcsin\sqrt\eps$, of order $n_i^{-d/2}$. The hypothesis of
(b) holds if at most $o(\sqrt{n_i})$ points of $P_i$ are farther than $\delta$ from the centre. So near-central
sequences cannot beat, in the limit, the bound of Conjecture~\ref{conj:simplex}, by (a), nor, as $n_i\to\infty$, that of
Conjecture~\ref{conj:asymp}, by (c) with $\delta=0$. This is a barrier for
constructions: the clusters behind Theorem~\ref{thm:A}(b), with scale tending to $0$ fast enough, are near-central and give
$\limsup_i\binom{n_i}d\rho(P_i)\le\pi/(2\sigma_d)$. So a configuration beating either conjectured bound by a factor
$1-\eps_0$ must have a spanned hyperplane at distance at least $\delta_0(d,\eps_0)>0$ from the centre, and, for large
$n$, at least of order $n^{d/2}$ of them (Corollary~\ref{cor:barrier-contra}).

\paragraph{Status.} Conjecture~\ref{conj:asymp} is open even for $d=2$, and Conjecture~\ref{conj:simplex} for
$d\ge4$; there we know the conjectured bound only in the limit for near-central simplices, by Barrier Theorem~(a),
and for simplices in an explicit neighbourhood of the \emph{extremal pencil}, the regular pencil of $d+1$ hyperplanes,
by Proposition~\ref{prop:window}. Table~\ref{tab:bounds}
summarizes the bounds.

\begin{table}[t]
\centering\small
\renewcommand{\arraystretch}{1.2}
\begin{tabular}{@{}llllll@{}}
\toprule
& Bang & Lower bound & Upper bound & Conjecture & Source\\
\midrule
\begin{tabular}[t]{@{}l@{}}$\binom nd\lambda_d(n)$,\\ $n\to\infty$\end{tabular} & $1$ &
  \begin{tabular}[t]{@{}l@{}}$\bangc_d$; $\bangc_2\approx1.028$,\\ $\bangc_d\uparrow1.043$ ($d\to\infty$)\end{tabular} &
  \begin{tabular}[t]{@{}l@{}}$\frac\pi{2\sigma_d}$; $\frac\pi{2\sigma_2}\le\frac{9\pi}{14}\approx2.02$,\\
  $\frac\pi{2\sigma_d}\le(\pi+o(1))\,d\log d$ ($d\to\infty$)\end{tabular} &
  $\ge\frac\pi2$ &
  \begin{tabular}[t]{@{}l@{}}Cor.~\ref{cor:bang-large-n};\\ Thm.~\ref{thm:A}(b)\end{tabular}\\
\addlinespace
$\lambda_d(d+1)$ & $\frac1{d+1}$ &
  \begin{tabular}[t]{@{}l@{}}$\frac12$ if $d=2$;\\ $\sin\frac\pi8$ if $d=3$;\\ $\frac{37}{36}\cdot\frac1{d+1}$ if $d\ge4$\end{tabular} &
  $\sin\frac\pi{2(d+1)}$ & $=\sin\frac\pi{2(d+1)}$ &
  \begin{tabular}[t]{@{}l@{}}Thm.~\ref{thm:A}\\ (d), (a), (c)\end{tabular}\\
\bottomrule
\end{tabular}
\caption{Bounds on $\lambda_d(n)$. Top row: bounds on $\liminf$ and $\limsup$ of $\binom nd\lambda_d(n)$ as $n\to\infty$. Bottom row: simplices; the
value for $d=3$ is computer-assisted.}\label{tab:bounds}
\end{table}

\subsection{Lower-dimensional flats and random points}\label{sec:intro-random}

For $1\le j\le d-1$, a finite set $P\subset\R^d$ and a compact set $\Omega\subset\R^d$, let $\rho_{\Omega,j}(P)$ be the
covering radius in $\Omega$ of the $j$-flats through $j+1$ affinely independent points of $P$, and let
$\lambda^{(j)}_\Omega(n)$ be its infimum over the $n$-point sets $P\subset\Omega$ (Section~\ref{sec:flats}); thus
$\rho(P)=\rho_{\ball^d,d-1}(P)$ and $\lambda_d(n)=\lambda^{(d-1)}_{\ball^d}(n)$. If $\Omega$ has nonempty interior, then
$\lambda^{(j)}_\Omega(n)$ has order $n^{-(j+1)/(d-j)}$ (Theorem~\ref{thm:flats}). The lower bound is a volume count; the
upper bound uses clusters as in Section~\ref{sec:intro-upper}, with additive bases for hyperplanes and, for $j<d-1$, a grid
of directions.

How well do random points do? Let $X_1,X_2,\dots$ be independent with a density $f$ that vanishes outside a convex
body $\Omega$ and is continuous on $\Omega$, and let $\rho^{(n)}_{\Omega,j}=\rho_{\Omega,j}(\{X_1,\dots,X_n\})$.
Theorem~\ref{thm:main} shows that, almost surely,
\[
  \frac{n^{j+1}(\rho^{(n)}_{\Omega,j})^{d-j}}{\log n}\to c_f(\Omega),
\]
a constant inversely proportional to the minimum over $\Omega$ of an integral-geometric profile $h_f$ of $f$, and that
the points of $\Omega$ farthest from the spanned flats approach the minimizers of $h_f$; if $f$ is Lipschitz, the
relative error is $O(\log\log n/\log n)$ (Theorem~\ref{thm:rate}). The constant agrees with a Poisson heuristic that
treats the spanned flats as independent, although flats sharing sample points are strongly dependent. So random points
are worse than the best configurations by a factor of exact order $(\log n)^{1/(d-j)}$ (Corollary~\ref{cor:random-vs-opt}).
For example, for lines spanned by uniform points in the unit disk, $n^2\rho^{(n)}_{\ball^2,1}/\log n\to9\pi^2/8\approx11.10$
almost surely (Corollary~\ref{cor:ball}), whereas $2\bangc_2\le\liminf_nn^2\lambda_2(n)\le\limsup_nn^2\lambda_2(n)\le9\pi/7$
by Corollary~\ref{cor:bang-large-n}, Theorem~\ref{thm:A}(b) and Lemma~\ref{lem:B-seed}. So, almost surely,
$\rho^{(n)}_{\ball^2,1}/\lambda_2(n)$ lies between about $2.74\log n$ and $5.40\log n$ for large $n$ (the bounds are
$\frac{7\pi}8$ and $\frac{9\pi^2}{16\bangc_2}$, up to $1+o(1)$). For uniform points in a ball, and for lines in a square, $c_f(\Omega)$ is explicit
(Corollaries~\ref{cor:ball} and~\ref{cor:square}).

\subsection{Related work and contributions}\label{sec:related}

\paragraph{Frankl and Maehara.} We know~\cite{FM} only from its zbMATH review, and report it as the review does. Frankl and Maehara~\cite{FM} study how well the directions of the lines spanned by $n$
points of $\R^d$ can approximate every direction. Their quantity $\rho^{\mathrm{FM}}_d(n)$, defined through orthogonal
projections onto hyperplanes, is the infimum over $n$-point sets $X\subset\R^d$ of the covering radius of the central
lines parallel to the lines spanned by $X$. These are the limits of the lines spanned by $sX$ as $s\to0$, so
$\rho^{\mathrm{FM}}_d(n)$ is the cluster version of our problem for lines (for $d=2$, of $\lambda_2(n)$). The review
gives $\rho^{\mathrm{FM}}_2(3)=\frac12$, $\rho^{\mathrm{FM}}_2(4)=\sin15^\circ$, $\rho^{\mathrm{FM}}_3(4)=1/\sqrt2$,
bounds for $\rho^{\mathrm{FM}}_2(n)$, and a conjecture that the regular simplex is extremal for
$\rho^{\mathrm{FM}}_d(d+1)$, which concerns lines, unlike Conjecture~\ref{conj:simplex}. We credit to~\cite{FM}
the cluster case of $\lambda_2(3)=\frac12$ and the cluster value $\sin(\pi/12)$ for $n=4$, and possibly the planar bound $\lambda_2(n)\le\sin(\pi/(2p_2(n)))$.

\paragraph{Planks and directions.} Directions determined by point sets have been studied since Scott's
question~\cite{Scott} (see~\cite{Ungar}, and~\cite{PPS,PPS2} in $3$-space); here what matters is how evenly they are
spread. For parallel chords and equal sums of angles on conics, see~\cite[Proposition~2.2]{Pilatte}. Other
constrained plank theorems are in~\cite{Polyanskii,Balitskiy,GKP,GKP2} (see~\cite[Section~4]{Verreault}).
Hunter~\cite{Hunter} characterizes equality in Bang's plank theorem in two special planar cases: two planks covering a
convex body, and three planks covering a triangle. Bakaev and Yehudayoff~\cite{BY} prove volume stability for plank
covers leaving a small uncovered hole. Neither concerns constrained planks. For planks centred on hyperplanes through the centre, the zone
theorem improves Bang's bound $1/k$ to $\sin(\pi/(2k))$; Theorem~\ref{thm:A}(a) gives a smaller improvement for planks centred
on spanned hyperplanes. Lower bounds for covers by neighbourhoods of arbitrary flats
(cylinders) are due to Bezdek and Litvak~\cite{BL} and Akopyan, Karasev and Petrov~\cite{AKP};
Theorem~\ref{thm:flats}(a) is an elementary volume bound of this kind.

\paragraph{Additive bases and covering codes.} The number $p_2(n)$ is Graham and Sloane's $n_\gamma(n)$~\cite{GS},
Haanp\"a\"a's $n'_{ss}(n)$~\cite{Haanpaa} and OEIS A004131~\cite{OEIS} (values for $n\le11$; the OEIS entry
cites~\cite{FM}). See also~\cite{HHO} (the packing counterpart) and~\cite{Mrose,Kohonen} (finite sets of nonnegative
integers whose sums of two elements, repetitions allowed, cover an interval $[0,m]$). For a restricted additive basis $A$ of
order $d$ of $\Z_N$, the relevant quantity is $|A|^d/(d!\,N)$; for $|A|=n$ and $N=p_d(n)$ it tends to $1/\sigma_d$, the
factor by which Theorem~\ref{thm:A}(b) exceeds $\frac\pi2$. The bounds on it that we found in the literature grow at least
exponentially in $d$: the explicit bases of~\cite[Proposition~B.11]{Bajnok}, and those of~\cite{Jia}, which exist in
every finite abelian group of order $N$, allow repeated summands and have $|A|\le d(1+2^{-1/d})^{d-1}N^{1/d}$ (as in the
abstract and the proof of~\cite{Jia}; its displayed theorem has the exponent $1/d$ in place of $d-1$ on $1+2^{-1/d}$, a misprint). Seeds are analogues
of parity-check matrices of linear covering codes; on covering codes see~\cite{GS85,CHLL}.
Lemma~\ref{lem:B-random} is the additive analogue of the random covering codes of Krivelevich, Sudakov and
Vu~\cite{KSV}. For linear covering codes even the optimal asymptotic density is open~\cite[Problem~40]{Green}; see
also Open problem~\ref{op:sigma}.

\paragraph{Random coverings.} Janson~\cite{Janson86} found the threshold and its Gumbel fluctuations for coverage by independent small
random convex sets; see~\cite{Hall,Penrose,PH} for balls around random points and~\cite{BCL} for random caps on the sphere. Closer to the
present setting, D\"oring, de Jonge and Yang~\cite{DJY} cover the unit cube by neighbourhoods of random lines through points of one face
and find the order of the covering radius (and, in the isotropic case, its constant in probability); Broman and Mussini~\cite{BM} find
Gumbel fluctuations of cover times by a Poisson cylinder process; and for a Poisson line process the covering radius is closely related
to the largest inradius of the cells, whose extremes are known~\cite{Chenavier,CH}. In all these works the covering sets are
independent; ours are dependent through shared sample points. The number of spanned flats near a fixed point is a $U$-statistic, and
Poisson approximation for such counts and their extremes is well developed~\cite{DST,Otto,ST,STbook}. For $j=1$ in the
plane this goes back to Silverman and Brown~\cite{SB}, whose Poisson limits for ``flat triangles'' count nearly collinear
triples of sample points, and to the limit theorems of Jammalamadaka and Janson~\cite{JJ} for triangular schemes of
$U$-statistics; see~\cite{HTW,ST14} for distances
between Poisson flats and Kingman~\cite{Kingman} for the law of the flat through $j+1$ uniform points of a convex body. The covering
radius, however, is a maximum over a continuum of test points, and a union bound over them needs per-point probabilities of order
$n^{-(j+1)d/(d-j)+o(1)}$ with small relative error, which bounds with additive errors do not give. The results identify the threshold
and where it is attained, with an error bound, but not the second-order term or the limit law; we do not know these even for
independent copies of the spanned flat (Open problems~\ref{op:indep} and~\ref{op:clumps}).

\paragraph{Contributions.} To our knowledge the following are new.
\begin{enumerate}[label=(\roman*),nosep,leftmargin=*]
\item The improvement of Bang's bound: Proposition~\ref{prop:alld} and Corollary~\ref{cor:bang-large-n}.
\item The value of $\lambda_3(4)$ (Theorem~\ref{thm:tetra}) and the bound near the extremal pencil
  (Proposition~\ref{prop:window}).
\item The order of magnitude for flats (Theorem~\ref{thm:flats}).
\item For $d\ge3$, the moment-curve construction (Lemma~\ref{lem:B-moment}), the Construction Theorem and
  Theorem~\ref{thm:A}(b) and~(c). For $d=2$ they may be contained in~\cite{FM}.
\item The existence of the limiting density $\sigma_d$, by the blow-up of seeds in Proposition~\ref{prop:B-blowup}(b);
  we found no analogue for $\Z_N$ with distinct summands.
\item The bound $|A|^d/(d!\,N)\le(2+o(1))\,d\log d$ from random seeds and the blow-up, by Lemma~\ref{lem:B-random},
  Proposition~\ref{prop:B-random} and Proposition~\ref{prop:B-blowup}(c). It is the first bound of polynomial order in
  $d$ that we know of. Precisely, for $|A|=n$ and $N=p_d(n)$ the quantity tends to $1/\sigma_d$ as $n\to\infty$, and
  $1/\sigma_d\le(2+o(1))\,d\log d$ as $d\to\infty$. Nothing is claimed for other $N$, so this does not
  answer~\cite[Problem~B.16]{Bajnok}.
\item For random points with a continuous density on a convex body, the almost sure limit of the normalized
  covering radius by spanned $j$-flats, the location of the farthest points, and a rate for Lipschitz densities
  (Theorems~\ref{thm:main} and~\ref{thm:rate}), with explicit constants for the ball and for lines in the square
  (Corollaries~\ref{cor:ball} and~\ref{cor:square}).
\end{enumerate}
Not claimed as new: Proposition~\ref{prop:nearcentral} is~\cite[Corollary~1.15]{GKP} applied to slabs, and the
near-central barrier (the Barrier Theorem and Corollaries~\ref{cor:barrier} and~\ref{cor:barrier-contra}) is a short
consequence of it. Lemma~\ref{lem:B-random} is a variant of S\'andor's random
bases~\cite[\mbox{Theorem~1.2}]{Sandor}, which concern fixed $d$ and $N\to\infty$ and allow repeated summands; we need
distinct summands and explicit dependence on $d$.

\paragraph{Organization.} Sections~\ref{sec:upper}--\ref{sec:flats} concern optimal configurations.
Section~\ref{sec:upper} gives the cluster constructions, Section~\ref{sec:pd} the additive bases,
Section~\ref{sec:lower} the lower bounds and the Barrier Theorem, Section~\ref{sec:simplices} the results on simplices,
and Section~\ref{sec:flats} lower-dimensional flats and other bodies. Sections~\ref{sec:rand-results}--\ref{sec:rand-proof}
concern random points: Section~\ref{sec:rand-results} states the results, Section~\ref{sec:rand-geom} proves the
integral-geometric lemmas and the explicit constants, and Section~\ref{sec:rand-proof} the limit theorems. These three
sections are independent of Sections~\ref{sec:upper}--\ref{sec:simplices}; they take their definitions from
Section~\ref{sec:flats} and use Theorem~\ref{thm:flats} for the comparison with optimal configurations.
Section~\ref{sec:open} gives open problems,
Section~\ref{sec:comp} describes the computations, and the appendices contain three longer proofs from
Sections~\ref{sec:pd} and~\ref{sec:flats} and the computer-assisted proof of Theorem~\ref{thm:tetra}.

\section{Geometric constructions}\label{sec:upper}
For nonzero vectors $x,y$ we write $\angle(x,y)\in[0,\pi]$ for the angle between them, and
$\angle(x,\R y)=\min\{\angle(x,y),\angle(x,-y)\}\in[0,\frac\pi2]$ for the angle between $x$ and the line $\R y$.

\subsection{Clusters}\label{sec:clusters}

Lemma~\ref{lem:B-lemma2-flats} makes the cluster picture of Section~\ref{sec:intro-upper} precise. For $j=d-1$, the
case used until Section~\ref{sec:flats}, $E_0=\R^{d-2}\times\{0\}$ is the flat $E$ there.

\begin{lemma}[Limits of cluster flats]\label{lem:B-lemma2-flats}
Let $1\le j\le d-1$ and $m=d-j+1$; write $\R^d=\R^{j-1}\times\R^m$, where $\R^0$ is a point, and
$E_0=\R^{j-1}\times\{0\}$. Let the \emph{base points} $t_0,\dots,t_j\in\R^{j-1}$ affinely span $\R^{j-1}$. Their
\emph{affine dependencies}, the vectors $c\in\R^{j+1}$ with $\sum_ic_i=0$ and $\sum_ic_it_i=0$, then form a line; fix
a nonzero $c$ on it. Let the \emph{lifts} $a_0,\dots,a_j\in\R^m$ satisfy $w:=\sum_ic_ia_i\ne0$. For $s>0$ put
$y_i=(t_i,sa_i)$ and let $\mathcal M_s$ be the affine hull of $y_0,\dots,y_j$. Let $L_w=\R^{j-1}\times\R w$. Then:
\begin{enumerate}[label=(\roman*)]
  \item the $y_i$ are affinely independent, so $\mathcal M_s$ is a $j$-flat;
  \item $\dist(\cdot,\mathcal M_s)\to\dist(\cdot,L_w)$ as $s\to0$, uniformly on bounded sets;
  \item let $\mathcal I$ be a finite nonempty set and, for each $F\in\mathcal I$, let $t^F_i$, $c^F$, $a^F_i$ be base points,
    an affine dependency and lifts as in the first paragraph of the lemma, with the same $j$ and not depending on $s$ (so $w_F:=\sum_ic^F_ia^F_i\ne0$), and let $\mathcal M^F_s$ be the
    $j$-flat through the points $(t^F_i,sa^F_i)$. Let $\Omega\subset\R^d$ be nonempty and compact, and put
    \[
      R_{E_0}(\Omega)=\max_{x\in\Omega}\dist(x,E_0),\qquad
      \phi_*=\max_{v\in\Sph^{m-1}}\,\min_{F\in\mathcal I}\angle(v,\R w_F)\in[0,\tfrac\pi2].
    \]
    Then, as $s\to0$, the covering radius $\max_{x\in\Omega}\min_{F\in\mathcal I}\dist(x,\mathcal M^F_s)$ tends to a
    limit that is at most $R_{E_0}(\Omega)\sin\phi_*$, and equals $\sin\phi_*$ if $\Omega=\ball^d$;
  \item in~(iii), if $j=d-1$ (so $m=2$), then $\phi_*=G/2$, where $G$ is the largest gap (Section~\ref{sec:intro-upper}) of the
    directions of the $w_F\in\R^2$, their arguments mod $\pi$.
\end{enumerate}
\end{lemma}

\begin{proof}
Rescaling $c$ by a nonzero factor rescales $w$, which changes neither $L_w$ nor $\phi_*$; so the choice of $c$ does
not matter.

(i) Let $\Lambda=\{\beta\in\R^{j+1}:\sum_i\beta_i=0\}$. The vectors $\sum_i\beta_iy_i=\sum_{i\ge1}\beta_i(y_i-y_0)$,
$\beta\in\Lambda$, form the direction space of the affine hull of the $y_i$. Since
$\sum_i\beta_it_i=\sum_{i\ge1}\beta_i(t_i-t_0)$ and the $t_i$ affinely span $\R^{j-1}$, the map
$\beta\mapsto\sum_i\beta_it_i$ sends $\Lambda$, of dimension $j$, onto $\R^{j-1}$; so its kernel, the set of affine
dependencies, is a line $\R c$. Let $T$ be a linear right inverse of this map, and $C(u)=\sum_iT(u)_ia_i\in\R^m$. Every $\beta\in\Lambda$ is $T(u)+\gamma c$
with $u=\sum_i\beta_it_i$ and $\gamma\in\R$, and then $\sum_i\beta_iy_i=(u,sC(u)+s\gamma w)$. With $\gamma'=s\gamma$,
the direction space is therefore the image of the linear map
\[
  \Theta_s:\R^{j-1}\times\R\to\R^d,\qquad \Theta_s(u,\gamma')=(u,\gamma'w+sC(u)).
\]
It is injective since $w\ne0$, so the direction space has dimension $j$, and the $y_i$ are affinely independent.

(ii) By (i), $\mathcal M_s=y_0+\Theta_s(\R^{j-1}\times\R)$, and $L_w=p+\Theta_0(\R^{j-1}\times\R)$ with $p=(t_0,0)$. Each
$\Theta_s$, $s\ge0$, is injective, and $\Theta_s\to\Theta_0$ as $s\to0$. So the orthogonal projector
$\Pi_s=\Theta_s(\Theta_s^{\mathsf T}\Theta_s)^{-1}\Theta_s^{\mathsf T}$ onto the image of $\Theta_s$ tends to $\Pi_0$. Now
$\dist(x,\mathcal M_s)=|(I-\Pi_s)(x-y_0)|$, $\dist(x,L_w)=|(I-\Pi_0)(x-p)|$, and the difference of these two vectors
is $(\Pi_0-\Pi_s)(x-y_0)+(I-\Pi_0)(p-y_0)$. Let $r>0$. Since $\norm{I-\Pi_0}\le1$ in operator norm and
$|y_0-p|=s|a_0|$, every $x$ with $|x|\le r$ satisfies
\[
  |\dist(x,\mathcal M_s)-\dist(x,L_w)|\le\norm{\Pi_s-\Pi_0}(r+|t_0|+s|a_0|)+s|a_0|\to0 .
\]

(iii) By (ii), $g_F=\dist(\cdot,\mathcal M^F_s)$ tends uniformly on $\Omega$ to $f_F=\dist(\cdot,L_{w_F})$. The map
$(g_F)_F\mapsto\max_\Omega\min_Fg_F$ is $1$-Lipschitz in the sup norm, so the covering radius tends to
$\max_{x\in\Omega}\min_Ff_F(x)$. Let $x=(z_1,z_2)\in\Omega$ with $z_1\in\R^{j-1}$ and $z_2\in\R^m$, so that
$|z_2|=\dist(x,E_0)\le R_{E_0}(\Omega)$. Since $L_{w_F}=\R^{j-1}\times\R w_F$, we have $f_F(x)=\dist(z_2,\R w_F)$. This
is $0$ if $z_2=0$. Otherwise it is $|z_2|\sin\angle(z_2,\R w_F)$ with the angle in $[0,\pi/2]$, where $\sin$ is
increasing; so, with $v=z_2/|z_2|\in\Sph^{m-1}$,
\[
  \min_Ff_F(x)=|z_2|\sin\min_F\angle(v,\R w_F)\le R_{E_0}(\Omega)\sin\phi_*,
\]
and this also holds for $z_2=0$. The maximum defining $\phi_*$ exists, since $v\mapsto\min_F\angle(v,\R w_F)$ is
continuous on $\Sph^{m-1}$. For $\Omega=\ball^d$ we have $R_{E_0}(\Omega)=1$, and the bound is attained at $x=(0,v)$
for a unit vector $v$ attaining $\phi_*$.

(iv) Let $j=d-1$. The angle from $v\in\Sph^1$ to $\R w_F$ is the distance in $\R/\pi\Z$ between their directions. So
$\phi_*$ is the largest distance in $\R/\pi\Z$ from a point to the finite set of directions of the $w_F$. This is
$G/2$: a point in a gap of length $g$ is within $g/2$ of an end of that gap, and the gap's midpoint is at distance
exactly $g/2$.
\end{proof}

\subsection{Hyperplanes: moment curves}\label{sec:hyperplanes}

By Lemma~\ref{lem:B-lemma2-flats} with $j=d-1$, the limiting hyperplane of a $d$-subset $F$ of a cluster is determined
by the direction of $w_F=\sum_{k\in F}c^F_ka_k\in\R^2$, with $c^F$ the affine dependency of the base points of $F$
and $a_k$ the lifts. To make this direction $-\sum_{k\in F}\theta_k$ mod $\pi$ for all $F$ at once, we
identify $\R^2$ with $\mathbb C$, where arguments add under multiplication, and make each $w_F$ a product by partial
fractions. Put the base points on a scaled moment curve, at $\eta(x_k,\dots,x_k^{d-2})$ with distinct reals $x_k$. The
affine dependencies of those in $F$ are then spanned by the divided-difference weights $c^F_k$ (proof of
Lemma~\ref{lem:B-moment}), the coefficients of the partial-fraction expansion $1/\prod_{k\in F}(z-x_k)=\sum_{k\in F}c^F_k/(z-x_k)$. Taking as lifts the values
$a_k=1/(\mathrm i-x_k)$ at $z=\mathrm i$ makes $w_F$ a product. With $x_k=-\cot\theta_k$ and $0<\theta_k<\pi$, we have
$\mathrm i-x_k=e^{\mathrm i\theta_k}/\sin\theta_k$, so
\begin{equation}\label{eq:pf}
  w_F=\sum_{k\in F}\frac{c^F_k}{\mathrm i-x_k}=\frac1{\prod_{k\in F}(\mathrm i-x_k)}
  =\Bigl(\prod_{k\in F}\sin\theta_k\Bigr)\,e^{-\mathrm i\sum_{k\in F}\theta_k}.
\end{equation}
For $d=2$ this is the chord rule of Section~\ref{sec:intro-upper}, since
$a_k=\sin\theta_k\,e^{-\mathrm i\theta_k}=-\frac{\mathrm i}2+\frac12e^{\mathrm i(\pi/2-2\theta_k)}$.

\begin{lemma}[Moment-curve clusters]\label{lem:B-moment}
Let $d\ge2$, $n\ge d$, and let $\theta_1,\dots,\theta_n\in(0,\pi)$ be distinct; put $x_k=-\cot\theta_k$. Fix $\eta>0$
with $\eta^2|(x_k,\dots,x_k^{d-2})|^2<\frac12$ for every $k$, and for $s>0$ put
\[
  y_k(s)=\bigl(\eta\,(x_k,\dots,x_k^{d-2}),\,s/(\mathrm i-x_k)\bigr)\in\R^{d-2}\times\mathbb C=\R^d,\qquad k=1,\dots,n
\]
(for $d=2$, $y_k(s)=s/(\mathrm i-x_k)$). For $0<s\le1/\sqrt2$ let $P_s=\{y_1(s),\dots,y_n(s)\}$. Then:
\begin{enumerate}[label=(\alph*)]
  \item $P_s$ consists of $n$ distinct points of $\ball^d$, and any $d$ of them are affinely independent;
  \item for each $d$-subset $F$, Lemma~\ref{lem:B-lemma2-flats} applies to the $y_k(s)$, $k\in F$, with $j=d-1$, base
    points $\eta(x_k,\dots,x_k^{d-2})$, lifts $a_k=1/(\mathrm i-x_k)$ and affine dependency $c^F_k=1/\prod_{l\in F,\,l\ne k}(x_k-x_l)$, and $w_F$ has
    direction $-\sum_{k\in F}\theta_k$ mod $\pi$. So $L_{w_F}=\R^{d-2}\times\R w_F$ meets
    $E_0^\perp=\{0\}\times\mathbb C$ in $\R w_F$ and has normal direction $\frac\pi2-\sum_{k\in F}\theta_k$
    mod $\pi$ in $E_0^\perp$;
  \item if the sums $\sum_{k\in F}\theta_k$ over the $d$-subsets $F$ have largest gap $G$ mod $\pi$, then
    $\rho(P_s)\to\sin(G/2)$ as $s\to0$; in particular, $\lambda_d(n)\le\sin(G/2)$.
\end{enumerate}
\end{lemma}

\begin{proof}
Since $\cot$ is injective on $(0,\pi)$, the $x_k$ and so the last components $s/(\mathrm i-x_k)$ are distinct. Since $|1/(\mathrm i-x_k)|=\sin\theta_k\le1$, the choice of $\eta$ gives $|y_k(s)|^2<\frac12+s^2\le1$.

Fix a $d$-subset $F=\{k_0,\dots,k_{d-1}\}$. By partial fractions,
\[
\frac1{\prod_{k\in F}(z-x_k)}=\sum_{k\in F}\frac{c^F_k}{z-x_k}=\sum_{e\ge0}\Bigl(\sum_{k\in F}c^F_kx_k^e\Bigr)z^{-e-1};
\]
the first equality holds for $z\notin\{x_k:k\in F\}$, the second for $|z|>\max_{k\in F}|x_k|$. The left side is
$O(|z|^{-d})$, so $\sum_{k\in F}c^F_kx_k^e=0$ for $0\le e\le d-2$. That is, $c^F$ is an affine dependency of the base
points $t^F_i=\eta(x_{k_i},\dots,x_{k_i}^{d-2})$. These affinely span $\R^{d-2}$ by the Vandermonde determinant
(trivially if $d=2$), and $c^F\ne0$; so $c^F$ spans their affine dependencies. Since the $x_k$ are real, the first
equality holds at $z=\mathrm i$, which gives~\eqref{eq:pf}. So $w_F=\sum_{k\in F}c^F_ka_k\ne0$, and its argument is
$-\sum_{k\in F}\theta_k$, since $\prod_{k\in F}\sin\theta_k>0$. Hence Lemma~\ref{lem:B-lemma2-flats} applies with
$j=d-1$, $E_0=\R^{d-2}\times\{0\}$, base points $t^F_i$, lifts $a^F_i=a_{k_i}$ and $c_i=c^F_{k_i}$
($0\le i\le d-1$). This proves (b); the normal direction is that of $\R w_F$ rotated by $\frac\pi2$.

By Lemma~\ref{lem:B-lemma2-flats}(i), the $y_k(s)$, $k\in F$, are affinely independent, which proves (a). So
$\mathcal H_{P_s}$ is the set of the $\mathcal M^F_s$, possibly with repeats, and $\rho(P_s)$ is the covering radius of Lemma~\ref{lem:B-lemma2-flats}(iii) with $\Omega=\ball^d$ and
$\mathcal I$ the set of $d$-subsets. Negation preserves gaps, so the directions of the $w_F$ have largest gap $G$ mod
$\pi$, and Lemma~\ref{lem:B-lemma2-flats}(iii),~(iv) give $\rho(P_s)\to\sin(G/2)$; as
$\lambda_d(n)\le\rho(P_s)$, the last claim follows.
\end{proof}

\begin{proof}[Proof of the Construction Theorem]
The first statement is Lemma~\ref{lem:B-moment}(c). For the second, let $n>d$ and $N=p_d(n)$, which is defined by
Proposition~\ref{prop:B-blowup}(a), and let $\{b_1,\dots,b_n\}$ and $\theta_k=\theta_0+\pi b_k/N$, with
$0<\theta_0<\pi/N$, be as in Section~\ref{sec:intro-upper}. The $\theta_k$ are distinct points of $(0,\pi)$, since
$0\le b_k<N$. Their sums $\sum_{k\in F}\theta_k=d\theta_0+(\pi/N)\sum_{k\in F}b_k$ are, mod $\pi$, the $N$ equally
spaced directions $d\theta_0+l\pi/N$, $l\in\Z_N$, since the $b_k$ form a restricted additive basis of order $d$ of $\Z_N$
and $(\pi/N)m$ mod $\pi$ depends only on $m$ mod $N$. So $G=\pi/N$, and Lemma~\ref{lem:B-moment}(c) gives
$\lambda_d(n)\le\sin(\pi/(2N))$.
\end{proof}

Since $p_d(d+1)=d+1$ by Proposition~\ref{prop:B-blowup}(a), the bound of Corollary~\ref{cor:simplex} is the case
$n=d+1$ of the Construction Theorem; the corollary adds that near-central simplices reach it.

\begin{corollary}[Simplices]\label{cor:simplex}
For every $d\ge2$ there are affinely independent $(d+1)$-point sets $P_s\subset\ball^d$, $0<s\le1/\sqrt2$, such that
every spanned hyperplane of $P_s$ passes within $\delta(s)$ of the centre, where $\delta(s)\to0$ and
$\rho(P_s)\to{\sin(\pi/(2(d+1)))}$ as $s\to0$. Hence $\lambda_d(d+1)\le{\sin(\pi/(2(d+1)))}$.
\end{corollary}

\begin{proof}
Take $\theta_k=(k-\frac12)\pi/(d+1)$, $k=1,\dots,d+1$, in Lemma~\ref{lem:B-moment}. The sum over the $d$-subset that
omits $l$ is $\bar\theta-\theta_l$, with $\bar\theta=\sum_k\theta_k$. These $d+1$ sums are consecutive at spacing
$\pi/(d+1)$ and span an arc of length $d\pi/(d+1)$; so mod $\pi$ all $d+1$ gaps are $\pi/(d+1)$, and $G=\pi/(d+1)$.
Hence $\rho(P_s)\to{\sin(\pi/(2(d+1)))}<1$ by Lemma~\ref{lem:B-moment}(c); Figure~\ref{fig:d3} shows $P_s$ for $d=3$,
$\eta=\frac14$ and $s=0.3$. By Lemma~\ref{lem:B-lemma2-flats}(ii) at
$x=0$, $\dist(0,\mathcal M^F_s)\to\dist(0,L_{w_F})=0$ for each $F$; so every spanned hyperplane passes within
$\delta(s)=\max_F\dist(0,\mathcal M^F_s)$ of the centre, and $\delta(s)\to0$.

Finally, $P_s$ is affinely independent. The invertible linear map $(u,v)\mapsto(u,(s'/s)v)$ of $\R^{d-2}\times\R^2$
sends $y_k(s)$ to $y_k(s')$, so it suffices to check this for one $s$. If $P_s$ lay in a hyperplane $H_0$, then $H_0$
would be its only spanned hyperplane, since any $d$ of its points are affinely independent by
Lemma~\ref{lem:B-moment}(a); so $\rho(P_s)=1+\dist(0,H_0)\ge1$. This fails for small $s$.
\end{proof}

\section{Additive bases}\label{sec:pd}

Here $d$ is fixed. Recall that $p_d(n)$ is the largest $N$ such that $\Z_N$ has a restricted additive basis of order
$d$ with $n$ elements, that $\sigma_d=\lim_np_d(n)/\binom nd$ (the limit exists by Proposition~\ref{prop:B-blowup}(c)), and that a seed $(n_0,N_0)$ is an $n_0$-subset of
$\Z_{N_0}$ whose sums of $d$ distinct elements cover $\Z_{N_0}$. A seed bounds $p_d$ at one $n$, and the blow-up,
Proposition~\ref{prop:B-blowup}(b), turns it into a lower bound on $\sigma_d$. We use an explicit seed for $d=2$
(Lemma~\ref{lem:B-seed}) and, for large $d$, random seeds (Lemma~\ref{lem:B-random}), whose parameters
Proposition~\ref{prop:B-random} chooses.

\begin{proposition}[Basic facts and blow-up]\label{prop:B-blowup}
\leavevmode
\begin{enumerate}[label=(\alph*)]
  \item For $n>d$, $p_d(n)$ is well defined and $n\le p_d(n)\le\binom nd$.
  \item \emph{Blow-up of a seed.} If $n_0\ge d$ and there is a seed $(n_0,N_0)$, then
    $\liminf_{n\to\infty}p_d(n)/n^d\ge N_0/n_0^d$.
  \item Hence $\sigma_d=\lim_{n\to\infty}p_d(n)/\binom nd$ exists, and $\sigma_d=\sup_{n>d}d!\,p_d(n)/n^d\le1$.
\end{enumerate}
\end{proposition}

\begin{proof}
(a) If an $n$-subset of $\Z_N$ has every residue as a sum of $d$ distinct elements, then $n\le N\le\binom nd$, since the
map from $d$-subsets to sums is onto. For $N=n$, $\{0,\dots,n-1\}$ works. Its sums of $d$ distinct elements are all
integers from $d(d-1)/2$ to $d(d-1)/2+d(n-d)$: starting from $\{0,\dots,d-1\}$, raise the largest element step by step
to $n-1$, then the second largest to $n-2$, and so on, each step raising the sum by $1$. These are $d(n-d)+1\ge n$
consecutive integers, since $d(n-d)+1-n=(d-1)(n-d-1)\ge0$, so they cover every residue mod $n$. So the admissible
$N$ form a nonempty finite set.

(b) is proved in Appendix~\ref{app:blowup}. The idea: each seed element is replaced by about $\nu$ elements of
$\Z_{N_0}\times\Z_M\cong\Z_{N_0M}$, with $M\ge\nu^d$ coprime to $N_0$; so about $n_0\nu$ elements cover a cyclic group
of order at least $N_0\nu^d$, and the ratio is $N_0/n_0^d$.

(c) Let $S=\sup_{m>d}d!\,p_d(m)/m^d$. A set realizing $p_d(m)$, $m>d$, is a seed $(m,p_d(m))$, so by (b),
$\liminf_nd!\,p_d(n)/n^d\ge S\ge\limsup_nd!\,p_d(n)/n^d$. So $d!\,p_d(n)/n^d\to S$, and $S\le1$ since
$p_d(n)\le\binom nd\le n^d/d!$ by (a). Finally, $p_d(n)/\binom nd=\bigl(d!\,p_d(n)/n^d\bigr)\cdot n^d/\bigl(d!\binom nd\bigr)$
tends to $S$, since $n^d/\bigl(d!\binom nd\bigr)=\prod_{i<d}(1-i/n)^{-1}\to1$.
\end{proof}

The seed $(12,56)$ below is from Haanp\"a\"a~\cite[Table~4]{Haanpaa}, who also shows that
$p_2(12)=56$~\cite[Table~1]{Haanpaa}. We verify the seed.

\begin{lemma}[A seed in $\Z_{56}$, after Haanp\"a\"a]\label{lem:B-seed}
Every residue of $\Z_{56}$ is a sum of two distinct elements of $\mathcal A_{56}=\{0,1,12,15,22,29,32,43,44,48,50,52\}$.
Hence $p_2(12)\ge56$ and $\sigma_2\ge2\cdot56/144=7/9$.
\end{lemma}

\begin{proof}
The sums $0+b$ ($b\in\mathcal A_{56}\setminus\{0\}$) and $1+b$ ($b\in\mathcal A_{56}\setminus\{0,1\}$) give
$11+10-1=20$ residues, since only $44=0+44=1+43$ occurs twice. Each of the other $36$ residues is $r\equiv a+b\pmod{56}$
for some $a<b$ in $\mathcal A_{56}$ with $a\ge12$; the table lists, for each such $a$, the pairs $b\mapsto r$:
\[\begin{array}{@{}l@{\quad}l@{\qquad}l@{\quad}l@{}}
  12 & 15{\mapsto}27,\ 22{\mapsto}34,\ 29{\mapsto}41,\ 43{\mapsto}55, & 32 & 43{\mapsto}19,\ 44{\mapsto}20,\ 48{\mapsto}24,\\
     & 44{\mapsto}0,\ 48{\mapsto}4,\ 50{\mapsto}6,\ 52{\mapsto}8 & & 50{\mapsto}26,\ 52{\mapsto}28\\
  15 & 22{\mapsto}37,\ 32{\mapsto}47,\ 43{\mapsto}2,\ 44{\mapsto}3, & 43 & 44{\mapsto}31,\ 48{\mapsto}35,\ 52{\mapsto}39\\
     & 48{\mapsto}7,\ 50{\mapsto}9,\ 52{\mapsto}11 & 44 & 48{\mapsto}36,\ 50{\mapsto}38,\ 52{\mapsto}40\\
  22 & 32{\mapsto}54,\ 44{\mapsto}10,\ 48{\mapsto}14,\ 52{\mapsto}18 & 48 & 50{\mapsto}42\\
  29 & 32{\mapsto}5,\ 44{\mapsto}17,\ 48{\mapsto}21,\ 52{\mapsto}25 & 50 & 52{\mapsto}46
\end{array}\]
The bound on $\sigma_2$ follows from Proposition~\ref{prop:B-blowup}(c), since $12>2$.
\end{proof}

\begin{lemma}[Random seeds]\label{lem:B-random}
Let $d\ge2$ and $0<\delta\le\frac14$, and let $n_0,N$ be positive integers such that, with $\mu:=\binom{n_0}d/N$,
\[
  \text{(H1)}\ \ \mu\ge(1+2\delta)\log(2N),\qquad
  \text{(H2)}\ \ \mu d^2\le\delta(n_0-d+1),\qquad
  \text{(H3)}\ \ n_0^2\le N.
\]
Then some $n_0$-subset of $\Z_N$ is a seed $(n_0,N)$.
\end{lemma}

\emph{Idea of the proof} (details in Appendix~\ref{app:random}). Choose $x_1,\dots,x_{n_0}\in\Z_N$ independently and
uniformly. A fixed residue has on average $\mu$ representations as a sum of $x_i$ over $d$ distinct indices. By Suen's
inequality~\cite{Suen,Janson98}, it has none with probability at most $1/(2N)$: (H1) makes $\mu$ large, and (H2) makes
the dependence between overlapping $d$-subsets of indices negligible. By the union bound, every residue is represented
with probability at least $\frac12$. By (H3), the $x_i$ are distinct with probability more than $\frac12$; so some
outcome is a seed.

\begin{proposition}\label{prop:B-random}
$\sigma_d\ge(1+o(1))/(2d\log d)$ as $d\to\infty$, with $o(1)=O(\log\log d/\log d)$.
\end{proposition}

\begin{proof}
\emph{Step 1: parameters.} Let $d$ be large enough, as specified in Step~2, $\delta=1/\log d$ and
$n_0=\lceil d^3(\log d)^3\rceil$. Since $\log55>4$, $d\ge55$ gives $\delta\le\frac14$ and $1+2\delta\le\frac32$. Let $N$ be the largest positive integer satisfying (H1). It exists, since
$N=1$ satisfies (H1) by $\binom{n_0}d\ge n_0>\frac32\log2$, and every $N\ge2$ satisfying (H1) has $\mu\ge\log4>1$, that
is, $N<\binom{n_0}d$. Hence $N\le\binom{n_0}d\le n_0^d/d!\le(en_0/d)^d$.

\emph{Step 2: (H2) and (H3) for large $d$.} \emph{(i) A first bound on $\mu$.} By the maximality of $N$, $N+1$
violates (H1). Since $\binom{n_0}d/N=(1+\frac1N)\binom{n_0}d/(N+1)$ and $2N+2\le4N$,
\[
  \mu<(1+2\delta)\bigl(1+\tfrac1N\bigr)\log(2N+2)\le(1+2\delta)\bigl(1+\tfrac1N\bigr)\bigl(\log4+d\log\tfrac{en_0}d\bigr),
\]
where $\log\frac{en_0}d\le1+2\log d+3\log\log d+\log(1+d^{-3}(\log d)^{-3})=2\log d\,\bigl(1+O(\frac{\log\log d}{\log
d})\bigr)$. So $\mu=O(d\log d)$, using $1+\frac1N\le2$.

\emph{(ii) (H3).} Since $n_0/d\ge d^2$ and $n_0^2\mu=O(d^7(\log d)^7)$, for large $d$,
$n_0^2\le d^{2d}/\mu\le(n_0/d)^d/\mu\le\binom{n_0}d/\mu=N$.

\emph{(iii) The sharp bound on $\mu$, and (H2).} By (ii), $1+\frac1N\le1+n_0^{-2}\le1+d^{-6}$. Since also
$1+2\delta=1+O(1/\log d)$ and $\log4=O(1)$, (i) gives $\mu\le(2+o(1))\,d\log d$ with $o(1)=O(\log\log d/\log d)$. Hence
$\mu d^2/\delta\le(2+o(1))\,d^3(\log d)^2\le n_0-d+1$ for large $d$, which is (H2). So (H1)--(H3) hold, and
Lemma~\ref{lem:B-random} gives a seed $(n_0,N)$.

\emph{Step 3: bound on $\sigma_d$.} Thus $p_d(n_0)\ge N$, and $n_0>d$. By Proposition~\ref{prop:B-blowup}(c), and since
$\binom{n_0}d\,d!/n_0^d=\prod_{i<d}(1-i/n_0)\ge1-d^2/(2n_0)$,
\[
  \sigma_d\ge\frac{d!\,N}{n_0^d}=\binom{n_0}d\frac{d!}{n_0^d}\Big/\mu\ge\Bigl(1-\frac{d^2}{2n_0}\Bigr)\Big/\mu
  \ge\frac{1+o(1)}{2d\log d},
\]
with the same $o(1)$, since $d^2/(2n_0)=O(1/(d(\log d)^3))$.
\end{proof}

\begin{proof}[Proof of Theorem~\ref{thm:A}(b)]
For $n>d$, the Construction Theorem and $\sin x\le x$ give $\binom nd\lambda_d(n)\le\frac\pi2\binom nd/p_d(n)$.
The first item below shows $\sigma_d>0$, so $\binom nd/p_d(n)\to1/\sigma_d$ by Proposition~\ref{prop:B-blowup}(c). Hence
$\limsup_n\binom nd\lambda_d(n)\le\pi/(2\sigma_d)$.
\begin{itemize}[nosep,leftmargin=*]
  \item All $d$: $p_d(d+1)=d+1$ by Proposition~\ref{prop:B-blowup}(a). So $\sigma_d\ge d!\,p_d(d+1)/(d+1)^d=d!\,(d+1)^{1-d}$ by Proposition~\ref{prop:B-blowup}(c), and
    $\pi/(2\sigma_d)\le\pi(d+1)^{d-1}/(2\,d!)$.
  \item $d=2$: $\sigma_2\ge7/9$ by Lemma~\ref{lem:B-seed}, so $\pi/(2\sigma_2)\le9\pi/14$.
  \item $d\to\infty$: $1/\sigma_d\le(2+o(1))\,d\log d$ by Proposition~\ref{prop:B-random}, since $1/(1+o(1))=1+o(1)$. So
    $\pi/(2\sigma_d)\le(\pi+o(1))\,d\log d$.
\end{itemize}
\end{proof}

\begin{remark}[Origin of the factor $2$]
The factor $2$ in Proposition~\ref{prop:B-random}, which gives $\pi$ rather than $\frac\pi2$ in the bound
$\pi/(2\sigma_d)\le(\pi+o(1))\,d\log d$, comes from (H2). It is a loss in this random-seed construction, not in the
geometry, and not necessarily in seeds in general. Heuristically, (H1) needs $\mu\gtrsim\log N\approx
d\log(n_0/d)$; so (H2) forces $n_0\ge d^{3+o(1)}$, and then $\mu\ge(2+o(1))\,d\log d$.

The $o(1)$ term decays slowly. A floating-point computation (not used in any proof) shows that, with the parameters of
Step~1, conditions (H1)--(H3) first hold at $d=98$ and hold for every $d$ from $98$ to $3000$, and that
$\mu/(d\log d)$ is about $4.6$ at $d=98$, $3.8$ at $d=1000$ and $3.6$ at $d=3000$. For $3\le d<98$, the bound on
$\sigma_d$ given here is only $d!\,(d+1)^{1-d}$, from $p_d(d+1)=d+1$.
\end{remark}
\section{Lower bounds}\label{sec:lower}

Our lower bounds come from a stability version of Bang's bound $K\rho(P)\ge1$: if $K\rho(P)$ is close to $1$, the
spanned hyperplanes must be nearly parallel and the points nearly at one height, and this is impossible. Bang's sign
argument (Lemma~\ref{lem:bang}) gives a unit vector $v$ to which the normals of the spanned hyperplanes are, on average, nearly parallel (Lemma~\ref{lem:tilt}). Each spanned
hyperplane passes through $d$ of the points, so nearly horizontal ones stay close, in mean square, to the mean height
of the points (Lemma~\ref{lem:incidences}). But Bang's plank theorem, applied to balls in $\ball^d$ below and above
that height, needs many hyperplanes that are tilted or far from it (Lemma~\ref{lem:two-caps}). Lemma~\ref{lem:second-moment}
combines the three and gives Proposition~\ref{prop:alld} and Corollary~\ref{cor:bang-large-n}.
Section~\ref{sec:barrier} does not use Sections~\ref{sec:bang}--\ref{sec:alld}.

\subsection{Bang's sign argument and the tilt budget}\label{sec:bang}

\begin{lemma}[Bang's sign argument]\label{lem:bang}
Let $H_i=\{\ip x{u_i}=m_i\}$, $i=1,\dots,k$, be $k\ge1$ hyperplanes, not necessarily distinct, with $|u_i|=1$. If
the closed $\eps$-slabs $\{x:\dist(x,H_i)\le\eps\}$ cover $\ball^d$, then
$\eps\cdot\max_{|v|=1}\sum_{i=1}^k|\ip{u_i}v|\ge1$; in particular, $\eps\ge1/k$.
\end{lemma}

\begin{proof}
This is Bang's argument~\cite{Bang}; see also~\cite[Lemma~2.5]{Verreault}. The maximum exists
by compactness. Let $\eps'>\eps$, and choose $\xi\in\{\pm1\}^k$ maximizing $f(\xi)=|x|^2-2\eps'\sum_i\xi_im_i$,
where $x=x(\xi)=\eps'\sum_i\xi_iu_i$. Flipping $\xi_l$ changes $f$ by $4\eps'\xi_l(m_l-\ip x{u_l})+4\eps'^2\le0$, so
$\xi_l(\ip x{u_l}-m_l)\ge\eps'$, that is, $\dist(x,H_l)\ge\eps'>\eps$, for every $l$. So $x$ lies in no closed
$\eps$-slab, and $|x|>1$. With $y=x/|x|$, we get
$1<|x|=\eps'\sum_i\xi_i\ip{u_i}{y}\le\eps'\max_{|v|=1}\sum_i|\ip{u_i}{v}|$. Let $\eps'\downarrow\eps$. The last claim holds since $\sum_i|\ip{u_i}v|\le k$.
\end{proof}

From now on, up to the end of Section~\ref{sec:alld}, $n>d\ge2$, $P\subset\ball^d$ is an $n$-point set with
$\eps=\rho(P)<\infty$, $K=\binom nd$ as before, and $\theta_{n,d}=\frac{n-d}{n(d-1)}$. The constant
$\theta_{n,d}<\frac1{d-1}$ is the loss in the incidence count of Lemma~\ref{lem:incidences}. The letter $F$ ranges over the $K$
$d$-subsets of $P$, dependent ones included, and $H(F)$ is the hyperplane of an independent $F$. For
$H\in\mathcal H_P$ write $H=\{\ip x{u_H}=m_H\}$ with $|u_H|=1$; nothing below depends on the sign of $(u_H,m_H)$.

Given a unit vector $v$, the \emph{height} of $x\in\R^d$ is $t(x)=\ip xv$, and $t_p=t(p)$ for $p\in P$. The
\emph{tilt} of $H\in\mathcal H_P$ is the angle $\psi_H\in[0,\frac\pi2]$ between $v$ and the normal line of $H$, so
$\cos\psi_H=|\ip{u_H}v|$. Put $\psi_F=\psi_{H(F)}$ if $F$ is independent and $\psi_F=\frac\pi2$ if $F$ is dependent.

\begin{lemma}[Tilt budget]\label{lem:tilt}
$\eps>0$, and there is a unit vector $v$ with
\begin{equation}\label{eq:tilt}
\sum_F\cos\psi_F\ge\frac1\eps .
\end{equation}
\end{lemma}

\begin{proof}
Since $\eps<\infty$, some $F$ is independent. Every $x\in\ball^d$ is within $\eps$ of some $H\in\mathcal H_P$, so
the closed $\eps$-slabs around the hyperplanes $H(F)$, $F$ independent, listed with repetition, cover $\ball^d$. By
Lemma~\ref{lem:bang}, some unit vector $v$ satisfies $\eps\sum_{F\text{ indep}}|\ip{u_{H(F)}}v|\ge1$. Hence
$\eps>0$, and~\eqref{eq:tilt} holds, since $\cos\psi_F=|\ip{u_{H(F)}}v|$ for independent $F$ and $\cos\psi_F=0$
for dependent $F$.
\end{proof}

\subsection{Two second moments and the proof of Theorem~\ref{thm:A}(a)}\label{sec:alld}

Here $v$ is any unit vector, and $\bar t=\frac1n\sum_{p\in P}t_p$ is the mean height of the points. For $H\in\mathcal H_P$ put
\[
s_H=\sin\psi_H,\qquad\tau_H=m_H\ip{u_H}v,\qquad\Delta_H=\bar t-\tau_H .
\]
The \emph{level} $\tau_H$ of $H$ is the height of the point $m_Hu_H$ of $H$ nearest the centre. For a $d$-subset $F$ put $(s_F,\tau_F)=(s_{H(F)},\tau_{H(F)})$ if $F$ is
independent and $(s_F,\tau_F)=(1,0)$ if $F$ is dependent, and $\Delta_F=\bar t-\tau_F$; thus $s_F=\sin\psi_F$ for
every $F$. For $\eps<1$ and $v$ the unit vector of Lemma~\ref{lem:tilt}, we shall prove the chain
\begin{equation}\label{c3:chain}
\frac{1-\eps^2-2\eps^3}{6\eps}<\sum_{H\in\mathcal H_P}(s_H^2+\Delta_H^2)\le\sum_F(s_F^2+\Delta_F^2)
\le(2+\theta_{n,d})\sum_Fs_F^2\le\frac{2+\theta_{n,d}}\eps\Bigl(K\eps-\frac1{K\eps}\Bigr).
\end{equation}
The first inequality is Lemma~\ref{lem:two-caps}, the third is Lemma~\ref{lem:incidences}, and the last, the only
one that uses the choice of $v$, is~\eqref{eq:sm-tilt}. The second holds since each $H\in\mathcal H_P$ is $H(F)$ for
some independent $F$ and all terms are nonnegative. The first and third rest on the following lemma: within
$\ball^d$, a hyperplane $H$ stays within height $s_H$ of its level.

\begin{lemma}[Localization]\label{lem:localization}
Let $v$ be a unit vector, $H\in\mathcal H_P$, and $F$ a $d$-subset of $P$.
\begin{enumerate}[label=(\roman*)]
  \item If $y\in\ball^d$ and $\dist(y,H)\le\eps$, then $|t(y)-\tau_H|\le s_H+\eps$.
  \item If $p\in F$, then $|t_p-\tau_F|\le s_F$.
\end{enumerate}
\end{lemma}

\begin{proof}
(i) Write $u=u_H$ and $c_H=m_Hu\in H$, and let $y'=y-(\ip yu-m_H)u$ be the point of $H$ nearest $y$. Then
$y'-c_H=y-\ip yu\,u$ is orthogonal to $u$, and $|y'-c_H|^2=|y|^2-\ip yu^2\le1$. Also $|v-\ip uv\,u|^2=1-\ip uv^2=s_H^2$
and $t(c_H)=\tau_H$. Hence
\begin{equation}\label{c3:loc}
|t(y')-\tau_H|=|\ip{y'-c_H}{v}|=|\ip{y'-c_H}{v-\ip uv\,u}|\le s_H .
\end{equation}
Finally, $|t(y)-t(y')|=|\ip uv|\,|\ip yu-m_H|\le\dist(y,H)\le\eps$.

(ii) For independent $F$, take $H=H(F)$ and $y=p$ in~(i); then $y'=p$, and~\eqref{c3:loc} gives the claim. For
dependent $F$, $|t_p|\le|p|\le1=s_F$ and $\tau_F=0$.
\end{proof}

\begin{lemma}[Incidences]\label{lem:incidences}
For every unit vector $v$, $\sum_F\Delta_F^2\le(1+\theta_{n,d})\sum_Fs_F^2$.
\end{lemma}

\begin{proof}
Put $X_p=t_p-\bar t$, so $\sum_pX_p=0$, and for each $F$ let $A_F=\frac1d\sum_{p\in F}X_p^2$ and
$\bar X_F=\frac1d\sum_{p\in F}X_p$. Since $t_p-\tau_F=X_p+\Delta_F$, Lemma~\ref{lem:localization}(ii) gives
\[
s_F^2\ge\frac1d\sum_{p\in F}(X_p+\Delta_F)^2=A_F+2\Delta_F\bar X_F+\Delta_F^2 .
\]
Let $q=\frac{n-d}{d(n-1)}\in(0,1)$; this choice makes the terms $A_F$ cancel after summation. Since
$2\Delta_F\bar X_F\ge-q\Delta_F^2-\bar X_F^2/q$, we get $(1-q)\Delta_F^2\le s_F^2-A_F+\bar X_F^2/q$. Each point lies
in $\binom{n-1}{d-1}$ sets $F$ and each pair of points in $\binom{n-2}{d-2}$. Since $\sum_{p\ne p'}X_pX_{p'}=-\sum_pX_p^2$
and $\binom{n-1}{d-1}-\binom{n-2}{d-2}=\binom{n-2}{d-1}=\frac{n-d}{n-1}\binom{n-1}{d-1}$,
\[
\sum_F\bar X_F^2=\frac1{d^2}\binom{n-2}{d-1}\sum_pX_p^2=\frac qd\binom{n-1}{d-1}\sum_pX_p^2=q\sum_FA_F .
\]
Summing over $F$ gives $(1-q)\sum_F\Delta_F^2\le\sum_Fs_F^2$, and $\frac1{1-q}=\frac{d(n-1)}{n(d-1)}=1+\theta_{n,d}$.
\end{proof}

Put $L_H=s_H+\Delta_H$ and $U_H=s_H-\Delta_H$. By Lemma~\ref{lem:localization}(i), the slab of $H$ in $\ball^d$
reaches heights from $\bar t-L_H-\eps$ to $\bar t+U_H+\eps$. So, by Bang's plank theorem, covering a ball below the
mean height and one above it needs many large $L_H$ and many large $U_H$.

\begin{lemma}[Two balls]\label{lem:two-caps}
For every unit vector $v$: if $\eps<1$, then
\[
  \sum_{H\in\mathcal H_P}(s_H^2+\Delta_H^2)>\frac1{6\eps}\bigl(1-\eps^2-2\eps^3\bigr).
\]
\end{lemma}

\begin{proof}
\emph{Claim.} For every $j\ge1$ with $(2j-1)\eps<1+\bar t$, at least $j$ hyperplanes $H\in\mathcal H_P$ have
$L_H\ge1+\bar t-(2j-1)\eps$.

\emph{Proof of the claim.} Let $0<a<1+\bar t-(2j-1)\eps$, let $N_a$ be the number of $H$ with $L_H\ge a$, and put
$R=\frac12(1+\bar t-a-\eps)$. Then $R>(j-1)\eps\ge0$ by the choice of $a$, and $R<1$ since $\bar t\le1$ and
$a,\eps>0$. So the ball $Q=\{x:|x+(1-R)v|\le R\}$ lies in $\ball^d$, and $t(x)\le2R-1=\bar t-a-\eps$ for $x\in Q$.
Let $y\in Q$ be within $\eps$ of some $H$ with $L_H<a$. Then Lemma~\ref{lem:localization}(i) gives
$t(y)\ge\tau_H-s_H-\eps=\bar t-L_H-\eps>\bar t-a-\eps$, which is impossible. So the closed $\eps$-slabs around the
$N_a$ hyperplanes with $L_H\ge a$ cover $Q$. The map $x\mapsto(x+(1-R)v)/R$ takes $Q$ onto $\ball^d$ and these
slabs to slabs of half-width $\eps/R$. Since $Q\ne\emptyset$, $N_a\ge1$, and Lemma~\ref{lem:bang} gives
$N_a\ge R/\eps>j-1$, that is, $N_a\ge j$. This holds for every such $a$, and $\mathcal H_P$ is finite; so the claim
follows.

\emph{Summation.} Let $\Xi(\alpha)=\sum_{j\ge1}\bigl((\alpha-(2j-1)\eps)_+\bigr)^2$ for
$\alpha\ge0$, where $x_+=\max\{x,0\}$ and $x_+^2=(x_+)^2$. List the $L_H$ in decreasing order. By the claim, the
$j$th exists and is at least $1+\bar t-(2j-1)\eps>0$ for every $j\ge1$ with $(2j-1)\eps<1+\bar t$; so
$\sum_H(L_H)_+^2\ge\Xi(1+\bar t)$. Replacing $v$ by $-v$ keeps every $s_H$ and negates $\bar t$ and every $\Delta_H$, so it
swaps $L_H$ and $U_H$; hence likewise $\sum_H(U_H)_+^2\ge\Xi(1-\bar t)$. Since $|\bar t|\le1$ and $\Xi$ is
convex, $\Xi(1+\bar t)+\Xi(1-\bar t)\ge2\Xi(1)$. Since $s_H\ge0$,
$(L_H)_+^2+(U_H)_+^2\le(s_H+|\Delta_H|)^2+(s_H-|\Delta_H|)^2=2(s_H^2+\Delta_H^2)$. Hence
$\sum_H(s_H^2+\Delta_H^2)\ge\Xi(1)$. Let $J$ be the largest $j$ with $(2j-1)\eps<1$; then $J\ge1$ and
$1-\eps\le2J\eps<1+\eps$, and $\Xi(1)=\sum_{j\le J}(1-b_j)^2$ with $b_j=(2j-1)\eps$. We have
$\int_{b_j-\eps}^{b_j+\eps}(1-x)^2\,dx=2\eps(1-b_j)^2+\frac23\eps^3$, and these intervals tile
$[0,2J\eps]\supseteq[0,1-\eps]$. So
\[
\tfrac13(1-\eps^3)=\int_0^{1-\eps}(1-x)^2\,dx\le2\eps\,\Xi(1)+\tfrac23J\eps^3<2\eps\,\Xi(1)+\tfrac13(1+\eps)\eps^2,
\]
and $\Xi(1)>\frac1{6\eps}(1-\eps^2-2\eps^3)$.
\end{proof}

\begin{lemma}[Second moments]\label{lem:second-moment}
With the standing notation of this section,
\begin{equation}\label{eq:second-moment}
K\eps-\frac1{K\eps}>\frac{1-\eps^2-2\eps^3}{6(2+\theta_{n,d})}.
\end{equation}
\end{lemma}

\begin{proof}
If $\eps\ge1$, the left side is nonnegative, since $K\eps\ge1$, and the right side is negative. So let $\eps<1$, and
take $v$ as in Lemma~\ref{lem:tilt}.

\emph{Tilts.} For every $F$, $s_F^2=1-\cos^2\psi_F$. By Cauchy--Schwarz and~\eqref{eq:tilt},
$\sum_F\cos^2\psi_F\ge\frac1K\bigl(\sum_F\cos\psi_F\bigr)^2\ge\frac1{K\eps^2}$, so
\begin{equation}\label{eq:sm-tilt}
\sum_Fs_F^2\le K-\frac1{K\eps^2}=\frac1\eps\Bigl(K\eps-\frac1{K\eps}\Bigr).
\end{equation}

\emph{Conclusion.} For each $H\in\mathcal H_P$ choose an independent $F_H$ with $H(F_H)=H$. Distinct hyperplanes
get distinct sets, and $(s_H,\Delta_H)=(s_{F_H},\Delta_{F_H})$; since all terms are nonnegative, this gives the second
inequality of~\eqref{c3:chain}. The others are Lemmas~\ref{lem:two-caps} and~\ref{lem:incidences}
and~\eqref{eq:sm-tilt}, and the two ends of~\eqref{c3:chain} give~\eqref{eq:second-moment}.
\end{proof}

\begin{proposition}[Theorem~\ref{thm:A}(a)]\label{prop:alld}
For all $n>d\ge2$, $\binom nd\lambda_d(n)\ge1+\frac1{36}$.
\end{proposition}

\begin{proof}
Let $P\subset\ball^d$ be an $n$-point set with $\eps=\rho(P)<\infty$; sets with $\rho(P)=\infty$ do not affect
$\lambda_d(n)$. By Lemma~\ref{lem:tilt}, $\eps>0$. Suppose that $K\eps<\frac{37}{36}$, so that $\eps<r:=\frac{37}{36K}$.
Since $x\mapsto x-1/x$ is increasing on $(0,\infty)$, the left side of~\eqref{eq:second-moment} is less than
$\frac{37}{36}-\frac{36}{37}=\frac{73}{1332}<0.0549$. Since $1-\eps^2-2\eps^3$ decreases in $\eps>0$, the right side is
larger than $(1-r^2-2r^3)/(6(2+\theta_{n,d}))$, and we show that this is at least $0.0549$, a contradiction.
\begin{itemize}[nosep,leftmargin=*]
  \item $d\ge3$: here $K\ge d+1\ge4$, so $r\le\frac{37}{144}<0.257$ and $1-r^2-2r^3>0.899$; and
    $\theta_{n,d}<\frac1{d-1}\le\frac12$, so $6(2+\theta_{n,d})<15$. The quotient exceeds $\frac{0.899}{15}>0.0599$.
  \item $d=2$, $n\ge7$: here $K\ge21$, so $r\le\frac{37}{756}<0.049$ and $1-r^2-2r^3>0.997$; and
    $\theta_{n,2}=\frac{n-2}n<1$, so $6(2+\theta_{n,2})<18$. The quotient exceeds $\frac{0.997}{18}>0.0553$.
  \item $d=2$, $3\le n\le6$: here $(K,\theta_{n,2})=(3,\frac13),(6,\frac12),(10,\frac35),(15,\frac23)$, and the quotient
    is larger than $0.0573$, $0.0640$, $0.0632$ and $0.0621$, respectively.
\end{itemize}
So $K\eps\ge\frac{37}{36}$, and taking the infimum over $P$ gives the claim. All these comparisons were also checked in
exact rational arithmetic.
\end{proof}

\begin{corollary}\label{cor:bang-large-n}
For $d\ge2$, $\liminf_{n\to\infty}\binom nd\lambda_d(n)\ge\bangc_d$, where $\bangc_d$ is the positive root of
$x-\frac1x=\frac{d-1}{6(2d-1)}$. Thus $\bangc_d\ge\bangc_2=\frac{1+\sqrt{1297}}{36}>1+\frac1{36}$, and
$\bangc_d$ increases to $\frac{1+\sqrt{577}}{24}>1+\frac1{24}$ as $d\to\infty$.
\end{corollary}

\begin{proof}
Fix $d$ and put $g=\frac{d-1}{6(2d-1)}$. Since $\theta_{n,d}<\frac1{d-1}$, we have
$6(2+\theta_{n,d})<6\bigl(2+\frac1{d-1}\bigr)=\frac1g$. Let $n$ be so large that $K\ge4$, put
$c_K=(1-4K^{-2}-16K^{-3})g$, and let $x_K=\frac12\bigl(c_K+\sqrt{c_K^2+4}\bigr)$ be the positive root of
$x-\frac1x=c_K$. The map $x\mapsto x-\frac1x$ is increasing on $(0,\infty)$ and takes the value $\frac32$ at $2$.
Since $c_K<g<\frac1{12}<\frac32$, it follows that $x_K<2$.

Let $P$ be an $n$-point set with $\eps=\rho(P)<\infty$; we show $K\eps>x_K$. This is clear if $K\eps\ge2$. If
$K\eps<2$, then $\eps<2/K$, so $1-\eps^2-2\eps^3>1-4K^{-2}-16K^{-3}\ge\frac12$. Then Lemma~\ref{lem:second-moment}
gives $K\eps-\frac1{K\eps}>c_K$, that is, $K\eps>x_K$. Hence $K\lambda_d(n)\ge x_K$. As $n\to\infty$, $c_K\to g$
and $x_K\to\frac12\bigl(g+\sqrt{g^2+4}\bigr)=\bangc_d$, which proves the first claim.

For the values: $g$ increases to $\frac1{12}$ as $d\to\infty$, and $\bangc_d$ increases with $g$; $g=\frac1{18}$ for
$d=2$; and $\sqrt{1297}>36$ and $\sqrt{577}>24$.
\end{proof}

\subsection{Near-central configurations: a barrier}\label{sec:barrier}

All three parts of the Barrier Theorem follow from Proposition~\ref{prop:nearcentral}, a direct consequence
of~\cite[Corollary~1.15]{GKP}: spherical segments
(closed geodesic neighbourhoods of sections of $\Sph^{d-1}$ by affine hyperplanes, of width twice the radius of the
neighbourhood~\cite[Definition~1.14]{GKP}) that cover $\Sph^{d-1}$ have total width at least $\pi$.
Here $\{x\in\Sph^{d-1}:\phi_-\le\angle(x,u)\le\phi_+\}$, with $|u|=1$ and $0\le\phi_-\le\phi_+\le\pi$, has
\emph{width} $\phi_+-\phi_-$. For $0\le\eps<1$ and $\mu\ge0$ put
\begin{equation}\label{c3:weps}
w_\eps(\mu)=\arccos(\min(1,\mu-\eps))-\arccos(\min(1,\mu+\eps)).
\end{equation}
A closed $\eps$-slab at distance $\mu\le1-\eps$ from the centre meets $\Sph^{d-1}$ in a segment of width
$w_\eps(\mu)$, which grows from $2\arcsin\eps$ at $\mu=0$ to $2\arcsin\sqrt\eps$ at $\mu=1-\eps$
(Lemma~\ref{c3:width}). So slabs far from the centre are more efficient, and the bound of the zone theorem~\cite{JP} survives
if few spanned hyperplanes are far from the centre.

\begin{lemma}\label{c3:width}
Let $0\le\eps<1$.
\begin{enumerate}[label=(\roman*)]
  \item The function $w_\eps$ is nondecreasing on $[0,1-\eps]$ and nonincreasing on $[1-\eps,\infty)$. So $0\le w_\eps\le w_\eps(1-\eps)=2\arcsin\sqrt\eps$.
  \item If $\eps>0$ and $0\le\mu<1-\eps$, then $w_\eps(\mu)=2\eps/\sqrt{1-y^2}$ for some $y$ with $|y-\mu|<\eps$.
\end{enumerate}
\end{lemma}

\begin{proof}
Since $\arccos$ is decreasing, $w_\eps\ge0$. On $[0,1-\eps]$, $w_\eps(\mu)=\arccos(\mu-\eps)-\arccos(\mu+\eps)$ is
continuous. On $[0,1-\eps)$ its derivative $(1-(\mu+\eps)^2)^{-1/2}-(1-(\mu-\eps)^2)^{-1/2}$ is nonnegative, since
$|\mu+\eps|\ge|\mu-\eps|$. On $[1-\eps,\infty)$, $w_\eps(\mu)=\arccos(\min(1,\mu-\eps))$ is nonincreasing. Hence
$w_\eps\le w_\eps(1-\eps)=\arccos(1-2\eps)=2\arcsin\sqrt\eps$. For~(ii), apply the mean value theorem to $\arccos$,
whose derivative is $-(1-y^2)^{-1/2}$, on $[\mu-\eps,\mu+\eps]\subset(-1,1)$.
\end{proof}

\begin{proposition}[Slabs near and far from the centre]\label{prop:nearcentral}
Let $d\ge2$ and $0\le\eps<1$. If the closed $\eps$-slabs around the hyperplanes of a finite family $\mathcal H$ in
$\R^d$ cover $\Sph^{d-1}$, then
\[
  \sum_{H\in\mathcal H}w_\eps(\dist(0,H))\ \ge\ \pi .
\]
\end{proposition}

\begin{proof}
Finitely many hyperplanes do not cover $\Sph^{d-1}$, so $\eps>0$. Write the slab around $H$ as
$\{x:|\ip xu-m|\le\eps\}$ with $|u|=1$ and $m=\dist(0,H)\ge0$. A slab with $m-\eps\ge1$ meets $\Sph^{d-1}$ at most
in $u$. The other slabs are closed and cover the complement of a finite set, which is dense in $\Sph^{d-1}$; so they
cover $\Sph^{d-1}$. Each of them has $-1<m-\eps<1$, since $m\ge0$ and $\eps<1$. It meets $\Sph^{d-1}$ in
$\{x:\phi_-\le\angle(x,u)\le\phi_+\}$, where $\phi_+=\arccos(m-\eps)\in(0,\pi)$ and
$\phi_-=\arccos(\min(1,m+\eps))\in[0,\phi_+)$. Let $\phi_0=(\phi_-+\phi_+)/2\in(0,\pi)$ and
$H'=\{\ip xu=\cos\phi_0\}$, so that $\Sph^{d-1}\cap H'=\{x:\angle(x,u)=\phi_0\}$. The geodesic distance from
$x\in\Sph^{d-1}$ to $\Sph^{d-1}\cap H'$ is $|\angle(x,u)-\phi_0|$: it is at least this by the triangle inequality for
angles, with equality along a great circle through $u$ and $x$. So the slab meets $\Sph^{d-1}$ in the closed geodesic
$(\phi_+-\phi_-)/2$-neighbourhood of $\Sph^{d-1}\cap H'$, that is, a spherical segment of width
$\phi_+-\phi_-=w_\eps(m)$~\cite[Definition~1.14]{GKP}. Segments covering $\Sph^{d-1}$ have total width at least
$\pi$~\cite[Corollary~1.15]{GKP}. For $d=2$ this is elementary: each segment here is two possibly abutting arcs of
$\Sph^1$, each as long as its width, so the total width is at least $2\pi/2=\pi$. The discarded slabs add terms
$w_\eps\ge0$.
\end{proof}

\begin{proof}[Proof of the Barrier Theorem]
Write $\eps_i=\rho(P_i)$ and $w_i=w_{\eps_i}$; here $\eps_i>0$, since finitely many hyperplanes do not cover
$\ball^d$. If $\eps_i<1$, the closed $\eps_i$-slabs around the hyperplanes of
$\mathcal H_{P_i}$ cover $\ball^d\supset\Sph^{d-1}$, and Proposition~\ref{prop:nearcentral} gives
\begin{equation}\label{c3:barrier-sum}
\sum_{H\in\mathcal H_{P_i}}w_i(\dist(0,H))\ge\pi .
\end{equation}
By Lemma~\ref{c3:width}(i), all terms are nonnegative, a hyperplane at distance at most $\mu'\le1-\eps_i$ from the
centre contributes at most $w_i(\mu')$, and every hyperplane contributes at most $2\arcsin\sqrt{\eps_i}$.

\emph{Part~(a).} Here $n$, and so $K$, are fixed, and $\delta_i\to0$. Pass to a subsequence with $\eps_i\to\eps_*=\liminf_i\eps_i$, and assume
$\eps_*<1$; otherwise there is nothing to prove. For large $i$, $\eps_i+\delta_i<1$. Then each of the at most $K$
terms of~\eqref{c3:barrier-sum} is at most $w_i(\delta_i)$, so
\[
\pi\le Kw_i(\delta_i)=K\bigl[\arccos(\delta_i-\eps_i)-\arccos(\delta_i+\eps_i)\bigr].
\]
The bracket tends to $\arccos(-\eps_*)-\arccos(\eps_*)=2\arcsin\eps_*$. So $2K\arcsin\eps_*\ge\pi$, that is,
$\eps_*\ge\sin(\pi/(2K))$.

\emph{Part~(b), Step~1: set-up.} Let $K_i=\binom{n_i}d$, let $h_i=o(n_i^{d/2})$ be the number of spanned
hyperplanes of $P_i$ farther than $\delta$ from the centre, and let $C_*=\liminf_iK_i\eps_i$, which we may assume
finite. Pass to a subsequence with $K_i\eps_i\to C_*$; then $K_i\eps_i\le C_*+1$ for large $i$. Since
$K_i\ge(n_i/d)^d\to\infty$, $\eps_i\to0$; so $\eps_i<1-\delta$ for large $i$.

\emph{Step~2: splitting the sum.} In~\eqref{c3:barrier-sum}, each of the at most $K_i$ hyperplanes within $\delta$
of the centre contributes at most $w_i(\delta)$, and each of the $h_i$ others at most $2\arcsin\sqrt{\eps_i}$. So
\begin{equation}\label{c3:split}
\pi\le K_iw_i(\delta)+2h_i\arcsin\sqrt{\eps_i}.
\end{equation}

\emph{Step~3: the far hyperplanes.} Since $\arcsin$ is convex on $[0,1]$, $2\arcsin y\le\pi y$ for $0\le y\le1$. So
the last term of~\eqref{c3:split} is at most $\pi h_i\sqrt{\eps_i}\le\pi\sqrt{C_*+1}\,d^{d/2}h_in_i^{-d/2}$, which
tends to $0$.

\emph{Step~4: the near hyperplanes.} By Lemma~\ref{c3:width}(ii), $w_i(\delta)=2\eps_i/\sqrt{1-y_i^2}$ for some
$y_i$ with $|y_i-\delta|<\eps_i$. With~\eqref{c3:split} and Step~3,
\[
K_i\eps_i\ \ge\ \tfrac12\sqrt{1-y_i^2}\,\bigl(\pi-2h_i\arcsin\sqrt{\eps_i}\bigr)\ \longrightarrow\ \tfrac\pi2\sqrt{1-\delta^2},
\]
so $C_*\ge\frac\pi2\sqrt{1-\delta^2}$.

\emph{The version of~(b) for points.} Let at most $k_i=o(\sqrt{n_i})$ points of $P_i$ be
farther than $\delta$ from the centre. A spanned hyperplane farther than $\delta$ from the centre contains only such
points, so there are at most $\binom{k_i}d\le k_i^d/d!=o(n_i^{d/2})$ of them, and~(b) applies.

\emph{Part~(c).} For $\delta'\in(\delta,1)$ and large $i$, no spanned hyperplane is farther than $\delta'$ from the centre, so the count in~(b) is
eventually $0$. So~(b) holds with $\delta'$ in place of $\delta$; let $\delta'\downarrow\delta$.
\end{proof}

Corollary~\ref{cor:barrier} needs only that most spanned hyperplanes tend to the centre and few to the
boundary.

\begin{corollary}[A further barrier bound]\label{cor:barrier}
Let $d\ge2$, let $n_i\to\infty$, and let $P_i\subset\ball^d$ be $n_i$-point sets. Suppose that, for every $\eta>0$,
at most $o(n_i^d)$ spanned hyperplanes of $P_i$ are farther than $\eta$ from the centre, and that, for some
$c_0\in(0,1)$, at most $o(n_i^{d/2})$ are farther than $1-c_0$. Then $\liminf_i\binom{n_i}d\rho(P_i)\ge\frac\pi2$.
\end{corollary}

\begin{proof}
Define $\eps_i$, $w_i$, $K_i$ and $C_*$ as in the proof of the Barrier Theorem, assume $C_*<\infty$, and pass to the
subsequence of Step~1 there; so $K_i\eps_i\le C_*+1$ for large $i$, and $\eps_i\to0$. Fix $\eta\in(0,1-c_0)$. For
large $i$, $\eps_i<c_0/2$, so $\eps_i<1-\eta$ and $1-c_0<1-\eps_i$. (1)~At most $K_i$ are within $\eta$ of the centre; each contributes at most $w_i(\eta)$
to~\eqref{c3:barrier-sum}. (2)~At most $h_i'$ are at distance in $(\eta,1-c_0]$, where $h_i'=o(n_i^d)$ is the number
of spanned hyperplanes farther than $\eta$; each contributes at most $w_i(1-c_0)$. (3)~At most $h_i''=o(n_i^{d/2})$
are farther than $1-c_0$; each contributes at most $2\arcsin\sqrt{\eps_i}$. So
$\pi\le K_iw_i(\eta)+h_i'w_i(1-c_0)+2h_i''\arcsin\sqrt{\eps_i}$. The last term tends to $0$, as in Step~3. By Lemma~\ref{c3:width}(ii), $w_i(1-c_0)=2\eps_i/\sqrt{1-y_i^2}$ for some
$y_i$ with $|y_i-(1-c_0)|<\eps_i<c_0/2$. Since $c_0<1$, this gives $-(1-c_0/2)<1-\frac32c_0<y_i<1-c_0/2$. So
\[
h_i'w_i(1-c_0)\le\frac{2h_i'\eps_i}{\sqrt{1-(1-c_0/2)^2}}\le\frac{2(C_*+1)}{\sqrt{1-(1-c_0/2)^2}}\cdot\frac{h_i'}{K_i},
\]
which tends to $0$, since $h_i'=o(n_i^d)$ and $K_i\ge(n_i/d)^d$. Hence $\pi\le K_iw_i(\eta)+o(1)$, and the argument
of Step~4, with $\eta$ in place of $\delta$, gives $C_*\ge\frac\pi2\sqrt{1-\eta^2}$. Let $\eta\downarrow0$.
\end{proof}

\begin{corollary}[Hyperplanes far from the centre]\label{cor:barrier-contra}
For every $\eps_0\in(0,1)$ there are $\delta_0=\delta_0(d,\eps_0)>0$,
$c=c(d,\eps_0)>0$ and $n_1=n_1(d,\eps_0)$ with the following property. Let $P\subset\ball^d$ be an $n$-point set,
$n>d$, with
\begin{equation}\label{c3:contra-hyp}
\rho(P)\le(1-\eps_0)\sin\frac\pi{2K}.
\end{equation}
Then $P$ has a spanned hyperplane farther than $\delta_0$ from the centre, and at least $cn^{d/2}$ of them if
$n\ge n_1$. For $n=d+1$ this concerns Conjecture~\ref{conj:simplex}. For Conjecture~\ref{conj:asymp}: if $0<\eps_1<1$ and $K\rho(P)\le(1-\eps_1)\frac\pi2$,
then~\eqref{c3:contra-hyp} holds with $\eps_0=\eps_1/2$ for $n$ large in terms of $d$ and $\eps_1$, since
$K\sin(\pi/(2K))\to\frac\pi2$.
\end{corollary}

\begin{proof}
Under~\eqref{c3:contra-hyp}, $K\rho(P)\le(1-\eps_0)K\sin(\pi/(2K))<(1-\eps_0)\frac\pi2$, as $\sin x<x$ for $x>0$.

\emph{One hyperplane.} If no $\delta_0>0$ works, then for each $i\ge1$ some $n_i$-point set $P_i\subset\ball^d$ with
$n_i>d$ satisfies~\eqref{c3:contra-hyp}, with $K_i=\binom{n_i}d$ in place of $K$, and has all its spanned hyperplanes
within $1/i$ of the centre. If some value $n'$ equals $n_i$ for infinitely many $i$, Barrier Theorem~(a) along these
$i$, with $\delta_i=1/i$, gives $\liminf\rho(P_i)\ge\sin(\pi/(2K'))$ with $K'=\binom{n'}d$, which
contradicts~\eqref{c3:contra-hyp}. Otherwise $n_i\to\infty$, and Barrier Theorem~(c) with $\delta=0$ and
$\delta_i=1/i$ gives $\liminf_iK_i\rho(P_i)\ge\frac\pi2$; this contradicts
$K_i\rho(P_i)<(1-\eps_0)\frac\pi2$. So some $\delta_0>0$ works, and so does every smaller one; we take one with
$\sqrt{1-\delta_0^2}>1-\eps_0$.

\emph{Many hyperplanes.} If no $c>0$ and $n_1$ work for this $\delta_0$, then for each $i\ge1$ some $n_i$-point set
$P_i\subset\ball^d$ with $n_i>d$ and $n_i\ge i$ satisfies~\eqref{c3:contra-hyp} and has fewer than $n_i^{d/2}/i$
spanned hyperplanes farther than $\delta_0$ from the centre. Barrier Theorem~(b) with $\delta=\delta_0$ gives
$\liminf_iK_i\rho(P_i)\ge\frac\pi2\sqrt{1-\delta_0^2}>(1-\eps_0)\frac\pi2$, which again contradicts
$K_i\rho(P_i)<(1-\eps_0)\frac\pi2$.
\end{proof}

\begin{remark}[Four points]\label{rem:square}
For $d=2$ and $n=4$, the natural extension $\lambda_d(n)=\sin(\pi/(2\binom nd))$ of Conjecture~\ref{conj:simplex}
fails, although it holds for near-central sets in the limit, by Barrier Theorem~(a). The square $P$ with vertices
$(\pm a,\pm a)$, $a=1/\sqrt{10+4\sqrt2}$, has $\rho(P)=a<0.2528<0.2588<\sin(\pi/12)=(\sqrt6-\sqrt2)/4$. Indeed, the symmetry group of $P$ permutes
its six lines $x_1=\pm a$, $x_2=\pm a$, $x_2=\pm x_1$. So it suffices to take $x\in\ball^2$ with $0\le x_2\le x_1$
and to check the lines $x_2=a$ and $x_2=x_1$. If $x$ is farther than $a$ from both, then $x_2>2a$ and
$x_1>x_2+\sqrt2\,a$, so $|x|^2>(4+(2+\sqrt2)^2)a^2=1$. So $\rho(P)\le a$, with equality at $(0,1)$, whose distances
to the six lines are $a,a,1-a,1+a,1/\sqrt2,1/\sqrt2$. Thus $\lambda_2(4)\le a$, while
Theorem~\ref{thm:A}(a) gives only $\lambda_2(4)\ge\frac16(1+\frac1{36})=\frac{37}{216}>0.171$.
\end{remark}
\section{Simplices}\label{sec:simplices}

This section proves lower bounds for simplices, $n=d+1$, to be compared with the upper bound ${\sin(\pi/(2(d+1)))}$ of
Corollary~\ref{cor:simplex}.

\subsection{Three points in the plane}\label{sec:three}

The side lines of a triangle in $\ball^2$ cut the unit circle into at most six arcs (Figure~\ref{fig:sixarc}), and
we find one whose midpoint is at distance at least $\frac12$ from all three lines. The distance from an arc midpoint
to a side line is $2\varsigma(c)\varsigma(w-c)$, where $\varsigma(u)=\sin(\pi u)$, $2\pi c\le2\pi(w-c)$ are the angles
from the midpoint to the endpoints of that line's chord, and $2\pi w$ is the total angle of three consecutive arcs,
among them the midpoint's. Lemma~\ref{c4:lem:sine} bounds this product below by $\frac14$ on a hexagon in the
$(c,w)$-plane, and Lemma~\ref{lem:sixarc}, which does not involve the geometry, gives an arc whose midpoint lies in the
hexagon for all three lines.

\begin{lemma}[Sine products]\label{c4:lem:sine}
Let $\varsigma(u)=\sin(\pi u)$. If $c\le\frac w2$, $w\le1$ and
\begin{equation}\label{eq:sixarc-star}
  12c\ge1,\qquad 2c+2w\ge1,\qquad 6c+w\ge1,\qquad 3w\le12c+1,
\end{equation}
then $\varsigma(c)\varsigma(w-c)\ge\frac14$.
\end{lemma}

\begin{proof}
These conditions define the convex hexagon with vertices
\[
  (\tfrac16,\tfrac13),\quad(\tfrac1{10},\tfrac25),\quad(\tfrac1{12},\tfrac12),\quad(\tfrac1{12},\tfrac23),
  \quad(\tfrac16,1),\quad(\tfrac12,1),
\]
on which $0<c\le w-c<1$. At the last vertex $\varsigma(c)\varsigma(w-c)=1$. At the others, since
$\varsigma(u)=\varsigma(1-u)$, the pairs $\{c,w-c\}$ reduce to $\{\frac16,\frac16\}$, $\{\frac1{10},\frac3{10}\}$ and
$\{\frac1{12},\frac5{12}\}$. Here $\sin\frac\pi6=\frac12$, $\sin\frac\pi{10}\sin\frac{3\pi}{10}=\frac{\sqrt5-1}4\cdot\frac{\sqrt5+1}4$ and
$\sin\frac\pi{12}\sin\frac{5\pi}{12}=\frac12\sin\frac\pi6$, so $\varsigma(c)\varsigma(w-c)=\frac14$ at these vertices.
The function $\log\varsigma$ is concave on $(0,1)$, with second derivative $-\pi^2/\sin^2(\pi u)$. So
$\log\varsigma(c)+\log\varsigma(w-c)$ is concave on the hexagon; a concave function on a compact convex polygon attains
its minimum at a vertex, so it is at least $\log\frac14$ there.
\end{proof}

If the arc of the midpoint has angle $2\pi\alpha$, then $c\ge\frac\alpha2$. With $c=\frac\alpha2$, the
conditions~\eqref{eq:sixarc-star} read $6\alpha\ge1$, $\alpha+2w\ge1$, $3\alpha+w\ge1$ and $3w\le6\alpha+1$: the
conditions~\eqref{eq:sixarc-G} of the next lemma.

\begin{lemma}[Six arcs]\label{lem:sixarc}
Let $t_0,\dots,t_5\ge0$ with $t_0+\dots+t_5=1$, indices mod~$6$, and let $w_i=t_i+t_{i+1}+t_{i+2}$. We call the $w_i$
\emph{blocks}; $w_{k-2}$, $w_{k-1}$ and $w_k$ are the three blocks containing $t_k$. Then there is $k$ such that
$\alpha=t_k$ satisfies
\begin{equation}\label{eq:sixarc-G}
  6\alpha\ge1\quad\text{and, for }w=w_{k-2},w_{k-1},w_k\text{:}\quad 3w\le6\alpha+1,\quad \alpha+2w\ge1,\quad 3\alpha+w\ge1.
\end{equation}
\end{lemma}

\begin{proof}
Write a block containing $t_k$ as $w=\alpha+u$, where $u$ is the sum of its other two entries, and let $v=1-w$ be the
sum of the three $t_i$ outside it. Then the last two conditions in~\eqref{eq:sixarc-G} say $v\le2\alpha+u$ and
$v\le3\alpha$, that is, $v\le2\alpha+\min(\alpha,u)$. Given $6\alpha\ge1$, these two conditions hold if $w\ge\frac12$,
since then $v\le\frac12\le3\alpha$ and $v\le\frac12\le w=\alpha+u\le2\alpha+u$.

\emph{A large arc.} Suppose first that $\alpha=\max_it_i\ge\frac13$, and choose $k$ with $t_k=\alpha$. Then
$6\alpha\ge2$, and every block satisfies $3w\le3\le6\alpha+1$. Each of the three blocks containing $t_k$ satisfies
$w\ge\alpha\ge\frac13$, so $v=1-w\le\frac23\le2\alpha\le2\alpha+\min(\alpha,u)$. So $k$ satisfies~\eqref{eq:sixarc-G}.
From now on $t_i<\frac13$ for all $i$.

\emph{Normalization.} The statement is invariant under shifting the indices and under the reversal
$t_i\mapsto t_{2-i}$, which maps $w_i$ to $w_{-i}$ and the blocks containing $t_k$ to those containing $t_{2-k}$. So
we may assume $w_0\ge w_i$ for all $i$ and, since the reversal exchanges $t_0$ and $t_2$ and fixes $w_0$, also
$t_0\ge t_2$. Write $(t_0,\dots,t_5)=(p,q,r,x,y,z)$ and $h=3p+2(y+z)-1$. The normalized $t$ form the union of the four
pieces
\[
  \text{I: }q\ge p;\qquad\text{II: }p\ge q,\ h\ge0;\qquad\text{III: }p\ge q\ge r,\ h\le0;\qquad
  \text{IV: }p\ge r\ge q,\ h\le0,
\]
each also subject to the standing conditions $t\ge0$, $\sum_it_i=1$, $w_0\ge w_1,\dots,w_5$, $p\ge r$ and
$t_i<\frac13$. They cover all normalized $t$: if $q\ge p$ we are in I; otherwise either $h\ge0$ (II), or $h\le0$ and
$q\ge r$ (III), or $h\le0$ and $r\ge q$ (IV). Here $w_0\ge w_i$ reads $p\ge x$, $p+q\ge x+y$, $p+q+r\ge\frac12\ge x+y+z$, $q+r\ge y+z$ and $r\ge z$.
We show that~\eqref{eq:sixarc-G} holds with $k=1$ on I and III, $k=0$ on II and $k=2$ on IV. This $k$ lies in the
heaviest block $w_0$, so that $w_0\ge\frac12$ is a block containing $t_k$; off II, $k$ is the index of $\max(q,r)$.

\emph{Pieces I and II.} Let $\alpha=\max(p,q,r)$, that is, $\alpha=q$ in I and $\alpha=p$ in II. Then
$3\alpha\ge w_0\ge\frac12$, so $6\alpha\ge1$, and every block satisfies $3w\le3w_0\le9\alpha<6\alpha+1$.

\emph{Pieces III and IV.} Let $\alpha=\max(q,r)$, that is, $\alpha=q$ in III and $\alpha=r$ in IV. Here $h\le0$, which
reads $q+r+x\ge2p+y+z$. Hence $1-w_1=p+y+z\le w_1-p$, so $w_1\ge\frac12$. Since $x\le p$, it also gives
$q+r\ge p+y+z\ge x+y+z$. So $1-p=(q+r)+(x+y+z)\le2(q+r)\le4\alpha$, and $p<\frac13$ gives $6\alpha>1$. Every block
satisfies $3w\le3w_0\le3p+6\alpha<6\alpha+1$.

By the first paragraph, it remains to check $v\le2\alpha+\min(\alpha,u)$ for the blocks containing $t_k$ other than
$w_0$ and, in III and IV, $w_1$:
\begin{itemize}
\item I ($k=1$, $\alpha=q\ge p\ge r$): for $w_1=q+(r+x)$, $v=p+y+z\le q+(q+r)$ and $r\le\min(q,r+x)$; for
$w_5=q+(z+p)$, $v=r+x+y\le p+(p+q)\le2q+p$ and $p\le\min(q,z+p)$.
\item II ($k=0$, $\alpha=p$): for $w_4=p+(y+z)$, $v=q+r+x\le3p$ since $q,r,x\le p$, and $v\le2p+y+z$ is $h\ge0$; for $w_5=p+(z+q)$,
$v=r+x+y\le p+(p+q)$ and $q\le\min(p,z+q)$.
\item III ($k=1$, $\alpha=q\ge r$): the remaining block is $w_5=q+(z+p)$, where $z+p\ge q$. Since
$x+y\le x+y+z\le q+r$, we get $v=r+x+y\le r+(q+r)\le3q$.
\item IV ($k=2$, $\alpha=r\ge q$): the remaining block is $w_2=r+(x+y)$, and $v=p+q+z$. From $q+r\ge p+y+z$ we get
$v\le2q+r-y\le3r$, since $q\le r$ and $y\ge0$. From $q+r+x\ge2p+y+z$ we get $v\le2q+r+x-p-y\le2r+x+y$, since
$2q\le p+r$ and $y\ge0$.
\end{itemize}
\end{proof}

\begin{proposition}[Three points]\label{prop:three}
The three side lines of a triangle with vertices in $\ball^2$ cut the unit circle into at most six arcs, and the
midpoint of one of these arcs is at distance at least $\frac12$ from all three side lines. Moreover, $\rho(P)\ge\frac12$
for every set $P$ of three points of $\ball^2$, and $\lambda_2(3)=\frac12$, attained by the inscribed equilateral
triangle.
\end{proposition}

\begin{proof}
First let the vertices be noncollinear. We use two facts about points $X,Y,Z$ of the unit circle with $Y\ne Z$. If
either arc from $X$ to $Y$ has angle $2\pi u$, then $|XY|=2\varsigma(u)$. And $\dist(X,YZ)=\frac12|XY|\,|XZ|$, where
$YZ$ is the line through $Y$ and $Z$ (the \emph{chord identity}). Indeed, if $X\notin\{Y,Z\}$, the triangle $XYZ$ has
circumradius $1$, so $|XY|=2\sin\angle XZY$ by the law of sines, and $\dist(X,YZ)=|XZ|\sin\angle XZY$. If
$X\in\{Y,Z\}$, both sides are $0$.

\emph{Labelling the endpoints.} Each side line contains two vertices, so it meets $\ball^2$ in a chord with two
distinct endpoints, and any two of the three chords meet, at a common vertex. Two meeting chords $[A,A']$ and $[C,C']$
interleave: $C$ and $C'$ do not both lie in one open arc of the circle minus $\{A,A'\}$, since these arcs lie on
opposite sides of the line $AA'$. Fix one chord $[A,A']$. Then each other chord has an endpoint on each of the closed
counter-clockwise arcs from $A$ to $A'$ and from $A'$ to $A$; call them $D,D'$ for one chord and $E,E'$ for the other.
An endpoint equal to $A$ or $A'$ goes on the arc that does not contain the other endpoint of its chord. The other
endpoint is not $A$ or $A'$, since distinct side lines share at most one point. No point lies on all three side lines,
since these meet pairwise in the three distinct vertices; so $E\ne D'$ and $E'\ne D$. Name the two chords so that $D$ does not come after $E$ on the first arc and, if $D=E$,
$D'$ does not come after $E'$ on the second. If $D\ne E$, then $D'$ does not come after $E'$ either: otherwise $E$ and
$E'$ both lie in the open counter-clockwise arc from $D$ to $D'$, and the two chords would not meet. So
$(Q_0,\dots,Q_5)=(A,D,E,A',D',E')$, indices mod~$6$, lie in weak counter-clockwise order, and the chords are $[Q_k,Q_{k+3}]$, $k=0,1,2$. Let $2\pi t_k\ge0$ be the angle of the arc from $Q_k$ to $Q_{k+1}$, with $t_k=0$ if $Q_k=Q_{k+1}$. Then $t=(t_0,\dots,t_5)$ lies in the simplex $\mathcal T=\{t\in\R^6:t\ge0,\
t_0+\dots+t_5=1\}$.

\begin{figure}[t]
\centering
\figorbox{0.5\textwidth}{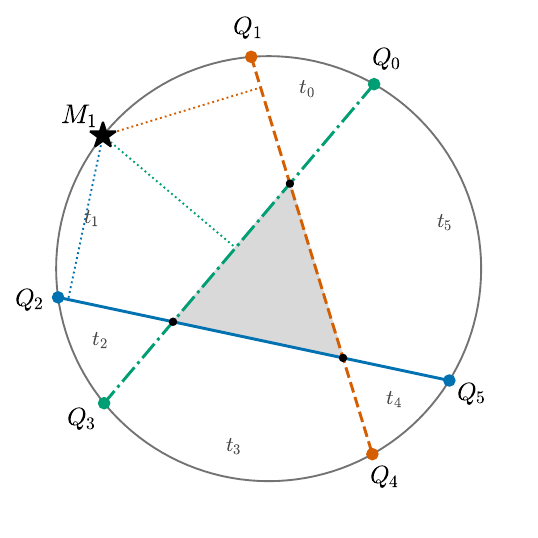}
\caption{The side lines of a triangle (shaded) cut the circle in chords $[Q_k,Q_{k+3}]$; the arc from $Q_k$ to
$Q_{k+1}$ has angle $2\pi t_k$. The midpoint $M_1$ of the arc from $Q_1$ to $Q_2$ is at distance at least $\frac12$
from all three lines (dotted perpendiculars).}
\label{fig:sixarc}
\end{figure}

\emph{The distances.} Let $M_k$ be the midpoint of the arc from $Q_k$ to $Q_{k+1}$. The arcs from $M_k$ to $Q_k$ and
to $Q_{k+1}$ have angle $2\pi\cdot\frac{t_k}2$. Counter-clockwise, those to $Q_{k+2}$ and $Q_{k+3}$ have angles
$2\pi$ times $\frac{t_k}2+t_{k+1}$ and $\frac{t_k}2+t_{k+1}+t_{k+2}$; clockwise, those to $Q_{k-1}$ and $Q_{k-2}$
have angles $2\pi$ times $\frac{t_k}2+t_{k-1}$ and $\frac{t_k}2+t_{k-1}+t_{k-2}$. So, by the two facts, the distances
from $M_k$ to the lines $Q_kQ_{k+3}$, $Q_{k+1}Q_{k-2}$ and $Q_{k+2}Q_{k-1}$ are $2F^1_k(t)$, $2F^2_k(t)$ and
$2F^3_k(t)$, where
\[
  F^1_k=\varsigma\big(\tfrac{t_k}2\big)\,\varsigma\big(\tfrac{t_k}2+t_{k+1}+t_{k+2}\big),\quad
  F^2_k=\varsigma\big(\tfrac{t_k}2\big)\,\varsigma\big(\tfrac{t_k}2+t_{k-1}+t_{k-2}\big),\quad
  F^3_k=\varsigma\big(\tfrac{t_k}2+t_{k-1}\big)\,\varsigma\big(\tfrac{t_k}2+t_{k+1}\big).
\]
So it suffices to show that every $t\in\mathcal T$ lies in one of the sets
\[
  \mathcal G_k=\{t\in\mathcal T:F^1_k(t),F^2_k(t),F^3_k(t)\ge\tfrac14\}.
\]
Then $t_k>0$, since $F^1_k(t)>0$, so $M_k$ is the midpoint of an arc of positive length.

\emph{Reduction to Lemma~\ref{lem:sixarc}.} The two arguments of $F^1_k$, $F^2_k$ and $F^3_k$ have sums $w_k$,
$w_{k-2}$ and $w_{k-1}$, the three blocks containing $t_k$, and both arguments are at least $\frac{t_k}2$. By
Lemma~\ref{lem:sixarc}, some $\alpha=t_k$ satisfies~\eqref{eq:sixarc-G}, which is~\eqref{eq:sixarc-star} at
$c=\frac\alpha2$. Since~\eqref{eq:sixarc-star} persists when $c$ increases, Lemma~\ref{c4:lem:sine}, applied with $c$
the smaller argument and $w$ the block, gives $t\in\mathcal G_k$; here $c\le\frac w2$ and $w\le1$. This proves the
first claim.

\emph{The rest.} For noncollinear points the spanned lines are the side lines, so $\rho\ge\frac12$. Three collinear
points span one line $L$, and the midpoint of the larger arc cut off by $L\cap\ball^2$ is at distance
$1+\dist(0,L)\ge1$ from it. Hence $\lambda_2(3)\ge\frac12$. For the inscribed equilateral triangle with vertices
$a_1,a_2,a_3$ the side lines are $\{\ip x{a_i}=-\frac12\}$. For $x\in\ball^2$ some $\ip x{a_i}$ lies in $[-1,0]$,
since $\sum_i\ip x{a_i}=0$ and $|\ip x{a_i}|\le1$; so $|\ip x{a_i}+\frac12|\le\frac12$, and $\rho\le\frac12$.
\end{proof}

\begin{remark}[Equality and asymptotic equality]\label{rem:boundary}
For $d=2$ the value $\frac12$ of Proposition~\ref{prop:three} is attained by the inscribed equilateral triangle and
approached by near-central triangles and by tiny triangles at a boundary point. Up to shifting
and reversing the indices, their arc vectors, or their limits, are $t=(\frac13,0,\frac13,0,\frac13,0)$, $t=(\frac16,\dots,\frac16)$ and
$t=(\frac13,\frac16,\frac16,\frac13,0,0)$. The side lines of near-central triangles (Corollary~\ref{cor:simplex}) tend to a regular pencil of three lines, with covering radius
$\sin\frac\pi6=\frac12$ (Section~\ref{sec:intro}), and those of tiny triangles at $b=(1,0)$ to the three lines through $b$ of directions $0$ and $\pm\frac\pi6$, the \emph{limit lines}.

\emph{Tiny triangles.} For $0<a\le2$ the triangle
$T_a=\{(1-a,0),b,(1-\frac a2,\frac a{2\sqrt3})\}$ lies in $\ball^2$, since $|1-a|\le1$ and its apex has
squared norm $1-a+\frac{a^2}3\le1$. Two side lines of $T_a$ are limit lines, and the third is parallel to one
at distance $\frac a2$. So, once the three limit lines have covering radius at most $\frac12$, we get
$\rho(T_a)\le\frac12+\frac a2$, and $\rho(T_a)\to\frac12$ as $a\to0$ by Proposition~\ref{prop:three}. Write $x\in\ball^2$
as $x=b+r(-\cos\theta,\sin\theta)$ with $r\ge0$ and $|\theta|\le\frac\pi2$, which is possible since its first
coordinate is at most $1$. By symmetry in the first axis we may assume $\theta\ge0$. Then $r\le2\cos\theta$, so the
distances from $x$ to the lines of directions $0$ and $-\frac\pi6$ are at most $\sin2\theta$ and
$|\sin(2\theta-\frac\pi6)-\frac12|$. The first is at most $\frac12$ if $\theta\le\frac\pi{12}$, and the second
otherwise, since then $0<2\theta-\frac\pi6\le\frac{5\pi}6$. Equality holds at $(\frac12,\frac{\sqrt3}2)$, at distances
$\frac{\sqrt3}2,1,\frac12$ from the lines of directions $0,\frac\pi6,-\frac\pi6$.
\end{remark}

\subsection{Near the extremal pencil}\label{sec:window}

Proposition~\ref{prop:window} proves the lower bound ${\sin(\pi/(2(d+1)))}$ of Conjecture~\ref{conj:simplex} in an
explicit neighbourhood of the extremal pencil, shown for $d=3$ in Figure~\ref{fig:d3}. Neither the conditions nor the
proofs use that the hyperplanes are spanned by points.

For an integer $K\ge3$ write $s_K=\sin(\pi/(2K))$, so that $2K\arcsin s_K=\pi$.
Throughout this subsection $d\ge2$ and $K=d+1=\binom{d+1}d$, the number of facet hyperplanes of a simplex in $\R^d$.
For $c\in\Sph^{d-1}$ and $-1<\tau<1$ let $C(c,\tau)=\{x\in\Sph^{d-1}:\ip xc\ge\tau\}$, the closed cap with centre
$c$ and angular radius $\arccos\tau=\frac\pi2-\arcsin\tau$.

\emph{The idea.} A hyperplane $H=\{y:\ip yu=m\}$ with $|u|=1$ gives two caps of points of the sphere at distance at
least $s_K$ from $H$, one on each side: $C(u,s_K+m)$ and $C(-u,s_K-m)$, when defined. We number the $2K$ caps of the $K$ hyperplanes
cyclically by $\Z_{2K}$ so that any $K$ consecutive caps, a \emph{window}, belong to the $K$ hyperplanes, one cap
each. A common point of the caps of a window is at distance at least $s_K$ from every hyperplane. Near the pencil the
caps of a window are spread along a half great circle, and at the pencil the two extreme caps of each window just
touch. We show that the two extreme caps of some window still meet (Step~1, an averaging argument,
Lemma~\ref{lem:opposite-caps}), and that the middle caps then contain any common point of these two (Step~2, the
linear condition~\eqref{eq:caps-G}).

\emph{Labellings.} Let $I$ be a set of $K$ indices for the hyperplanes. A \emph{labelling} is a pair $(\iota,\zeta)$
of a bijection $\iota:\{0,\dots,K-1\}\to I$ and signs $\zeta_0,\dots,\zeta_{K-1}\in\{1,-1\}$. For $k\in\Z_{2K}$ we
write $\iota(k)$ for the value of $\iota$ at the residue of $k$ mod $K$. We extend $\zeta$ to $\Z_{2K}$ by
$\zeta_{k+K}=-\zeta_k$ for $0\le k\le K-1$; then $\zeta_{k+K}=-\zeta_k$ for all $k\in\Z_{2K}$. Given
hyperplanes $H_i=\{y\in\R^d:\ip y{u_i}=m_i\}$, $i\in I$, with $|u_i|=1$, and a labelling, put
\begin{equation}\label{c4:eq:labels}
  c_k=\zeta_ku_{\iota(k)},\qquad \tau_k=s_K+\zeta_km_{\iota(k)}\qquad(k\in\Z_{2K}).
\end{equation}
Cap $k$ is $C_k=C(c_k,\tau_k)$, the cap of $H_{\iota(k)}$ on the side of the normal $c_k$. Caps $k$ and $k+K$ belong to
the same hyperplane, on opposite sides.

\emph{Admissible offsets.} For $|t|\le1-s_K$ put
\[
  \Delta(t)=\arcsin(s_K+t)-\arcsin(s_K-t),\qquad \chi(t)=\arcsin(s_K+t)+\arcsin(s_K-t)-2\arcsin s_K.
\]
For a hyperplane with offset $m$, whose caps have angular radii $\frac\pi2-\arcsin(s_K\pm m)$, $\Delta(m)$ is the
difference of the two radii and $\chi(m)$ the decrease of their sum from its value at $m=0$. Since $2K\arcsin
s_K=\pi$,
\[
  W_K(t)=\Delta(t)-K\chi(t)=\pi-(K-1)\arcsin(s_K+t)-(K+1)\arcsin(s_K-t).
\]
Call $\mu\ge0$ \emph{admissible} if $\mu<1-s_K$ and $W_K\ge0$ on $[0,\mu]$; then every $\mu'\in[0,\mu]$ is admissible
too. The averaging in Lemma~\ref{lem:opposite-caps} needs this: the gain $\Delta$ from unequal radii must outweigh the
total loss $K\chi$. Let $f(y)=(1-y^2)^{-1/2}=\arcsin'(y)$ for $|y|<1$; it is even, at least $1$ and increasing on
$[0,1)$.

The next lemma is Step~1 in numbers. In Lemma~\ref{lem:caps}, $\ell_j=\angle(c_j,c_{j+1})$, cap $k$ has radius
$\frac\pi2-\beta_k$ with $\beta_k=\arcsin\tau_k$, and $\Phi_j=\ell_j-\beta_j-\beta_{j+K+1}\ge0$ says that caps $j$ and
$j+K+1$ meet.

\begin{lemma}[Two nearly opposite caps]\label{lem:opposite-caps}
Let $(\iota,\zeta)$ be a labelling and $m_i\in\R$, $i\in I$, with $\max_i|m_i|$ admissible. Let $\tau_k$ be as
in~\eqref{c4:eq:labels}, and put $\beta_k=\arcsin\tau_k$ for $k\in\Z_{2K}$; this is defined, since
$|\tau_k|\le s_K+\max_i|m_i|<1$. Let $\ell_0,\dots,\ell_{K-1}$ be real numbers with $\ell_0+\dots+\ell_{K-1}\ge\pi$,
extended to $j\in\Z_{2K}$ by $\ell_{j+K}=\ell_j$. Then $\Phi_j:=\ell_j-\beta_j-\beta_{j+K+1}\ge0$ for some
$j\in\Z_{2K}$.
\end{lemma}

\begin{proof}
Let $\mu_0=\max_i|m_i|$. Put $A_i=\arcsin(s_K+m_i)+\arcsin(s_K-m_i)$ and $\delta_k=\beta_k-\beta_{k+K}$. Since
$\tau_{k+K}=s_K-\zeta_km_{\iota(k)}$, we have $\beta_k+\beta_{k+K}=A_{\iota(k)}$, $\delta_{k+K}=-\delta_k$ and
$\delta_k=\Delta(\zeta_km_{\iota(k)})$. The function $\Delta$ is odd and increasing on $[s_K-1,1-s_K]$, since its
derivative $f(s_K+t)+f(s_K-t)$ is positive on the open interval; so $|\delta_k|=\Delta(|m_{\iota(k)}|)$. Hence
$\Phi_j+\Phi_{j+K}=2\ell_j-A_{\iota(j)}-A_{\iota(j+1)}$ and $\Phi_j-\Phi_{j+K}=\delta_{j+1}-\delta_j$, so
\[
  \max(\Phi_j,\Phi_{j+K})=\ell_j-\tfrac12\bigl(A_{\iota(j)}+A_{\iota(j+1)}\bigr)+\tfrac12|\delta_{j+1}-\delta_j| .
\]
As $j$ runs over $0,\dots,K-1$, both $\iota(j)$ and $\iota(j+1)$ run over $I$. So averaging over these $j$ gives
\[
  \max_{j\in\Z_{2K}}\Phi_j\ \ge\ \frac1K\Bigl[\ell_0+\dots+\ell_{K-1}-\sum_{i\in I}A_i
  +\frac12\sum_{j=0}^{K-1}|\delta_{j+1}-\delta_j|\Bigr].
\]
We bound the three terms. First, $\ell_0+\dots+\ell_{K-1}\ge\pi$ by hypothesis. Second,
$\sum_iA_i=2K\arcsin s_K+\sum_i\chi(m_i)=\pi+\sum_i\chi(m_i)$. Here $\chi$ is even, and $\chi'(t)=f(s_K+t)-f(s_K-t)\ge0$
for $0\le t<1-s_K$, since $|s_K-t|\le s_K+t$; so $\sum_i\chi(m_i)\le K\chi(\mu_0)$. Third, the summands
$|\delta_{j+1}-\delta_j|$ are $K$-periodic in $j$. So for every $a$ their sum over $j=0,\dots,K-1$ equals the sum over
$j=a,\dots,a+K-1$, which is at least $|\delta_{a+K}-\delta_a|=2|\delta_a|$. Choosing $a\in\{0,\dots,K-1\}$ with
$|\delta_a|$ maximal gives $\frac12\sum_j|\delta_{j+1}-\delta_j|\ge\max_i\Delta(|m_i|)=\Delta(\mu_0)$. Therefore
\begin{equation*}
  \max_{j\in\Z_{2K}}\Phi_j\ \ge\ \frac1K\bigl[\Delta(\mu_0)-K\chi(\mu_0)\bigr]=\frac1KW_K(\mu_0)\ \ge\ 0,
\end{equation*}
since $\mu_0$ is admissible.
\end{proof}

Condition~\eqref{eq:caps-G} below says that the centre $c_{j'}$ of each middle cap of a window is, up to an error term, a
nonnegative combination $\gamma c_k+\gamma'c_{k+K-1}$ of the centres of the two extreme caps, with room to spare in the
levels $\tau$. At the extremal pencil the error term vanishes (proof of Proposition~\ref{prop:window}).

\begin{lemma}[Caps]\label{lem:caps}
Let $(\iota,\zeta)$ be a labelling, and let $H_i=\{y\in\R^d:\ip y{u_i}=m_i\}$, $i\in I$, be $K$ hyperplanes with
$|u_i|=1$ and $\max_i|m_i|$ admissible. Let $c_k$ and $\tau_k$ be as in~\eqref{c4:eq:labels}. Suppose that for every
$k\in\Z_{2K}$ and $j'\in\{k+1,\dots,k+K-2\}$ there are $\gamma,\gamma'\ge0$ with
\begin{equation}\label{eq:caps-G}
  \gamma \tau_k+\gamma'\tau_{k+K-1}-|c_{j'}-\gamma c_k-\gamma'c_{k+K-1}|\ \ge\ \tau_{j'} .
\end{equation}
Then some $x\in\Sph^{d-1}$ has $\dist(x,H_i)\ge s_K$ for all $i\in I$.
\end{lemma}

\begin{proof}
Since $|\tau_k|\le s_K+\max_i|m_i|<1$, the cap $C_k=C(c_k,\tau_k)$ is defined for $k\in\Z_{2K}$, and $c_{k+K}=-c_k$. If
$x\in C_k$, then $\zeta_k(\ip x{u_{\iota(k)}}-m_{\iota(k)})\ge s_K$, so $\dist(x,H_{\iota(k)})\ge s_K$. The caps of a
window belong to all the $H_i$, one each, so it suffices that the caps of one window meet.

\emph{Step 1 (two nearly opposite caps meet).} Let $\ell_j=\angle(c_j,c_{j+1})$ for $j\in\Z_{2K}$; then
$\ell_{j+K}=\ell_j$. The caps $C_j$ and $C_{j+K+1}$ have centres $c_j$ and $c_{j+K+1}=-c_{j+1}$, at angle $\pi-\ell_j$,
and radii adding up to $\pi-\beta_j-\beta_{j+K+1}$, with $\beta_k$ as in Lemma~\ref{lem:opposite-caps}. Two closed caps
whose centres are at angle $\omega$ at most the sum of their radii meet: the point at angle $\min(r,\omega)$ from the
first centre, $r$ its radius, on a shortest great-circle arc to the second centre lies in both. So $C_j$ and
$C_{j+K+1}$ meet if $\Phi_j=\ell_j-\beta_j-\beta_{j+K+1}\ge0$. Since $\ell_0+\dots+\ell_{K-1}\ge\pi$, being the length
of a path from $c_0$ to $c_K=-c_0$, Lemma~\ref{lem:opposite-caps} gives such a $j$.

\emph{Step 2 (the middle caps contain the meeting point).} Take such a $j$, put $k=j+K+1$, so that $k+K-1=j$ in
$\Z_{2K}$, and take $x\in C_k\cap C_{k+K-1}$. For $j'\in\{k+1,\dots,k+K-2\}$ and $\gamma,\gamma'\ge0$ as
in~\eqref{eq:caps-G}, since $|x|=1$,
\begin{align*}
  \ip x{c_{j'}}&=\gamma\ip x{c_k}+\gamma'\ip x{c_{k+K-1}}+\ip x{c_{j'}-\gamma c_k-\gamma'c_{k+K-1}}\\
  &\ge\gamma \tau_k+\gamma'\tau_{k+K-1}-|c_{j'}-\gamma c_k-\gamma'c_{k+K-1}|\ \ge\ \tau_{j'} .
\end{align*}
So $x$ lies in $C_k,\dots,C_{k+K-1}$.
\end{proof}

Part~(a) of the next lemma is used in Proposition~\ref{prop:window}, part~(b) in Appendix~\ref{app:tetra}; for $K=4$,
part~(a) gives only $\mu\le\frac45-s_4\approx0.417$.

\begin{lemma}\label{lem:W}
\begin{enumerate}[label=(\alph*)]
  \item If $\mu\ge0$ and $s_K+\mu\le2\sqrt K/(K+1)$, then $\mu$ is admissible.
  \item For $K=4$, $\mu=\frac35$ is admissible.
\end{enumerate}
\end{lemma}

\begin{proof}
(a) Since $(K+1)^2-4K=(K-1)^2>0$, we have $2\sqrt K<K+1$, so $s_K+\mu<1$. Let $0\le t\le\mu$. Since
$\pi=(K+1)\arcsin s_K+(K-1)\arcsin s_K$,
\[
  W_K(t)=(K+1)\int_{s_K-t}^{s_K}f-(K-1)\int_{s_K}^{s_K+t}f\ \ge\ t\bigl[(K+1)-(K-1)f(s_K+t)\bigr]\ \ge\ 0.
\]
Here we used that $f\ge1$, that $f$ is increasing on $[s_K,s_K+t]\subset[0,1)$, and that $f(s_K+t)\le\frac{K+1}{K-1}$
is equivalent to $(s_K+t)^2\le1-(\frac{K-1}{K+1})^2=\frac{4K}{(K+1)^2}$.

(b) Here $s_4=\sin(\pi/8)<0.382684<\frac25$, so $\frac35<1-s_4=0.617\ldots$, and
$W_4(t)=\pi-3{\arcsin(s_4+t)}-5{\arcsin(s_4-t)}$. We have $W_4(0)=0$, and $W_4'(t)=5f(s_4-t)-3f(s_4+t)$ for $0\le t<1-s_4$,
which is $\ge0$ if and only if $25(1-(s_4+t)^2)\ge9(1-(s_4-t)^2)$, that is, $16t^2+68s_4t-16(1-s_4^2)\le0$. So $W_4$
increases up to the positive root $t^*=(\sqrt{64+225s_4^2}-17s_4)/8=0.4175\ldots$ of this quadratic and decreases on
$[t^*,1-s_4)$. Hence $W_4\ge\min(W_4(0),W_4(\frac35))$ on $[0,\frac35]$. Finally $W_4(\frac35)>0$. Indeed,
$\arcsin y=\frac\pi2-\arcsin\sqrt{1-y^2}$ for $y\in[0,1]$ and $\arcsin z\ge z$ for $z\in[0,1]$, so
\[
  W_4(\tfrac35)=-\tfrac\pi2+3\arcsin\sqrt{1-(s_4+\tfrac35)^2}+5\arcsin(\tfrac35-s_4)
  \ \ge\ -\tfrac\pi2+3\sqrt{1-(s_4+\tfrac35)^2}+5(\tfrac35-s_4)\ >\ 0.07,
\]
using $s_4<0.382684$ and $\pi<3.1416$.
\end{proof}

\begin{proposition}[Near the extremal pencil]\label{prop:window}
Let $d\ge2$ and $K=d+1$, and let $H_k={\{y\in\R^d:\ip y{u_k}=m_k\}}$, $k=0,\dots,K-1$, be hyperplanes with $|u_k|=1$ and
$|m_k|\le \bar m$. Suppose that there are signs $\zeta_k\in\{1,-1\}$, orthonormal vectors $e_1,e_2\in\R^d$ and
$\alpha\ge0$ such that, with $q_k=\cos(k\pi/K)\,e_1+\sin(k\pi/K)\,e_2$,
\[
  |\zeta_ku_k-q_k|\le\alpha\quad(k=0,\dots,K-1)\qquad\text{and}\qquad \bar m+\alpha\le\frac{s_K\cos(\pi/K)}{1+\cos(\pi/K)} .
\]
Then some $x\in\Sph^{d-1}$ has $\dist(x,H_k)\ge s_K$ for $k=0,\dots,K-1$. In particular, $\rho(P)\ge{\sin(\pi/(2(d+1)))}$
for every affinely independent $(d+1)$-point set $P\subset\ball^d$ whose facet hyperplanes, suitably numbered, satisfy
these conditions.
\end{proposition}

That is, the normals are, up to sign, within $\alpha$ of those of the extremal pencil, whose hyperplanes contain the
$(d-2)$-flat $\{e_1,e_2\}^\perp$, and each hyperplane is at distance at most $\bar m$ from the centre. The bound on
$\bar m+\alpha$ is $\frac16$ for $d=2$, $(\sqrt2-1)\sin(\pi/8)\approx0.1585$ for $d=3$, and $(5-\sqrt5)/20\approx0.1382$
for $d=4$. The constant $s_K$ cannot be increased, even for simplices. The simplices $P_s$ of Corollary~\ref{cor:simplex} have
$\rho(P_s)\to s_K$, and by its proof and
Lemma~\ref{lem:B-lemma2-flats}(ii), their facet hyperplanes tend to the pencil $\{\ip y{q_k}=0\}$, $k=0,\dots,K-1$, for
suitable orthonormal $e_1,e_2$ and numbering, so the hypotheses hold with $\bar m,\alpha\to0$.

\begin{proof}
Apply Lemma~\ref{lem:caps} with $I=\{0,\dots,K-1\}$, $\iota$ the identity and the given signs. With the indices of $u$
and $m$ read mod $K$, this gives $c_k=\zeta_ku_k$ and $\tau_k=s_K+\zeta_km_k$ for $k\in\Z_{2K}$, and
$s_K-\bar m\le \tau_k\le s_K+\bar m$.

\emph{$\max_k|m_k|$ is admissible.} Since $\bar m\le s_K\cos(\pi/K)/(1+\cos(\pi/K))<\frac{s_K}2$ and
$s_K\le\frac\pi{2K}$, we have $s_K+\bar m<\frac32s_K\le\frac{3\pi}{4K}\le\frac{2\sqrt K}{K+1}$. The last inequality,
$3\pi(K+1)\le8K^{3/2}$, holds for $K=3$, since $12\pi<41<24\sqrt3$, the latter because $41^2=1681<1728$, and its right side minus its left side increases in $K$, with
derivative $12\sqrt K-3\pi>0$. So $\bar m$ is admissible by Lemma~\ref{lem:W}(a), and so is $\max_k|m_k|\le\bar m$.

\emph{The pencil directions.} Define $q_k$ by the formula in the statement for all integers $k$; then $q_{k+K}=-q_k$.
Since also $c_{k+K}=-c_k$, the hypothesis gives $|c_k-q_k|\le\alpha$ for all $k\in\Z_{2K}$. For
$v(\theta)=\cos\theta\,e_1+\sin\theta\,e_2$ and reals $\phi,\psi,\theta$ with $\sin(\psi-\phi)\ne0$,
\[
  \sin(\psi-\phi)\,v(\theta)=\sin(\psi-\theta)\,v(\phi)+\sin(\theta-\phi)\,v(\psi).
\]
Indeed, both sides are linear in $(\cos\theta,\sin\theta)$ and agree at $\theta=\phi$ and $\theta=\psi$, and
$(\cos\phi,\sin\phi)$, $(\cos\psi,\sin\psi)$ form a basis of $\R^2$, since $\sin(\psi-\phi)\ne0$. Take $\phi=k\pi/K$,
$\psi=(k+K-1)\pi/K$, so that $\sin(\psi-\phi)=\sin(\pi/K)$, and $\theta=(k+i)\pi/K$. This gives, for $1\le i\le K-2$,
\[
  q_{k+i}=\gamma_iq_k+\gamma'_iq_{k+K-1},\qquad \gamma_i=\frac{\sin((i+1)\pi/K)}{\sin(\pi/K)}>0,\quad
  \gamma'_i=\frac{\sin(i\pi/K)}{\sin(\pi/K)}>0 .
\]
For $K=4$ this reads $q_{k+1}=\sqrt2\,q_k+q_{k+3}$ and $q_{k+2}=q_k+\sqrt2\,q_{k+3}$. By sum-to-product and
$\sin(\pi/K)=2\sin(\pi/(2K))\cos(\pi/(2K))$, the sum of the coefficients is
$g_i=\gamma_i+\gamma'_i={\sin((2i+1)\pi/(2K))}/\sin(\pi/(2K))$. Since $(2i+1)\pi/(2K)\in[\frac{3\pi}{2K},\pi-\frac{3\pi}{2K}]$,
\[
  g_i\ \ge\ g:=\frac{\sin(3\pi/(2K))}{\sin(\pi/(2K))}=3-4s_K^2=1+2\cos(\pi/K).
\]

\emph{Condition~\eqref{eq:caps-G}.} Let $k\in\Z_{2K}$ and $j=k+i$ with $1\le i\le K-2$, and take
$(\gamma,\gamma')=(\gamma_i,\gamma'_i)$. Then
$\nu=c_j-\gamma c_k-\gamma'c_{k+K-1}=(c_j-q_j)-\gamma(c_k-q_k)-\gamma'(c_{k+K-1}-q_{k+K-1})$ has
$|\nu|\le(1+g_i)\alpha$, and
\[
  \gamma \tau_k+\gamma'\tau_{k+K-1}-|\nu|-\tau_j\ \ge\ g_i(s_K-\bar m)-(1+g_i)\alpha-(s_K+\bar m)
  =(g_i-1)s_K-(g_i+1)(\bar m+\alpha)\ \ge\ 0.
\]
The last step holds since $(g_i-1)/(g_i+1)\ge(g-1)/(g+1)=\cos(\pi/K)/(1+\cos(\pi/K))$, so that
$(g_i-1)s_K/(g_i+1)\ge \bar m+\alpha$. This is~\eqref{eq:caps-G}, so Lemma~\ref{lem:caps} gives $x\in\Sph^{d-1}$ with
$\dist(x,H_k)\ge s_K$ for all $k$. For the last claim, the facet hyperplanes of $P$ are its spanned hyperplanes, and
$x\in\Sph^{d-1}\subset\ball^d$.
\end{proof}

\subsection{The exact value for \texorpdfstring{$d=3$}{d=3}}\label{sec:tetra}

\begin{theorem}\label{thm:tetra}
Every $4$-point set $P\subset\ball^3$ has $\rho(P)\ge\sin(\pi/8)$. Hence, with Corollary~\ref{cor:simplex},
$\lambda_3(4)=\sin(\pi/8)$, and
Conjecture~\ref{conj:simplex} holds for $d=3$.
\end{theorem}

The proof (Appendix~\ref{app:tetra}) is computer-assisted. An affinely dependent $P$ has $\rho(P)\ge1$, and for a
tetrahedron, after a normalization, the offsets of the four facet planes and five stereographic coordinates of their
normals give a point of a box $D\subset\R^9$. We bisect $D$ and certify each sub-box in exact rational arithmetic:
either every point of it violates one of the necessary conditions satisfied by normalized tetrahedra, or $\rho\ge s_4$ on all of it, by a common witness point
or by Lemma~\ref{lem:caps}. At the extremal pencil, where $\rho=s_4$ and a witness point has no margin,
condition~\eqref{eq:caps-G} holds with slack $\sqrt2s_4$, as in the proof of Proposition~\ref{prop:window} with $K=4$;
so Lemma~\ref{lem:caps}, by continuity, certifies all small boxes near the pencil.
\section{Lower-dimensional flats and other bodies}\label{sec:flats}

This section extends the problem to $j$-flats and to other bodies; Sections~\ref{sec:upper}--\ref{sec:simplices}
do not depend on it, and Sections~\ref{sec:rand-results}--\ref{sec:rand-proof} refer to it only for comparison.
Theorem~\ref{thm:flats} gives the order $n^{-(j+1)/(d-j)}$ of the least covering radius of the $j$-flats spanned by $n$
points in a compact $\Omega\subset\R^d$ with nonempty interior; it determines the constants only up to bounded factors. For hyperplanes, part~(c) transfers the constructions of Sections~\ref{sec:upper} and~\ref{sec:pd} to
$\Omega$, and Bang's plank theorem gives a lower bound for convex $\Omega$. For $j<d-1$ the constants are cruder
(see~\eqref{eq:flats-bounds} and Open problem~\ref{op:flats}). The limiting flats are then indexed by lines in
$\R^{d-j+1}$, where $d-j+1\ge3$, and for these we know no analogue of the additive structure of angles mod $\pi$. Remark~\ref{rem:ellipsoid} restates the problem for ellipsoids.

Throughout, $\Omega\subset\R^d$ is compact with nonempty interior, $1\le j\le d-1$, and $m=d-j+1$, so that
$\R^d=\R^{j-1}\times\R^m$ as in Lemma~\ref{lem:B-lemma2-flats}. We write $|\Omega|$ for the volume of $\Omega$ and
$\kappa_k$ for that of the unit ball of $\R^k$; this notation is used again in Sections~\ref{sec:rand-results}--\ref{sec:rand-proof}. For finite $P\subset\R^d$, let $\mathcal F_j(P)$ be the set of $j$-flats
through $j+1$ affinely independent points of $P$, and
\[
  \rho_{\Omega,j}(P)=\max_{x\in\Omega}\min_{\Lambda\in\mathcal F_j(P)}\dist(x,\Lambda),\qquad
  \lambda^{(j)}_\Omega(n)=\inf\{\rho_{\Omega,j}(P):P\subset\Omega,\ |P|=n\}\quad(n\ge j+1),
\]
with $\rho_{\Omega,j}(P)=\infty$ if $\mathcal F_j(P)$ is empty. Since $\mathcal F_{d-1}(P)=\mathcal H_P$, we have
$\lambda^{(d-1)}_{\ball^d}(n)=\lambda_d(n)$ for $n\ge d$. Adding a point of $\Omega$ to $P$ only adds flats, so
$\lambda^{(j)}_\Omega$ is nonincreasing in $n$.

For $o\in\inter\Omega$ and a $(j-1)$-dimensional linear subspace $E$, let $R_{o,E}(\Omega)=\max_{x\in\Omega}\dist(x,o+E)$,
and let $R_j(\Omega)$ be the infimum of $R_{o,E}(\Omega)$ over all such $o$ and $E$.

\begin{theorem}\label{thm:flats}
Let $\Omega\subset\R^d$ be compact with nonempty interior and $1\le j\le d-1$, with $\rho_{\Omega,j}$,
$\lambda^{(j)}_\Omega$, $|\Omega|$, $\kappa_k$ and $R_j(\Omega)$ as above.
\begin{enumerate}[label=(\alph*)]
  \item For every $n$-point $P\subset\R^d$ with $n\ge j+1$,
    $\binom n{j+1}\rho_{\Omega,j}(P)^{d-j}\ge|\Omega|/(\kappa_j\kappa_{d-j}(\frac12\operatorname{diam}\Omega)^j)$. In
    particular
    $\lambda^{(j)}_\Omega(n)\ge\bigl(|\Omega|/(\kappa_j\kappa_{d-j}(\frac12\operatorname{diam}\Omega)^j\binom n{j+1})\bigr)^{1/(d-j)}$.
  \item $\limsup_{n\to\infty}n^{(j+1)/(d-j)}\lambda^{(j)}_\Omega(n)\le U_{d,j}R_j(\Omega)$, where
    $U_{d,j}=\sqrt{d-j}\,\bigl((d-j+1)(j+1)\bigr)^{(j+1)/(d-j)}$.
  \item For hyperplanes ($j=d-1$): if $n>d$, then
    \[
      \lambda^{(d-1)}_\Omega(n)\le R_{d-1}(\Omega)\sin\frac\pi{2p_d(n)},\qquad\text{so}\qquad
      \limsup_n\binom nd\lambda^{(d-1)}_\Omega(n)\le\frac{\pi R_{d-1}(\Omega)}{2\sigma_d}.
    \]
    If, moreover, $\Omega$ is a convex body of minimal width $W$, then
    $\lambda^{(d-1)}_\Omega(n)\ge W/(2\binom nd)$ for all $n\ge d$.
\end{enumerate}
Hence, for fixed $d$, $j$ and $\Omega$, $\lambda^{(j)}_\Omega(n)=\Theta(n^{-(j+1)/(d-j)})$ as $n\to\infty$.
\end{theorem}

\begin{proof}[Proof of Theorem~\ref{thm:flats}(a)]
Let $\rho=\rho_{\Omega,j}(P)$. If $\rho=\infty$ there is nothing to prove, since $\binom n{j+1}\ge1$; so let $\rho<\infty$,
and let $\Lambda$ be a $j$-flat. The orthogonal projection onto $\Lambda$ is $1$-Lipschitz, so it maps $\Omega$ onto a
compact set of diameter at most $\operatorname{diam}\Omega$, whose $j$-volume is at most
$\kappa_j(\frac12\operatorname{diam}\Omega)^j$ by the isodiametric inequality. By Fubini's theorem, the closed
$\rho$-neighbourhood of $\Lambda$ meets $\Omega$ in a set of volume at most
$\kappa_j(\frac12\operatorname{diam}\Omega)^j\kappa_{d-j}\rho^{d-j}$. These neighbourhoods of the at most $\binom n{j+1}$
flats of $\mathcal F_j(P)$ cover $\Omega$, so
$|\Omega|\le\binom n{j+1}\kappa_j(\frac12\operatorname{diam}\Omega)^j\kappa_{d-j}\rho^{d-j}$.
\end{proof}

\emph{Rescaling.} For $o\in\inter\Omega$ and a $(j-1)$-dimensional linear subspace $E$, fix an orthogonal map $V$ with
$VE_0=E$, where $E_0=\R^{j-1}\times\{0\}$, and $r_0>0$ with $o+r_0\ball^d\subseteq\Omega$. Put $\Psi(x)=o+r_0Vx$ and
$\Omega'=\Psi^{-1}(\Omega)$, a compact set containing $\ball^d$. Since $\Psi$ is an affine bijection that multiplies
distances by $r_0$, it maps $\mathcal F_j(P)$ onto $\mathcal F_j(\Psi(P))$, so
$\rho_{\Omega,j}(\Psi(P))=r_0\,\rho_{\Omega',j}(P)$ for finite $P\subset\R^d$. Since $\Psi(E_0)=o+E$, also
$r_0R_{E_0}(\Omega')=R_{o,E}(\Omega)$, where $R_{E_0}(\Omega')=R_{0,E_0}(\Omega')$ is as in
Lemma~\ref{lem:B-lemma2-flats}(iii).

\emph{Constructions.} For~(b) and~(c) we rescale and use clusters near $E_0$ (Lemma~\ref{lem:B-lemma2-flats}): for~(c)
their limiting directions come from additive bases, for~(b) from a grid of directions in each of $m$
charts (Proposition~\ref{prop:flats-constr} in Appendix~\ref{app:flats}, where the construction is explained).

\begin{proof}[Proof of Theorem~\ref{thm:flats}(b) and the order]
By Proposition~\ref{prop:flats-constr}, $\lambda^{(j)}_\Omega(n_M)\le R_j(\Omega)\,\vartheta_M$ for $M\ge2$, with
$n_M=m(j+1)M^{m-1}$ and $\vartheta_M=\sqrt{m-1}/(M^{j+1}-1)$. For large $n$ let
\[
  M=\bigl\lfloor(n/(m(j+1)))^{1/(m-1)}\bigr\rfloor\ge2.
\]
Then $n_M\le n$, so $\lambda^{(j)}_\Omega(n)\le R_j(\Omega)\vartheta_M$, since
$\lambda^{(j)}_\Omega$ is nonincreasing. Since $\lfloor y\rfloor/y\to1$ as $y\to\infty$, $M\sim(n/(m(j+1)))^{1/(m-1)}$;
with $m-1=d-j$ this gives $n^{(j+1)/(d-j)}\vartheta_M\to\sqrt{d-j}\,(m(j+1))^{(j+1)/(d-j)}=U_{d,j}$. Hence
$\limsup_nn^{(j+1)/(d-j)}\lambda^{(j)}_\Omega(n)\le U_{d,j}R_j(\Omega)$. With (a) and $\binom n{j+1}\le n^{j+1}/(j+1)!$
this gives $\lambda^{(j)}_\Omega(n)=\Theta(n^{-(j+1)/(d-j)})$.
\end{proof}

\begin{proof}[Proof of Theorem~\ref{thm:flats}(c)]
\emph{Upper bound.} Let $N=p_d(n)$, and let $o$, $E$, $r_0$, $V$, $\Psi$, $\Omega'$ be as in the paragraph
\emph{Rescaling}, with $j=d-1$. Take
distinct $\theta_1,\dots,\theta_n\in(0,\pi)$ whose $d$-sums have largest gap $G=\pi/N$ mod $\pi$, as in the proof of the
Construction Theorem, and let $P_s\subset\ball^d\subseteq\Omega'$ be the $n$-point sets of Lemma~\ref{lem:B-moment} for
these $\theta_k$. By Lemma~\ref{lem:B-moment}(a),(b), $\mathcal H_{P_s}$ consists of the hyperplanes
$\mathcal M^F_s$ of Lemma~\ref{lem:B-lemma2-flats}(iii) with $j=d-1$, and the directions $-\sum_{k\in F}\theta_k$ of the
$w_F$ have largest gap $\pi/N$ mod $\pi$, since negation preserves gaps. Since $\Psi(P_s)\subset\Omega$,
Lemma~\ref{lem:B-lemma2-flats}(iii) and~(iv) for $\Omega'$ give
\[
  \lambda^{(d-1)}_\Omega(n)\le\limsup_{s\to0}\rho_{\Omega,d-1}(\Psi(P_s))=r_0\limsup_{s\to0}\rho_{\Omega',d-1}(P_s)
  \le r_0R_{E_0}(\Omega')\sin\frac\pi{2N}=R_{o,E}(\Omega)\sin\frac\pi{2N}.
\]
Take the infimum over $o$ and $E$. Since $\sin x\le x$, this gives
$\binom nd\lambda^{(d-1)}_\Omega(n)\le\pi R_{d-1}(\Omega)\binom nd/(2p_d(n))$, and $p_d(n)/\binom nd\to\sigma_d>0$
by Proposition~\ref{prop:B-blowup}(c).

\emph{Lower bound.} Let $P\subset\Omega$ have $n$ points and $\rho=\rho_{\Omega,d-1}(P)$. If $\rho=\infty$ there is
nothing to prove; so let $\rho<\infty$. Then $\rho>0$, since finitely many hyperplanes cannot cover $\Omega$, and the
closed $\rho$-slabs around the at most $\binom nd$ hyperplanes of $\mathcal H_P$, planks of width $2\rho$, cover
$\Omega$. So $2\rho\binom nd\ge W$ by Bang's plank theorem~\cite{Bang50,Bang}. Take the infimum over $P$.
\end{proof}

\begin{remark}[Better constants for the ball]\label{rem:flats-lower}
For the ball, $R_j(\ball^d)=1$. Indeed, for $o=0$, $\dist(x,E)\le|x|\le1$. Conversely, for any $o$ and $E$ some unit
$x\perp E$ has $\ip xo\le0$; with $\Pi$ the orthogonal projection onto $E^\perp\ni x$, then
$\dist(x,o+E)=|\Pi(x-o)|\ge\ip x{\Pi(x-o)}=\ip x{x-o}=1-\ip xo\ge1$.

Known bounds for neighbourhoods of arbitrary flats~\cite{Bang,BL,AKP} improve Theorem~\ref{thm:flats}(a) for
the ball: if the closed $\rho$-neighbourhoods of $k$ $j$-flats cover $\ball^d$, then $k\rho^{d-j}\ge\beta_{d,j}$,
where $\beta_{d,1}=\beta_{d,d-1}=1$ and $\beta_{d,j}=\Gamma(\frac j2)\Gamma(\frac{d-j}2+1)/\Gamma(\frac d2)$ for
$2\le j\le d-2$. For $j=1$ this is the ellipsoid (``moreover'') part of \cite[Theorem~3.1]{BL}; for $j=d-1$ it is Bang's
plank theorem for the ball (Lemma~\ref{lem:bang}); for $2\le j\le d-2$ it is \cite[Theorem~8.2]{AKP} with all weights $1$ (for $j=2$,
\cite[Corollary~8.3]{AKP}, extending a proof of Moese~\cite{Moese}). Apply it to the closed
$\rho_{\ball^d,j}(P)$-neighbourhoods of the at most $\binom n{j+1}$ flats of $\mathcal F_j(P)$, for each $n$-point $P$
with $\rho_{\ball^d,j}(P)<\infty$. This gives $\binom n{j+1}\lambda^{(j)}_{\ball^d}(n)^{d-j}\ge\beta_{d,j}$ for all
$n\ge j+1$. With $\binom n{j+1}\le n^{j+1}/(j+1)!$ and Theorem~\ref{thm:flats}(b), where $R_j(\ball^d)=1$, it follows
that, for $1\le j\le d-2$,
\begin{equation}\label{eq:flats-bounds}
  ((j+1)!\,\beta_{d,j})^{1/(d-j)}\le\liminf_nn^{\frac{j+1}{d-j}}\lambda^{(j)}_{\ball^d}(n)
  \le\limsup_nn^{\frac{j+1}{d-j}}\lambda^{(j)}_{\ball^d}(n)\le U_{d,j};
\end{equation}
for $j=d-1$ see Table~\ref{tab:bounds}, whose bounds are on $\binom nd\lambda_d(n)$, while
$n^{(j+1)/(d-j)}=n^d\sim d!\binom nd$; there part~(c) is much stronger than~(b). For $2\le j\le d-2$ the constant of (a) for the ball,
$\kappa_d/(\kappa_j\kappa_{d-j})=\frac jd\,\beta_{d,j}$, is smaller by the factor $j/d$.
\end{remark}

\begin{remark}[Ellipsoids]\label{rem:ellipsoid}
Let $C=\Phi(\ball^d)$ be an ellipsoid, with $\Phi$ affine and invertible, and call the width of a plank divided by the
width of $C$ in its normal direction its \emph{relative width} in $C$; in $\ball^d$, of width $2$, this is the
half-width. Since $\Phi$ preserves affine independence and the ratios of
distances between parallel hyperplanes, $\lambda_d(n)$ is also the infimum, over $n$-point sets $P\subset C$, of the
least $\eps$ such that the planks of relative width $\eps$ centred on the spanned hyperplanes of $P$ cover $C$.
\end{remark}

\section{Random points: results}\label{sec:rand-results}

Draw $n$ random points in a convex region of the plane and join every two of them by a line. How far from all these lines
can a point of the region be, and where are the worst points? This section and the next two answer this for $j$-flats in a
convex body $\Omega\subset\R^d$. Here $X_1,\dots,X_n$ are the first $n$ terms of an independent and identically
distributed (i.i.d.)\ sequence with a density $f$ continuous on $\Omega$, and $\rho_{\Omega,j}^{(n)}$ is the covering
radius $\rho_{\Omega,j}(\{X_1,\dots,X_n\})$ of Section~\ref{sec:flats}.
Theorem~\ref{thm:main} shows that it is of order $(\log n/n^{j+1})^{1/(d-j)}$. Precisely, $n^{j+1}(\rho_{\Omega,j}^{(n)})^{d-j}/\log n$ converges almost surely
to a constant $c_f(\Omega)$, inversely proportional to the minimum over $\Omega$ of an integral-geometric profile of $f$; if $f$ is Lipschitz on $\Omega$, then almost surely the difference
is $O(\log\log n/\log n)$ (Theorem~\ref{thm:rate}). For example, for lines spanned by uniform points in the unit disk ($d=2$, $j=1$),
$n^2\rho_{\ball^2,1}^{(n)}/\log n\to9\pi^2/8\approx11.10$ almost surely, and the points farthest from the lines approach the boundary
circle (Corollary~\ref{cor:ball}); in the unit square they approach the edge midpoints (Corollary~\ref{cor:square}).
By Theorem~\ref{thm:flats}, the least covering radius $\lambda^{(j)}_\Omega(n)$ over all $n$-point sets
$P\subset\Omega$ has order $n^{-(j+1)/(d-j)}$, so random points almost surely exceed it by a factor of exact order
$(\log n)^{1/(d-j)}$.

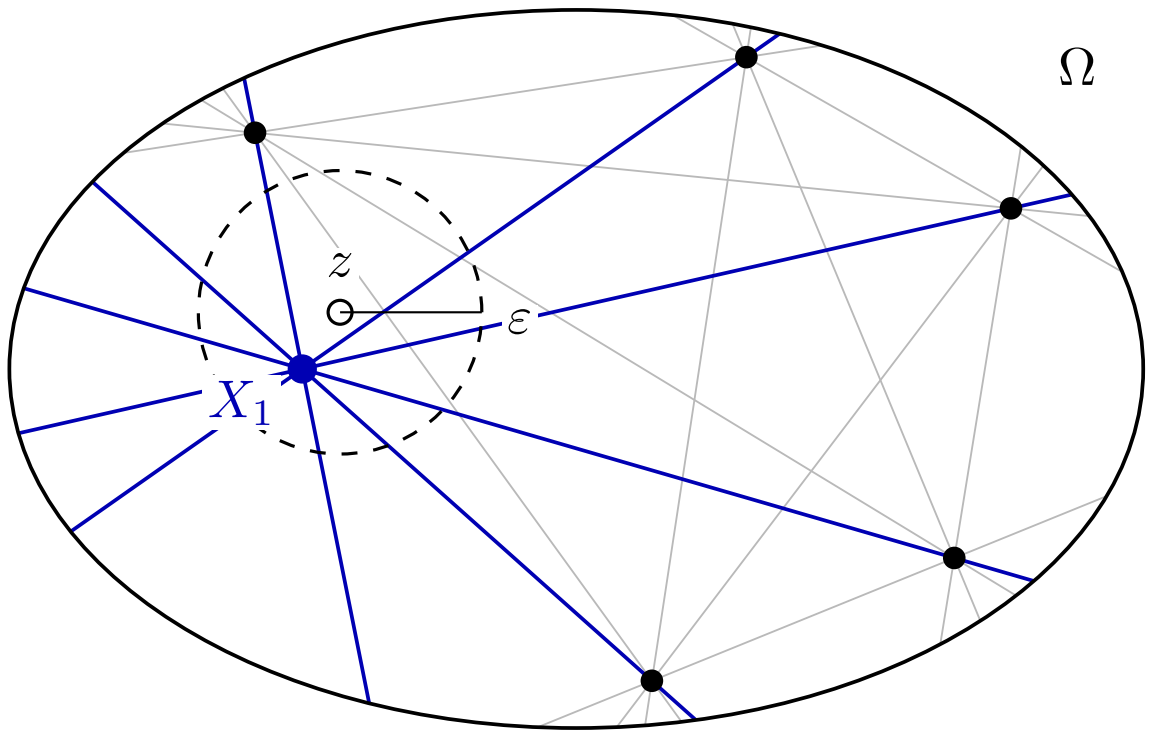
\begin{figure}[ht]
\centering
\input{fig_clump}
\caption{Lines ($d=2$, $j=1$) spanned by six sample points of $\Omega$. The sample point $X_1$ lies within $\eps$ of the test point $z$
(dashed circle of radius $\eps$ centred at $z$), so every line through $X_1$ (blue) passes within $\eps$ of $z$, whatever the other point: a \emph{clump}
at $z$. A single event, a sample point falling near $z$, thus brings many lines near $z$ at once; this is the dependence that the
restriction removes. Grey lines may also pass near $z$, but they join points far from $z$.}\label{fig:clump}
\end{figure}

\paragraph{Where dependence enters.} The $\binom n{j+1}$ flats are dependent through shared sample points. At first order this does not
matter: after Poissonization, a point $z$ is uncovered with probability at least $e^{-\mu_z}$, where $\mu_z$ is the mean number of
spanned flats near $z$ (Lemma~\ref{lem:fam}, via the Harris--FKG inequality), and the threshold is the one given by a Poisson heuristic
that treats the flats as independent, in the spirit of~\cite{Aldous} (see \emph{Heuristic} below). The dependence enters through second
moments. A sample point within $\eps$ of a test point $z$, with $\eps$ of the order of the covering radius, lies on $\binom{n-1}j\asymp n^j$
spanned flats, all within $\eps$ of $z$: a \emph{clump} at $z$ (Figure~\ref{fig:clump}). For $j<d/2$ the clumps make the pair term in
Janson's inequality~\cite{Janson90} much larger than the mean where $f>0$ (Remark~\ref{rem:clumps}). We therefore discard, for every $j$
and separately for each test point $z$, the $(j+1)$-sets having a $j$-subset whose affine hull passes within $\tau_n=n^{-1/(d-j)}$ of $z$; this costs nothing at first
order and makes the pair term negligible (Lemmas~\ref{lem:share} and~\ref{lem:fam}).

\paragraph{The boundary.} For balls around the sample points (the case $j=0$), a point on a smooth part of $\partial\Omega$ is covered
by about half as many balls as an interior point, and the boundary affects the limit theorems: for uniform points in a smoothly bounded region and $d\ge3$, the point farthest
from the sample lies on the boundary with probability tending to $1$, while for $d=2$ interior and boundary both contribute
to the limit law~\cite{Penrose}; see~\cite{PH} for variable radii. For $j\ge1$ there is no separate boundary term at first order: the profile $h_f$ defined below is continuous on $\R^d$
(Lemma~\ref{lem:ig}(c)), because for almost every direction the section of $\Omega$ through a point meets $\partial\Omega$ in a null set.
The boundary enters only through the location of the minimizers of $h_f$, which for the ball and the square lie on it
(Corollaries~\ref{cor:ball} and~\ref{cor:square}).

This section fixes the notation and states the results; the proofs are in Sections~\ref{sec:rand-geom} and~\ref{sec:rand-proof}.

\paragraph{Notation.} Throughout Sections~\ref{sec:rand-results}--\ref{sec:rand-proof}, $d\ge2$ and $1\le j\le d-1$. The set $\Omega\subset\R^d$ is a convex body (a compact convex set with nonempty interior). We write $|\cdot|$ for Lebesgue
measure, the Euclidean norm, the absolute value or cardinality, $\dist$ for Euclidean distance (to a point or a set), $\inter$ for
interior and $\ind$ for an indicator; $\log$ is the natural logarithm. The density $f$ vanishes outside $\Omega$ and is continuous on $\Omega$. We write $\aff$ and $\conv$ for affine and convex hull,
$\mathcal I_j\subset(\R^d)^{j+1}$ for the (open, conull, permutation-invariant) set of affinely independent $(j+1)$-tuples, and
$F(u)=\aff(u_1,\dots,u_{j+1})$ for $u\in\mathcal I_j$. Besides the sample $X_1,X_2,\dots$, let $U_1,\dots,U_{j+1}$ be independent points with
density $f$, independent of the sample, and $F=F(U_1,\dots,U_{j+1})$ the flat they span (a typical spanned flat). Almost surely any $j+1$
distinct points among the $X_i$ and $U_i$ are affinely independent. Apart from $\ball^d$, $\Sph^{d-1}$, $\kappa_k$,
$\rho_{A,j}$ and $\lambda^{(j)}_\Omega$, the symbols of Sections~\ref{sec:rand-results}--\ref{sec:rand-proof} are
independent of those of Sections~\ref{sec:intro}--\ref{sec:flats}; in particular $F$ now denotes a flat, not a
$d$-subset, and Table~\ref{tab:notation} lists the main notation.

\paragraph{Covering radius and profile.} As in Section~\ref{sec:flats}, for a finite set $P\subset\R^d$ and a nonempty
compact set $A\subset\R^d$, the covering radius of $A$ by the flats spanned by $P$ is
\[
  \rho_{A,j}(P)=\max_{x\in A}\min\bigl\{\dist(x,F(u)):u\in\mathcal I_j,\ u_1,\dots,u_{j+1}\in P\bigr\}\qquad(\infty\text{ if there is no such }u),
\]
and $\rho_{A,j}^{(n)}=\rho_{A,j}(\{X_1,\dots,X_n\})$; a point of $A$ attaining the maximum is a \emph{deepest point} of $A$. The function maximized is either identically $\infty$ or a minimum of finitely many $1$-Lipschitz functions, so the maximum
is attained and the set of deepest points is nonempty and compact. For $n\ge j+1$, $\rho_{A,j}^{(n)}$ is almost surely finite, and then
$\rho_{A,j}^{(n)}<\eps$ if and only if the open $\eps$-neighbourhoods of the spanned flats cover $A$; and $\rho_{A,j}^{(n)}$ is measurable, being a supremum over a countable dense subset of $A$. By Lemma~\ref{lem:ig}, the \emph{profile}
$h_f(z)=\lim_{t\to0}t^{-(d-j)}\Pr(\dist(z,F)<t)$ exists for every $z\in\R^d$ and is continuous and positive. For a nonempty compact $A$ let
$m_f(A)=\min_Ah_f$, $M_f(A)=\{z\in A:h_f(z)=m_f(A)\}$ and $c_f(A)=(j+1)!\,(j+1)d/((d-j)\,m_f(A))$; for the uniform density $|\Omega|^{-1}\ind_\Omega$ we write
$h_\Omega$, $m_\Omega=m_f(\Omega)$, $M_\Omega=M_f(\Omega)$ and $c_\Omega=c_f(\Omega)$. All these quantities depend also on $j$, which is
suppressed from the notation.

The expected number of spanned flats within $t$ of $z$ is $\binom n{j+1}\Pr(\dist(z,F)<t)\sim\binom n{j+1}h_f(z)t^{d-j}$ as $t\to0$, so the
threshold is set by the least covered points, the minimizers of $h_f$. By Lemma~\ref{lem:ig}(c), $h_f(z)$ is a constant multiple
(depending only on $d$ and $j$) of an average over the $j$-flats through $z$ of a
$(j+1)$-fold integral over the flat of $f(x_1)\cdots f(x_{j+1})$, weighted by the $(d-j)$th power of the volume of the simplex
$\conv\{x_1,\dots,x_{j+1}\}$; it is small where these flats meet little mass. For uniform points in a ball it decreases from the centre to the boundary (Corollary~\ref{cor:ball}), so by
Theorem~\ref{thm:main}(b) the deepest points approach the boundary sphere; for lines in a square they approach the four edge midpoints
(Corollary~\ref{cor:square}), and whether $M_\Omega\subseteq\partial\Omega$ for
every convex body is open (Open problem~\ref{op:minimizers}).

\paragraph{Heuristic.} The constant comes from a simple count. About $\binom n{j+1}h_f(z)\eps^{d-j}$ spanned flats lie within $\eps$ of $z$, so $z$ is uncovered with probability
about $\exp(-\binom n{j+1}h_f(z)\eps^{d-j})$. For points
at distance $r\gg\eps$, a flat near one of them is near the other with conditional probability $O((\eps/r)^{d-j})$
(Lemma~\ref{lem:ig}(b)). So a grid of mesh $\eps^{1-o(1)}$ in a small ball around a minimizer of $h_f$ has about $\eps^{-d+o(1)}$
nearly independent points, each uncovered with probability about $\exp(-\binom n{j+1}m_f(\Omega)\eps^{d-j})$, and about one of them is
uncovered when this probability is $\eps^{d+o(1)}$. As $\eps^{-d}=n^{(j+1)d/(d-j)+o(1)}$ at this scale, solving
$\frac{n^{j+1}}{(j+1)!}m_f(\Omega)\eps^{d-j}=\frac{(j+1)d}{d-j}\log n\,(1+o(1))$ gives
$\eps^{d-j}\sim c_f(\Omega)\log n/n^{j+1}$. This count treats the spanned flats as independent; Section~\ref{sec:rand-proof} shows that their dependence
does not change the constant.

\begin{mainthm}\label{thm:main}
Let $d\ge2$ and $1\le j\le d-1$, let $\Omega\subset\R^d$ be a convex body, and let $X_1,\dots,X_n$ be the first $n$ terms of an
i.i.d.\ sequence (so the samples are nested) with a density $f$ that vanishes outside $\Omega$ and is continuous on $\Omega$. Then almost
surely, as $n\to\infty$,
\begin{enumerate}
\item[(a)] $n^{j+1}(\rho_{\Omega,j}^{(n)})^{d-j}/\log n\to c_f(\Omega)$;
\item[(b)] $\max\{\dist(x,M_f(\Omega)):x\text{ a deepest point of }\Omega\}\to0$.
\end{enumerate}
\end{mainthm}

Part (b) says that every deepest point is close to $M_f(\Omega)$, not that the deepest points fill $M_f(\Omega)$. The nesting of the
samples is used only for the almost sure statements: the propositions of Section~\ref{sec:rand-proof} bound probabilities of events
determined by $X_1,\dots,X_n$ for a single $n$. So for an independent sample for each $n$ the proofs give (a) and (b) in probability,
and Theorem~\ref{thm:rate} with `almost surely, for all large $n$' replaced by `with probability tending to $1$'.

\begin{mainthm}[Rate]\label{thm:rate}
If, in addition to the hypotheses of Theorem~\ref{thm:main}, $f$ is Lipschitz on $\Omega$, then there is a deterministic constant $K_0<\infty$ such that almost surely, for all
large $n$,
\[
  \Bigl|\frac{n^{j+1}(\rho_{\Omega,j}^{(n)})^{d-j}}{\log n}-c_f(\Omega)\Bigr|\le K_0\,\frac{\log\log n}{\log n}.
\]
\end{mainthm}

The factor $\log\log n$ comes from the proof: failure probabilities of order $(\log n)^{-3}$ (summable along a sequence $n_k$
with $\log n_k\asymp\sqrt k$) and polylogarithmic losses in the discretization and in the localization near $M_f(\Omega)$ cost
margins of order $\log\log n/\log n$. We do not know whether this order is sharp (Open problem~\ref{op:rate}). For coverage by balls centred at the points of a Poisson process of
intensity $t$, with the radius scaled so that the coverage probability has a nondegenerate limit, Penrose and Yang~\cite{PY} show that
this probability converges at rate $O(\log\log t/\log t)$, improved to $O(1/\log t)$ when the radius is adjusted by a second-order term;
this concerns the coverage probability, not an almost sure error as in Theorem~\ref{thm:rate}. No rate for (b) follows without information on how $h_f$
grows away from $M_f(\Omega)$.

Theorem~\ref{thm:main} and Theorem~\ref{thm:flats} together compare random points with optimal configurations.

\begin{corollary}[Random versus optimal points]\label{cor:random-vs-opt}
Under the hypotheses of Theorem~\ref{thm:main}, let
$V_\Omega=|\Omega|/(\kappa_j\kappa_{d-j}(\frac12\diam\Omega)^j)$, and let $U_{d,j}$ and $R_j(\Omega)$ be as in
Theorem~\ref{thm:flats}. Then almost surely
\[
  \frac{c_f(\Omega)^{1/(d-j)}}{U_{d,j}R_j(\Omega)}
  \le\liminf_{n\to\infty}\frac{\rho^{(n)}_{\Omega,j}}{\lambda^{(j)}_\Omega(n)\,(\log n)^{1/(d-j)}}
  \le\limsup_{n\to\infty}\frac{\rho^{(n)}_{\Omega,j}}{\lambda^{(j)}_\Omega(n)\,(\log n)^{1/(d-j)}}
  \le\Bigl(\frac{c_f(\Omega)}{(j+1)!\,V_\Omega}\Bigr)^{1/(d-j)}.
\]
\end{corollary}

\begin{proof}
A convex body is compact with nonempty interior, so Theorem~\ref{thm:flats} applies. By Theorem~\ref{thm:main}(a),
almost surely $(\rho^{(n)}_{\Omega,j})^{d-j}=(c_f(\Omega)+o(1))\log n/n^{j+1}$. By Theorem~\ref{thm:flats}(a) and
$\binom n{j+1}\le n^{j+1}/(j+1)!$, $\lambda^{(j)}_\Omega(n)^{d-j}\ge(j+1)!\,V_\Omega/n^{j+1}$ for $n\ge j+1$; and by
Theorem~\ref{thm:flats}(b), $\lambda^{(j)}_\Omega(n)\le(U_{d,j}R_j(\Omega)+o(1))\,n^{-(j+1)/(d-j)}$. Dividing gives both
bounds.
\end{proof}

\begin{remark}[Hypotheses and extensions]\label{rem:Lambda}
The density may vanish on open subsets of $\Omega$ and may jump at $\partial\Omega$. The proof of Theorem~\ref{thm:main} gives (a) and (b) for
every nonempty compact set $\Lambda\subset\R^d$ that is the closure of its interior, with $c_f(\Lambda)$, $M_f(\Lambda)$ and the deepest points
of $\Lambda$; $\Lambda$ need not lie in $\Omega$. In Theorem~\ref{thm:main}, convexity of $\Omega$ is used only through
three consequences: $\Omega$ is compact, it is the closure of its interior, and $|\partial\Omega|=0$ (the last in Lemma~\ref{lem:cont} and
in the positivity part of Lemma~\ref{lem:ig}(c)); so Theorem~\ref{thm:main}, and its extension to $\Lambda$ just stated, hold for every
such $\Omega$, with $f$ a density vanishing outside $\Omega$ and continuous on $\Omega$. Theorem~\ref{thm:rate} uses convexity
also in Lemma~\ref{lem:quant} and Proposition~\ref{prop:lower-rate}.
\end{remark}

\begin{corollary}[The ball]\label{cor:ball}
Let $\Omega=\ball^d$ be the unit ball and $f$ uniform, let $a=d-j$ and $\varpi=\frac{j(d+1)}2$, and let $\mathrm B(\alpha_1,\alpha_2)=\int_0^1t^{\alpha_1-1}(1-t)^{\alpha_2-1}\,dt$ be
Euler's Beta function. Then $h_{\ball^d}(z)$
depends only on $|z|$ and is strictly decreasing in $|z|\in[0,1]$, so its minimizers on $\ball^d$ form the unit sphere, which the
deepest points approach by Theorem~\ref{thm:main}(b), and
\[
  c_{\ball^d}=\frac{(j+1)!\,(j+1)d}{2}\cdot\frac{\mathrm B(\frac a2,\varpi+1)\,\mathrm B(\frac a2,\frac j2)}{\mathrm B(\frac a2,\varpi+\frac j2)}.
\]
\end{corollary}

The proof is at the end of Section~\ref{sec:rand-geom}. For planes ($j=2$, $d\ge3$) this gives $c_{\ball^d}=18d/(d-2)$, as $m_{\ball^d}=1$ for every $d$. Table~\ref{tab:ball} lists the values
for $d\le5$. At the centre the proof gives the
known law of the distance: $\dist(0,F)^2$ has the $\mathrm{Beta}(\frac a2,\varpi+1)$ law, in agreement with~\cite[Corollary~3.7]{KTZ}, which
derives it from the canonical decomposition of Ruben and Miles~\cite{RM} (see~\cite[Theorem~3.3]{KTZ}). The corollary needs $h_{\ball^d}$ everywhere, in particular on the boundary.

\begin{corollary}[The square]\label{cor:square}
For lines ($d=2$, $j=1$) and uniform points in the unit square $\square=[-\frac12,\frac12]^2$,
$h_{\square}(z)=\frac23\int_0^\pi\mathrm{len}_\theta(z)^3\,d\theta$, where $\mathrm{len}_\theta(z)$ is the length of the intersection of $\square$ with the line
through $z$ in direction $\theta$ (for $z\in\R^2$; it may be $0$). The minimizers of $h_\square$ on $\square$ are exactly the four edge midpoints, and, with $\phi=(1+\sqrt5)/2$,
\[
  m_\square=\frac{4\sqrt5+11\log\phi}{12}\approx1.1865,\qquad c_\square=\frac{96}{4\sqrt5+11\log\phi}\approx6.743 ;
\]
the deepest points approach the edge midpoints.
\end{corollary}

For comparison, $h_\square(\pm\frac12,\pm\frac12)=\frac23(\sqrt2+\log(1+\sqrt2))\approx1.530$ and $h_\square(0,0)$ is twice that: at the centre
every chord is a longest chord in its direction, and at a corner this holds for a quarter turn of directions, the other chords being
points, so both values follow from $\int_0^{\pi/4}\sec^3\theta\,d\theta=\frac12(\sqrt2+\log(1+\sqrt2))$. The proof is at the end
of Section~\ref{sec:rand-geom}.

\begin{table}[ht]
\centering
\caption{The constant $c_{\ball^d}=\lim_n n^{j+1}(\rho^{(n)}_{\ball^d,j})^{d-j}/\log n$ for uniform points in the unit
ball (Corollary~\ref{cor:ball}), $d\le5$; decimals to four significant figures.}\label{tab:ball}
\small
\setlength{\tabcolsep}{10pt}
\begin{tabular}{ccccc}
\hline
 & $j=1$ & $j=2$ & $j=3$ & $j=4$\\\hline
$d=2$ & $\frac{9\pi^2}8\approx11.10$ & & & \\
$d=3$ & $10$ & $54$ & & \\
$d=4$ & $\frac{525\pi^2}{512}\approx10.12$ & $36$ & $\frac{2111870475\,\pi^2}{67108864}\approx310.6$ & \\
$d=5$ & $\frac{21}2$ & $30$ & $168$ & $\frac{27000}{13}\approx2077$\\\hline
\end{tabular}
\end{table}

\section{Random points: geometric lemmas}\label{sec:rand-geom}

This section collects estimates for the flat $F$ through $j+1$ independent points with density $f$, and ends with the proofs of
Corollaries~\ref{cor:ball} and~\ref{cor:square}. The lemmas hold for every $j\in\{1,\dots,d-1\}$. Write $a=d-j$ for the codimension, let $f_{\max}=\max_\Omega f$, recall that $\kappa_k$ is the volume of the unit ball of $\R^k$ (Section~\ref{sec:flats}), let $\Sph^{d-1}$ be the unit sphere and $\ball(x,r)=x+r\ball^d$ the
closed ball of radius $r$ about $x$; write $x_+=\max(x,0)$ and $\vol_j$ for $j$-dimensional volume. As $\Omega$ is a convex body, $|\partial\Omega|=0$. In this section, constants $C$ (changing from line
to line) depend only on $d$, $j$, $\diam\Omega$ and $f_{\max}$. For $u\in\mathcal I_j$ let $T(u)$ be the matrix with columns
$u_2-u_1,\dots,u_{j+1}-u_1$ and $L(u)$ its column space, the direction space of $F(u)$. The complement of $\mathcal I_j$, where $T(u)$ has rank $<j$,
lies in the zero set of a $j\times j$ minor, a nonzero polynomial, so it is null; and on $\mathcal I_j$ the projection
$P_{L(u)}=T(T^\top T)^{-1}T^\top$ is continuous, so $u\mapsto\dist(z,F(u))$ is continuous there.

\paragraph{The integral-geometric representation.} Let $G(d,j)$ be the Grassmannian of $j$-dimensional linear subspaces, identified with the orthogonal projections $P_L$ onto
$L\in G(d,j)$. Let $\vartheta$ be a uniform random rotation of $\R^d$, with the normalized Haar measure of $SO(d)$ as its law, and let
$\nu_j$ be the law of $\vartheta L_0$ for a fixed $L_0\in G(d,j)$; it does not depend on $L_0$ and is rotation invariant. As Haar measure
is invariant under multiplication on either side and under inversion, the laws of $\vartheta w$ and $\vartheta^{-1}w$ are rotation invariant, hence uniform on
$\Sph^{d-1}$ for every unit vector $w$. For $L\in G(d,j)$ let $P_{L^\perp}=\mathrm{id}-P_L$ be the
orthogonal projection onto $L^\perp$, so that $\dist(z,L+p)=|p-P_{L^\perp}z|$ for $p\in L^\perp$. For $u\in\mathcal I_j$ let $p(u)=P_{L(u)^\perp}u_1$, so
that $F(u)=L(u)+p(u)$ with $p(u)\in L(u)^\perp$. For $L\in G(d,j)$ and $p\in L^\perp$ the \emph{section integral} is
\[
  g_L(p)=\int_{L^{j+1}}\prod_{i=1}^{j+1}f(\ell_i+p)\,\vol_j(\conv\{\ell_1,\dots,\ell_{j+1}\})^a\,d\ell ,
\]
with $d\ell$ Lebesgue measure on $L^{j+1}$. By Lemma~\ref{lem:rep} below, $b\,g_L(p)$ is the joint density of the direction and
offset $(L(U),p(U))$ of $F$ with respect to $dp\,\nu_j(dL)$. For $L=\vartheta L_0$ (which has law $\nu_j$) and a unit vector $w_0$, $\Upsilon=|P_{L^\perp}w_0|^2=|P_{L_0^\perp}\vartheta^{-1}w_0|^2$ is the sum of $a$
squared coordinates of a uniform unit vector of $\R^d$; writing that vector as a normalized Gaussian vector shows that $\Upsilon$ has
the $\mathrm{Beta}(\frac a2,\frac j2)$ law.

\paragraph{Measurability.} All functions of $L$, or of $(L,p)$, defined below by integrals over $L^k$ or $(L^\perp)^k$ are Borel: for Borel $\Psi\ge0$, Fubini on
$\R^d=L\oplus L^\perp$ gives
\[
  \int_{L^k}\Psi(L,\ell)\,d\ell=(2\pi)^{-ak/2}\int_{(\R^d)^k}\Psi(L,P_Lx_1,\dots,P_Lx_k)e^{-\sum_i|P_{L^\perp}x_i|^2/2}\,dx,
\]
which is Borel by Tonelli as $(L,x)\mapsto P_Lx$ is continuous; similarly for $(L^\perp)^k$ and with a Borel parameter such as $p$. We use this without further mention.

The first lemma, the affine Blaschke--Petkantschin formula in our notation, turns probabilities for $F$ into integrals over directions
$L$ and offsets $p$; all later estimates start from it.

\begin{lemma}[Representation]\label{lem:rep}
The map $(L,p)\mapsto g_L(p)$ on $\{(L,p)\in G(d,j)\times\R^d:p\in L^\perp\}$ is Borel, $g_L\le C$, and there is $b>0$ depending only on
$d$ and $j$ such that for every Borel $\psi\ge0$ on $\{(L,p):p\in L^\perp\}$,
\begin{equation}\label{eq:BP}\tag{BP}
  \E\,\psi\bigl(L(U),p(U)\bigr)=b\int_{G(d,j)}\int_{L^\perp}\psi(L,p)\,g_L(p)\,dp\,\nu_j(dL),\qquad U=(U_1,\dots,U_{j+1}).
\end{equation}
\end{lemma}

All normalizations are absorbed into $b$, and its value in~\cite{SW} is not used: where $b$ is needed, \eqref{eq:BP} with $\psi\equiv1$
gives $b^{-1}=\int\!\int g_L\,dp\,\nu_j(dL)$.

\begin{proof}
The integrand of $g_L(p)$ vanishes unless every $\ell_i$ lies in $\mathcal K=\{\ell\in L:\ell+p\in\Omega\}$, a set of diameter
$\le\diam\Omega$; so $\vol_j\mathcal K$ and the simplex volumes are at most $\kappa_j(\diam\Omega)^j$, and
$g_L\le f_{\max}^{j+1}(\kappa_j(\diam\Omega)^j)^{d+1}$.
The affine Blaschke--Petkantschin formula (see~\cite[Theorem~7.2.7]{SW}) states that, for some $b>0$ depending only on $d$ and $j$
and all measurable $\chi\ge0$ on $(\R^d)^{j+1}$,
\[
  \int_{(\R^d)^{j+1}}\chi\,dx=b\int_{G(d,j)}\int_{L^\perp}\int_{(L+p)^{j+1}}\chi\,\vol_j(\conv\{x_i\})^a\,dx\,dp\,\nu_j(dL).
\]
Take $\chi(x)=\prod_if(x_i)\,\psi(L(x),p(x))$ for $x\in\mathcal I_j$ and $\chi(x)=0$ otherwise,
which is Borel as $x\mapsto(P_{L(x)},p(x))$ is continuous on $\mathcal I_j$; its integral is the left side of \eqref{eq:BP}, as the complement
of $\mathcal I_j$ is null. On $(L+p)^{j+1}$ every tuple of positive weight spans $L+p$, and $x_i=\ell_i+p$ gives \eqref{eq:BP}.
\end{proof}

The next lemma is what makes $h_f$ continuous across $\partial\Omega$, although $f$ may jump there.

\begin{lemma}[Continuity of section integrals]\label{lem:cont}
For every $z\in\R^d$ the set of $L\in G(d,j)$ with $\vol_j((z+L)\cap\partial\Omega)>0$ is Borel and $\nu_j$-null, and for $L$
outside it the map $p\mapsto g_L(p)$ on $L^\perp$ is continuous at $P_{L^\perp}z$.
\end{lemma}

\begin{proof}
Fix $z$ and $L$, let $p_0=P_{L^\perp}z$ (so $z+L=L+p_0$) and $Z_L=\{\ell\in L:\ell+p_0\in\partial\Omega\}$, so that $\vol_j(Z_L)=\int_L\ind_{\partial\Omega}(z+\ell)\,d\ell$.
All $\ell\in L$ with $f(\ell+p)\ne0$ for some $|p-p_0|\le1$ lie in a fixed bounded set, so the integrands of $g_L(p)$, $|p-p_0|\le1$, are
dominated by a constant times the indicator of a bounded subset of $L^{j+1}$. If $\ell+p_0\notin\Omega$, then $f(\ell+p)=0$ for $p$ near $p_0$
($\Omega$ is closed); if $\ell+p_0\in\inter\Omega$, then $f(\ell+p)\to f(\ell+p_0)$ ($f$ is continuous on $\Omega$). So the integrand converges as
$p\to p_0$ for every $(\ell_1,\dots,\ell_{j+1})$ with no $\ell_i\in Z_L$, and by dominated convergence $g_L$ is continuous at $p_0$ whenever
$\vol_j(Z_L)=0$. The set of $L$ with $\vol_j(Z_L)>0$ is Borel by the measurability paragraph, and it remains to show that it is $\nu_j$-null.
Let $\Theta$ be uniform on $\Sph^{d-1}$. For Borel $\chi\ge0$ on $\R^d$,
Tonelli's theorem on the rotation group times $L_0$, the uniformity of $\vartheta w$ for unit vectors $w$, and polar coordinates in $L_0$ and in $\R^d$ give
\begin{equation}\label{eq:polar}
  \int_{G(d,j)}\int_L\chi(\ell)|\ell|^a\,d\ell\,\nu_j(dL)=\int_{L_0}\E\chi(|\ell|\Theta)\,|\ell|^a\,d\ell=j\kappa_j\int_0^\infty\E\chi(r\Theta)\,r^{d-1}\,dr
  =\frac{j\kappa_j}{d\kappa_d}\int_{\R^d}\chi .
\end{equation}
With $\chi=\ind_{\partial\Omega}(z+\cdot)$ the right side is a multiple of $|\partial\Omega|=0$, so for $\nu_j$-almost every $L$,
$\int_L\ind_{\partial\Omega}(z+\ell)|\ell|^a\,d\ell=0$, hence $\vol_j(Z_L)=0$.
\end{proof}

Lemma~\ref{lem:ig} collects the three facts about one spanned flat used in Section~\ref{sec:rand-proof}: a bound for one point, a bound for
two points (which controls pairs of test points), and the limit defining $h_f$.

\begin{lemma}[Spanned flats]\label{lem:ig}
Let $t>0$.
\begin{enumerate}
\item[(a)] For $z\in\R^d$, $\Pr(\dist(z,F)<t)\le Ct^a$ and $\Pr(\dist(z,F)=t)=0$.
\item[(b)] For $x\ne y$, $\Pr(\dist(x,F)<t,\ \dist(y,F)<t)\le Ct^{2a}|x-y|^{-a}$.
\item[(c)] As $t\to0$, $t^{-a}\Pr(\dist(z,F)<t)$ converges, uniformly on compact subsets of $\R^d$, to
$H(z)=b\kappa_a\int_{G(d,j)}g_L(P_{L^\perp}z)\,\nu_j(dL)$; thus $h_f$ exists, equals $H$, and is continuous and positive on $\R^d$.
\end{enumerate}
\end{lemma}

\begin{proof}
As $\dist(z,F(u))=|p(u)-P_{L(u)^\perp}z|$, \eqref{eq:BP} applies to events defined by distances to $F$.

(a) Take $\psi=\ind\{|p-P_{L^\perp}z|<t\}$, resp.\ $\ind\{|p-P_{L^\perp}z|=t\}$; these sets of $p\in L^\perp$ have measure $\kappa_at^a$ and $0$, and $g_L\le C$.

(b) With $F=L+p$, $p\in L^\perp$, both events force $|p-P_{L^\perp}x|<t$ and $|p-P_{L^\perp}y|<t$. For fixed $L$ the first confines $p$ to a ball of
$L^\perp$ of measure $\kappa_at^a$; together they force $|P_{L^\perp}(x-y)|<2t$, a condition on $L$ alone. As the $\mathrm{Beta}(\frac a2,\frac j2)$ density is at most $Cv^{a/2-1}$ on $[0,\frac12]$,
$\nu_j\{L:|P_{L^\perp}w_0|<s\}=\Pr(\Upsilon<s^2)\le Cs^a$ for all $s>0$ and unit vectors $w_0$. With $w_0=(x-y)/|x-y|$ and $s=2t/|x-y|$, \eqref{eq:BP} gives the bound.

(c) Let $t_m>0$, $t_m\to0$ and $z_m\to z$. For $L$
outside a $\nu_j$-null Borel set (Lemma~\ref{lem:cont}), $g_L$ is continuous at $P_{L^\perp}z$, so $t_m^{-a}\int_{|p-P_{L^\perp}z_m|<t_m}g_L(p)\,dp\to\kappa_ag_L(P_{L^\perp}z)$
and $g_L(P_{L^\perp}z_m)\to g_L(P_{L^\perp}z)$; all these are at most $C$. By \eqref{eq:BP} and dominated convergence,
$t_m^{-a}\Pr(\dist(z_m,F)<t_m)\to H(z)$ and $H(z_m)\to H(z)$. So $H$ is continuous, and, as $t_m\to0$ and $z_m\to z$ were arbitrary, the
convergence is uniform on compact sets (apply this to a convergent subsequence of a sequence violating uniformity).

For positivity, fix $z$. As $|\partial\Omega|=0$, $\int_{\inter\Omega}f=1$, so $f(o)>0$ for some $o\in\inter\Omega$, and by continuity there
are $r_0,f_0>0$ with $\ball(o,r_0)\subseteq\Omega$ and $f\ge f_0$ on $\ball(o,r_0)$. Let $L_1\in G(d,j)$ contain $o-z$. On an open neighbourhood $\mathcal V$
of $L_1$, $\dist(o,L+P_{L^\perp}z)=|P_{L^\perp}(o-z)|<r_0/2$, so $(L+P_{L^\perp}z)\cap \ball(o,r_0)$ contains a $j$-ball of radius $r_0/2$ on which $f\ge f_0$, and
$g_L(P_{L^\perp}z)>0$. As rotations act transitively on the
compact space $G(d,j)$, finitely many rotated copies of $\mathcal V$ cover it; each has measure $\nu_j(\mathcal V)$ by rotation invariance, so
$\nu_j(\mathcal V)>0$ and $H(z)>0$.
\end{proof}

For Theorem~\ref{thm:rate} we need the convergence in Lemma~\ref{lem:ig}(c) with an error bound, and a modulus of continuity for $h_f$.

\begin{lemma}[Quantitative profile]\label{lem:quant}
Assume, in addition, that $f$ is Lipschitz on $\Omega$: $|f(x)-f(y)|\le\operatorname{Lip}(f)|x-y|$ for $x,y\in\Omega$. Let $r>0$ be
the inradius of $\Omega$ and fix a ball $\ball(o,r)\subseteq\Omega$. There is $C$, depending only on $d$, $j$, $\diam\Omega$, $r$, $f_{\max}$ and $\operatorname{Lip}(f)$, such that
\begin{enumerate}
\item[(a)] $\bigl|t^{-a}\Pr(\dist(z,F)<t)-h_f(z)\bigr|\le Ct\log(2/t)$ for $z\in\R^d$ and $0<t\le1$;
\item[(b)] $|h_f(z)-h_f(z')|\le C\delta\log(2/\delta)$ for $z,z'\in\R^d$ with $0<\delta=|z-z'|\le1$.
\end{enumerate}
\end{lemma}

For $j\ge2$ the bounds are $Ct$ and $C\delta$.

\begin{proof}
Let $S_t=\{x\in\R^d:\dist(x,\partial\Omega)\le t\}$, the closed $t$-neighbourhood of $\partial\Omega$, and
$\Omega^{(s)}=\Omega+s\ball^d=\{x:\dist(x,\Omega)\le s\}$ for $s>0$.

\emph{Step 1 (one section).} Fix $L\in G(d,j)$, $p\in L^\perp$ and $q\in L^\perp$ with $|q|\le t\le1$. We show
\begin{equation}\label{eq:quant-section}
  |g_L(p+q)-g_L(p)|\le C\,t+C\vol_j\bigl((p+L)\cap S_t\bigr).
\end{equation}
For $x\in\R^d$, $|f(x+q)-f(x)|\le\operatorname{Lip}(f)|q|\,\ind\{x\in\Omega^{(1)}\}+f_{\max}\ind\{x\in S_t\}$. If $x$ and $x+q$ both
lie in $\Omega$, this is the Lipschitz bound. If exactly one of them does, the segment between them meets $\partial\Omega$, so
$\dist(x,\partial\Omega)\le|q|\le t$. If neither does, both values are $0$. Write the difference of the products $\prod_if(\ell_i+p+q)$ and $\prod_if(\ell_i+p)$ as a telescoping sum of $j+1$ terms. Each
term is a product of $j$ factors, each bounded by $f_{\max}$ and vanishing unless the corresponding $\ell_k+p$ lies in
$\Omega^{(1)}$, and one difference $f(\ell_i+p+q)-f(\ell_i+p)$. Hence
\[
  \begin{aligned}
  \Bigl|\prod_if(\ell_i+p+q)-\prod_if(\ell_i+p)\Bigr|\le{}&f_{\max}^j\sum_{i=1}^{j+1}\Bigl(\operatorname{Lip}(f)t\,\ind\{\ell_i+p\in\Omega^{(1)}\}
  +f_{\max}\ind\{\ell_i+p\in S_t\}\Bigr)\\&\times\prod_{k\ne i}\ind\{\ell_k+p\in\Omega^{(1)}\},
  \end{aligned}
\]
where a factor $f(\ell_k+p+q)\ne0$ forces $\ell_k+p\in\Omega-q\subseteq\Omega^{(1)}$, and $S_t\subseteq\Omega^{(1)}$ as $t\le1$. The set
$\mathcal K_1=\{\ell\in L:\ell+p\in\Omega^{(1)}\}$ has diameter at most $\diam\Omega+2$, so $\vol_j\mathcal K_1\le C$ and $\vol_j(\conv\{\ell_1,\dots,\ell_{j+1}\})\le C$
for $\ell_1,\dots,\ell_{j+1}\in\mathcal K_1$. Multiplying by $\vol_j(\conv\{\ell_1,\dots,\ell_{j+1}\})^a$ and integrating over $L^{j+1}$ gives \eqref{eq:quant-section}, as
$\{\ell\in L:\ell+p\in S_t\}$ is a translate of $(p+L)\cap S_t$.

\emph{Step 2 (the boundary layer).} Write $D_\Omega=\diam\Omega$ in this step; then $2r\le D_\Omega$. We show that for $0<t\le1$, $y\in\R^d$ and $R>0$,
\begin{equation}\label{eq:layer}
  |S_t\cap\ball(y,R)|\le Ct\,R^{d-1}.
\end{equation}
For $t>t_1=r^2/(2D_\Omega)$ this follows from $|S_t\cap\ball(y,R)|\le\min(\kappa_dR^d,|\Omega^{(1)}|)\le CR^{d-1}\le(C/t_1)tR^{d-1}$. Let $t\le t_1$, write
points as $o+sw$ with $w\in\Sph^{d-1}$, and let $\varrho(w)=\max\{s\ge0:o+sw\in\Omega\}\in[r,D_\Omega]$. By convexity, if $o+sw\in S_t$ then
$|s-\varrho(w)|\le tD_\Omega/r$: inside $\Omega$, $\ball(o+sw,(1-s/\varrho(w))r)\subseteq\Omega$, so $\varrho(w)-s\le t\varrho(w)/r$; outside,
$o+sw\in\Omega+t\ball^d\subseteq o+(1+t/r)(\Omega-o)$, so $s\le(1+t/r)\varrho(w)$. So, in polar coordinates about $o$, $S_t$ lies in a shell of
radial thickness $2tD_\Omega/r$ at radii in $[r/2,2D_\Omega]$, and $|S_t\cap\ball(y,R)|$ is at most $Ct$ times the measure of the set of
$w$ for which the ray $\{o+sw:s\ge r/2\}$ meets $\ball(y,R)$. If $R<r/4$ and this set is nonempty, then
$|y-o|\ge r/2-R>r/4$, so it lies in the cap about $(y-o)/|y-o|$ of angular radius $\alpha$ with $\sin\alpha=R/|y-o|<4R/r$, and
$\alpha\le\frac\pi2\sin\alpha$; if $R\ge r/4$, bound its measure by $|\Sph^{d-1}|\le C(4R/r)^{d-1}$. So its measure is at most $C(R/r)^{d-1}$. This proves \eqref{eq:layer}; with $\ball(y,R)\supseteq\Omega^{(1)}$ it gives
$|S_t|\le Ct$.

\emph{Step 3 (averaging over $L$).} For $z\in\R^d$ put $\Phi_t(z)=\int_{G(d,j)}\vol_j\bigl((z+L)\cap S_t\bigr)\,\nu_j(dL)$. By \eqref{eq:polar}
with the Borel function $\chi(\ell)=\ind_{S_t}(z+\ell)|\ell|^{-a}$ (and $\chi(0)=0$), and the layer-cake formula with the substitution
$u=R^{-a}$,
\[
  \Phi_t(z)=\frac{j\kappa_j}{d\kappa_d}\int_{S_t}|x-z|^{-a}\,dx=\frac{j\kappa_j}{d\kappa_d}\int_0^\infty aR^{-a-1}\bigl|S_t\cap\{x:|x-z|<R\}\bigr|\,dR .
\]
Bound the last measure by $\kappa_dR^d$ for $R<t$, by \eqref{eq:layer} for $t\le R\le1$, and by $|S_t|\le Ct$ for $R>1$. As $(d-1)-(a+1)=j-2$ and
$\int_t^1R^{j-2}\,dR\le\log(1/t)$ for $j=1$ and $\le1/(j-1)$ for $j\ge2$, this gives, for $0<t\le1$,
\[
  \Phi_t(z)\le C\Bigl(t^j+t\int_t^1R^{j-2}\,dR+t\Bigr)\le Ct\log(2/t).
\]

\emph{Step 4 (conclusion).} By \eqref{eq:BP} with $\psi=\ind\{|p-P_{L^\perp}z|<t\}$ and Lemma~\ref{lem:ig}(c),
\[
  t^{-a}\Pr(\dist(z,F)<t)-h_f(z)=b\int_{G(d,j)}t^{-a}\int_{q\in L^\perp,\,|q|<t}\bigl(g_L(P_{L^\perp}z+q)-g_L(P_{L^\perp}z)\bigr)\,dq\,\nu_j(dL),
\]
since the ball $\{q\in L^\perp:|q|<t\}$ has measure $\kappa_at^a$. By \eqref{eq:quant-section} with $p=P_{L^\perp}z$ (so that
$p+L=z+L$), the absolute value is at most $b\kappa_a\bigl(Ct+C\Phi_t(z)\bigr)\le Ct\log(2/t)$, which is (a). For (b), let $t=\delta$. Then
$P_{L^\perp}z'=P_{L^\perp}z+q$ with $q=P_{L^\perp}(z'-z)$, $|q|\le t$, so by Lemma~\ref{lem:ig}(c) and \eqref{eq:quant-section},
\[
  \begin{aligned}
  |h_f(z)-h_f(z')|&\le b\kappa_a\int_{G(d,j)}\bigl|g_L(P_{L^\perp}z)-g_L(P_{L^\perp}z')\bigr|\,\nu_j(dL)\\
  &\le b\kappa_a\bigl(Ct+C\Phi_t(z)\bigr)\le C\delta\log(2/\delta).
  \end{aligned}
\]
For $j\ge2$ the bound on $\Phi_t$ is $Ct$.
\end{proof}

The last lemma handles the clumps of Section~\ref{sec:rand-results}: (a) shows that requiring $\sd_z>\tau$ removes little, and (b) bounds the pair
term once it is required.

\begin{lemma}[Sub-tuples]\label{lem:share}
For a $(j+1)$-tuple $u$ and $z\in\R^d$ let $\sd_z(u)$ be the smallest distance from $z$ to the affine hull of $j$ of the entries of
$u$ (for $j=1$, $\sd_z(u)=\min_i|z-u_i|$). Thus $\sd_z(u)\le\tau$ means that $j$ entries of $u$ already span a $(j-1)$-flat within $\tau$ of $z$, the clump situation of
Figure~\ref{fig:clump}; $\sd_z$ is Borel on $\mathcal I_j$, being a minimum of $j+1$ functions continuous there. For $z,z'\in\R^d$ and $\eps,\tau>0$:
\begin{enumerate}
\item[(a)] $\Pr(\dist(z,F)<\eps,\ \sd_z(U_1,\dots,U_{j+1})\le\tau)\le C\eps^a\tau^{1/2}$;
\item[(b)] if $1\le i\le j$ and $S = (U_1, \dots, U_i)$, $V = (U_{i+1}, \dots, U_{j+1})$, $V' = (U'_{i+1}, \dots, U'_{j+1})$ are independent
tuples of independent points with density $f$ (and $F(S,V)$, $\sd_z(S,V)$ refer to the concatenated tuple), then
\[
  \begin{aligned}
  J:={}&\Pr\bigl(\dist(z,F(S,V))<\eps,\ \sd_z(S,V)>\tau,\ \dist(z',F(S,V'))<\eps,\ \sd_{z'}(S,V')>\tau\bigr)\\
  \le{}&C\eps^{2a}\tau^{\frac12-a}.
  \end{aligned}
\]
\end{enumerate}
\end{lemma}

In (b) the tuples $(S,V)$ and $(S,V')$ almost surely share exactly the $i$ points of $S$, as in the pair term of Janson's inequality.

\begin{proof}
\emph{Step 0.} If $\Pi$ is a $(j-1)$-flat meeting $\Omega$ (a point of $\Omega$ if $j=1$), $\delta=\dist(z,\Pi)>0$ and $t>0$, then
$\Pr(\dist(z,\aff(\Pi,U_{j+1}))\le t)\le C_\star(t/\delta)^a$, with a constant $C_\star\ge1$. Indeed, let $t<\delta$ (otherwise use $C_\star\ge1$), let $W$ be the orthogonal complement of the direction space $\Pi_0$ of $\Pi$, so
$\dim W=a+1$, and let $P_W\Pi=\{x_1\}$, so $|P_Wz-x_1|=\delta$. Almost surely $\aff(\Pi,U_{j+1})$ is the preimage under $P_W$ of the line through
$x_1$ and $P_WU_{j+1}$, so its distance from $z$ is $\delta\sin\omega$, with $\omega$ the angle between that line and $P_Wz-x_1$, and the event
forces $\omega\le\pi t/(2\delta)$. With $x_0\in\Pi\cap\Omega$, the component $P_W(U_{j+1}-x_0)$ then lies in a double cone in $W$ of
half-angle $\pi t/(2\delta)$, truncated at radius $\diam\Omega$, of volume at most $C(t/\delta)^a$; by Fubini on $\R^d=\Pi_0\oplus W$ the
probability is at most $Cf_{\max}(t/\delta)^a$.

\emph{Step 1.} Let $D$ be the distance from $z$ to the affine hull of $j$ independent points with density $f$. Then $\Pr(D\le s)\le
Cs^{a+1}$ for $s>0$ : for $j=1$, $D=|z-U_1|$ and $\Pr(D\le s)\le f_{\max}\kappa_ds^d$; for $j\ge2$, $\Pr(D\le s)\le\Pr(D<2s)$ and Lemma~\ref{lem:ig}(a)
for $(j-1)$-flats (codimension $a+1$) applies. Hence $D>0$ almost surely and, as $(a+1)/(a+\frac12)>1$,
\[
  \E D^{-a-\frac12}\le1+\int_1^\infty\Pr\bigl(D<s^{-1/(a+\frac12)}\bigr)\,ds\le1+C\int_1^\infty s^{-\frac{a+1}{a+1/2}}\,ds\le C.
\]

(a) Let $D=\dist(z,\aff(U_1,\dots,U_j))$. By exchangeability it suffices to bound $\Pr(\dist(z,F)<\eps,\ D\le\tau)$ and multiply by $j+1$. By
Step~0 given $U_1,\dots,U_j$ (applied to the flat $\aff(U_1,\dots,U_j)$, which almost surely has dimension $j-1$ and contains $U_1\in\Omega$;
$D>0$ almost surely) and $D^{-a}\le\tau^{1/2}D^{-a-\frac12}$ on $\{D\le\tau\}$, this is at most
$C\eps^a\E[D^{-a}\ind\{D\le\tau\}]\le C\eps^a\tau^{1/2}\E D^{-a-\frac12}\le C\eps^a\tau^{1/2}$.

(b) Let $\mathcal A_z=\{u\in\mathcal I_j:\dist(z,F(u))<\eps,\ \sd_z(u)>\tau\}$, an open set, and for a fixed tuple $\mathbf s\in(\R^d)^i$ let
$q_z(\mathbf s)=\Pr((\mathbf s,V)\in\mathcal A_z)$, a Borel function of $\mathbf s$ by Fubini (it vanishes unless the entries of $\mathbf s$ are
affinely independent). As $S$, $V$ and $V'$ are independent and $V'$ has the law of $V$, Fubini gives $J=\E[q_z(S)q_{z'}(S)]$, and by the Cauchy--Schwarz
inequality $J\le(\E q_z(S)^2)^{1/2}(\E q_{z'}(S)^2)^{1/2}$; so it suffices to bound $\E q_z(S)^2$ uniformly in $z$. Write $V=(V^-,U_{j+1})$ ($V^-$ is empty if $i=j$). The
first event requires $D>\tau$ for $D=\dist(z,\aff(S,V^-))$, which has the law of Step~1. Almost surely $\aff(S,V^-)$ is a $(j-1)$-flat (a point if $j=1$) through
$U_1\in\Omega$, and $U_{j+1}$ is independent of $(S,V^-)$, so by Step~0 the conditional probability of the first event given $(S,V^-)$ is at
most $C\eps^aD^{-a}\ind\{D>\tau\}$. Hence $q_z(S)\le C\eps^a\E[D^{-a}\ind\{D>\tau\}\mid S]$ almost surely, and by conditional Jensen and
$D^{-2a}\le\tau^{\frac12-a}D^{-a-\frac12}$ on $\{D>\tau\}$, $\E q_z(S)^2\le C\eps^{2a}\tau^{\frac12-a}\E D^{-a-\frac12}\le C\eps^{2a}\tau^{\frac12-a}$.
\end{proof}

\begin{proof}[Proof of Corollary~\ref{cor:ball}]
Let $f=1/\kappa_d$ on $\ball^d$. For $L\in G(d,j)$ and $p\in L^\perp$ with $|p|<1$, $(L+p)\cap\ball^d$ is the $j$-ball of radius
$(1-|p|^2)^{1/2}$ about $p$ (for $|p|\ge1$ it is at most a point, so $g_L(p)=0$). Substituting $\ell_i=(1-|p|^2)^{1/2}w_i$ in the definition
of $g_L(p)$ and using $j(j+1)+ja=2\varpi$ gives $g_L(p)=g_0(1-|p|^2)_+^{\varpi}$ with $g_0=g_L(0)$, which does not depend on $L$ as
$\ball^d$, $f$ and Lebesgue measure are rotation invariant. By \eqref{eq:BP} with
$\psi\equiv1$ and polar coordinates in $L^\perp$, $1=bg_0\int_{\R^a}(1-|p|^2)_+^\varpi\,dp=bg_0\cdot\frac{a\kappa_a}2\mathrm B(\frac a2,\varpi+1)$. By
Lemma~\ref{lem:ig}(c), for $z\in\R^d$,
\[
  h_{\ball^d}(z)=b\kappa_ag_0\,\E\bigl(1-|z|^2\Upsilon\bigr)_+^\varpi=\frac{2}{a\,\mathrm B(\frac a2,\varpi+1)}\E\bigl(1-|z|^2\Upsilon\bigr)_+^\varpi,
\]
where $\Upsilon=|P_{L^\perp}w_0|^2\sim\mathrm{Beta}(\frac a2,\frac j2)$ for $L$ with law $\nu_j$ (see the beginning of this section) and a unit vector $w_0$ with $z=|z|w_0$
(any $w_0$ if $z=0$), so that $|P_{L^\perp}z|^2=|z|^2\Upsilon$; so $h_{\ball^d}(z)$
depends only on $|z|$. As $\Upsilon>0$ almost surely and $\varpi>0$, $s\mapsto\E(1-s\Upsilon)_+^\varpi$ is strictly decreasing on $[0,1]$, so $h_{\ball^d}$
is strictly decreasing in $|z|\in[0,1]$. As $\E(1-\Upsilon)^\varpi=\mathrm B(\frac a2,\frac j2+\varpi)/\mathrm B(\frac a2,\frac j2)$,
$m_{\ball^d}=2\mathrm B(\frac a2,\varpi+\frac j2)/(a\,\mathrm B(\frac a2,\varpi+1)\mathrm B(\frac a2,\frac j2))$, and $c_{\ball^d}=(j+1)!\,(j+1)d/(a\,m_{\ball^d})$ is
the stated formula. For $j=2$, $\varpi+1=\varpi+\frac j2$, so $m_{\ball^d}=2/(a\,\mathrm B(\frac a2,1))=1$ and $c_{\ball^d}=3!\cdot3d/a=18d/(d-2)$. For $d=2$, $j=1$: $\varpi=\frac32$ and
$c_{\ball^2}=4\,\mathrm B(\frac12,\frac52)\mathrm B(\frac12,\frac12)/\mathrm B(\frac12,2)=4\cdot\frac{3\pi}8\cdot\pi\big/\frac43=\frac{9\pi^2}8$. For $d=3$, $j=1$: $a=2$,
$\varpi=2$ and $c_{\ball^3}=6\,\mathrm B(1,3)\mathrm B(1,\frac12)/\mathrm B(1,\frac52)=6\cdot\frac13\cdot2\big/\frac25=10$. The other entries of
Table~\ref{tab:ball} follow in the same way from $\mathrm B(\alpha_1,\alpha_2)=\Gamma(\alpha_1)\Gamma(\alpha_2)/\Gamma(\alpha_1+\alpha_2)$.
\end{proof}

\begin{proof}[Proof of Corollary~\ref{cor:square}]
The formula for $h=h_\square$ follows from Lemma~\ref{lem:ig}(c) with $\kappa_1=2$ and $\nu_1(d\theta)=d\theta/\pi$, as a segment of length $s$ has $\int\!\int|x_1-x_2|\,dx_1\,dx_2=s^3/3$ and
$b=\pi$ (by \eqref{eq:BP} with $\psi\equiv1$ for the uniform density on the unit disk, where $g_L(p)=8(1-p^2)^{3/2}/(3\pi^2)$ for $|p|\le1$).
Let $L_\square(\theta)=1/\max(|\cos\theta|,|\sin\theta|)$, the largest chord length in direction $\theta$. The images of the triangle
$T_\square=\{(x,y):0\le x\le-y\le\frac12\}$ under the eight symmetries of $\square$ cover $\square$, and $h$ is invariant under them (each maps
chords of $\square$ to chords of the same length and acts on directions by a measure-preserving map of $[0,\pi)$), so it suffices to
show that $h(z)>h(0,-\frac12)$ for $z\in T_\square\setminus\{(0,-\frac12)\}$.

\emph{The lower edge.} For $z=(x,-\frac12)$, a direction at angle $\theta\in(0,\frac\pi2)$ from the edge, towards the side at horizontal
distance $u$, gives a chord of length $u/\cos\theta$ if $\tan\theta\le1/u$ and $1/\sin\theta$ otherwise (with $u=\frac12-x$ to the right and
$u=\frac12+x$ to the left). Hence $h(x,-\frac12)=F_\square(\frac12-x)+F_\square(\frac12+x)$, where for $0<u\le1$ and $\theta_u=\arctan(1/u)$
\[
  F_\square(u)=\tfrac23\Bigl(u^3\int_0^{\theta_u}\sec^3\theta\,d\theta+\int_{\theta_u}^{\pi/2}\csc^3\theta\,d\theta\Bigr)
  =\tfrac13\bigl(2u\sqrt{1+u^2}+u^3\operatorname{asinh}(1/u)+\operatorname{asinh}(u)\bigr),
\]
using the standard antiderivatives of $\sec^3$ and $\csc^3$ and $\sec\theta_u=\sqrt{1+u^2}/u$, $\csc\theta_u=\sqrt{1+u^2}$,
$\cot\theta_u=u$; and $F_\square(0)=0$ (from a corner, the chords towards the adjacent side are points), which is
also the limit of the closed form. Then $F_\square'(u)=\sqrt{1+u^2}+u^2\operatorname{asinh}(1/u)$ and $F_\square''(u)=2u\operatorname{asinh}(1/u)>0$, so
$\frac d{dx}h(x,-\frac12)=F_\square'(\frac12+x)-F_\square'(\frac12-x)>0$ for $0<x<\frac12$, and $h(x,-\frac12)>h(0,-\frac12)$ for $0<x\le\frac12$, as $F_\square$ is
continuous. As $\operatorname{asinh}(\frac12)=\log\phi$ and $\operatorname{asinh}(2)=\log(2+\sqrt5)=3\log\phi$, the value is
\[
  2F_\square(\tfrac12)=\tfrac23\bigl(\tfrac{\sqrt5}2+\tfrac18\operatorname{asinh}(2)+\operatorname{asinh}(\tfrac12)\bigr)=(4\sqrt5+11\log\phi)/12 .
\]

\emph{Moving up.} Fix $x\in[0,\frac12)$ and $-\frac12<y\le-x$, and let $\theta$ be a direction that is not parallel to a side or a diagonal of
$\square$ and is not the direction from $(x,-\frac12)$ or $(x,y)$ to a corner (finitely many directions are excluded). For
$t\in\{-\frac12,y\}$, the chord through $(x,t)$ in direction $\theta$ joins either two opposite sides, and then has length $L_\square(\theta)$, or the
two sides at a corner $w$, which it cuts off, and then it lies in the triangle cut off from $\square$ by the diagonal through the two
neighbours of $w$. As $(x,t)$ lies weakly below both diagonals ($x+t\le0$ and $t-x\le0$), it can lie on such a chord for an upper corner $w$ only if it
lies on the diagonal and the chord runs along it (the endpoints of the chord are on the two sides at $w$, and $(x,t)$ is not a corner),
which is excluded; so $w$ is a lower corner. Exactly one lower corner $v$ is such that lines in direction $\theta$ cut off triangles from the quadrant bounded by its two
sides (extended); these triangles are similar, with hypotenuse proportional to the distance from $v$ to the line. Let $\lambda_\square(t)$ be the
hypotenuse for the line through $(x,t)$. A line in direction $\theta$ meets the quadrant exactly in this hypotenuse and $\square$ lies in the quadrant, so
$\mathrm{len}_\theta(x,t)\le\lambda_\square(t)$, with equality if the chord cuts off $v$; and $\mathrm{len}_\theta(x,t)\le L_\square(\theta)$. A chord that cuts off a lower corner meets that corner's quadrant in a bounded segment, so the corner is $v$; hence
$\mathrm{len}_\theta(x,t)=\min(L_\square(\theta),\lambda_\square(t))$. With $\varsigma=|\tan\theta|$, the legs of the triangle at $v$ are $u+(t+\frac12)/\varsigma$ and $(t+\frac12)+\varsigma u$, where $u$ is the
distance from $(x,t)$ to the vertical side at $v$ ($u=\frac12-x$ if $v=(\frac12,-\frac12)$ and $u=\frac12+x$ if $v=(-\frac12,-\frac12)$); both increase strictly with $t$, so $\lambda_\square(y)>\lambda_\square(-\frac12)$ and $\mathrm{len}_\theta(x,y)\ge\mathrm{len}_\theta(x,-\frac12)$. For directions at a small angle
$\theta>0$ above the edge and pointing right, the chord through $(x,-\frac12)$ ends on the right side and has length
$(\frac12-x)/\cos\theta<L_\square(\theta)$; it cuts off $v=(\frac12,-\frac12)$, so it equals $\lambda_\square(-\frac12)$, and
$\mathrm{len}_\theta(x,y)=\min(L_\square(\theta),\lambda_\square(y))>\lambda_\square(-\frac12)=\mathrm{len}_\theta(x,-\frac12)$. As this interval of
directions has positive length, the inequality between the integrals is strict. Hence $h(x,y)>h(x,-\frac12)$, which with the lower edge proves the
claim (for $x=\frac12$, $T_\square$ contains only the corner).
\end{proof}

\section{Random points: proofs of Theorems~\ref{thm:main} and~\ref{thm:rate}}\label{sec:rand-proof}

\paragraph{Overview.} We replace the sample by a Poisson process $\eta$ with intensity $\bar n f$, $\bar n=n\mp n^{2/3}$, and call $z$
\emph{uncovered} (event $E_z$) if no $(j+1)$-set of points of $\eta$ spans a flat within $\eps$ of $z$. Lemma~\ref{lem:fam} shows that
$\Pr(E_z)\approx e^{-\mu_z}$, with $\mu_z$ the expected number of such sets, and that $E_z$ and $E_{z'}$ are nearly independent when few
flats are near both points. The upper bound (Proposition~\ref{prop:upper}) is a union bound over a net, the lower bound
(Proposition~\ref{prop:lower}) a second-moment argument over well-separated test points near a minimizer of $h_f$, and Borel--Cantelli
along a sparse subsequence gives almost sure convergence. Theorem~\ref{thm:rate} repeats the argument with margins of order
$\log\log n/\log n$ (Propositions~\ref{prop:upper-rate} and~\ref{prop:lower-rate}). Table~\ref{tab:notation} lists the notation.

\begin{table}[ht]
\centering
\caption{Main notation.}\label{tab:notation}
\small
\begin{tabular}{lll}
\hline
Symbol & Meaning & Where\\\hline
$a$ & codimension $d-j$ & Section~\ref{sec:rand-geom}\\
$F$, $U_i$ & flat spanned by $j+1$ independent points $U_i$ & Section~\ref{sec:rand-results}\\
$h_f$, $m_f$, $M_f$, $c_f$ & profile, its minimum, minimizers, limit constant & Section~\ref{sec:rand-results}\\
$G(d,j)$, $\nu_j$ & Grassmannian, rotation-invariant law on it & Section~\ref{sec:rand-geom}\\
$g_L(p)$, $b$ & section integral, constant in \eqref{eq:BP} & Section~\ref{sec:rand-geom}\\
$\sd_z(u)$ & least distance from $z$ to the affine hull of $j$ entries of $u$ & Lemma~\ref{lem:share}\\
$c_0$, $\eps$, $\tau_n$ & $\eps=(c_0\log n/n^{j+1})^{1/a}$, the radius tested; $\tau_n=n^{-1/a}$ & Section~\ref{sec:rand-proof}\\
$\mu$, $\mu_z$, $\mu_{z,z'}$ & intensity of $(j+1)$-sets; its mass on $\mathcal N_z$, on $\mathcal N_z\cap\mathcal N_{z'}$ & Section~\ref{sec:rand-proof}\\
$\mathcal N_z$, $\mathcal T_z$ & tuples spanning a flat within $\eps$ of $z$; those with $\sd_z>\tau_n$ & Section~\ref{sec:rand-proof}\\
$E_z$, $E(\mathcal T)$ & $z$ uncovered; no $(j+1)$-set in $\mathcal T$ & set-up; Lemma~\ref{lem:HJ}\\
$\Delta(\mathcal T)$ & pair term in Janson's inequality & Lemma~\ref{lem:HJ}\\
$\hat c_n(A)$ & normalized covering radius $n^{j+1}(\rho_{A,j}^{(n)})^a/\log n$ & Lemma~\ref{lem:sparse}\\\hline
\end{tabular}
\end{table}

\paragraph{Constants.} In this section, constants $C,c>0$ may also depend on $\Omega$, $f$, the set $A$ or $\Lambda$ being covered and the parameters
fixed at the start of a proof (such as $\xi$ and $\zeta$). They may also depend on fixed positive lower and upper bounds for the
parameter $c_0$ introduced below, which itself may depend on $n$. They never depend on $n$, $\bar n$ or the points $z,z',x,y$.

\paragraph{Set-up and Poissonization.} Given $n\ge2$, $c_0>0$ and $\bar n\in[1,2n]$, let
$\eps=(c_0\log n/n^{j+1})^{1/a}$ and $\tau_n=n^{-1/a}=n^{-1/(d-j)}$, let $N \sim \mathrm{Poisson}(\bar n)$ be independent of the $X_i$ (on a product
extension of the probability space), and $\eta=\{X_1, \dots, X_N\}$, a Poisson process with intensity measure $\bar n f(x)\,dx$. Let
$\mu$ be the measure $\frac{\bar n^{j+1}}{(j+1)!}\prod_if(u_i)\,du$ on $(\R^d)^{j+1}$; by the multivariate Mecke formula~\cite[Theorem~4.4]{LP}, for permutation-invariant Borel $B$, $\mu(B)$ is the expected number of $(j+1)$-sets of points of $\eta$
whose orderings lie in $B$, and we use such sets and tuples interchangeably. Here $\eps$ is the radius tested: $\rho_{A,j}^{(n)}<\eps$ if
and only if $n^{j+1}(\rho_{A,j}^{(n)})^a/\log n<c_0$. For $z\in\R^d$ let
\[
  \mathcal N_z=\{u\in\mathcal I_j:\dist(z,F(u))<\eps\},\qquad\mathcal T_z=\{u\in\mathcal N_z:\sd_z(u)>\tau_n\},
\]
both Borel and permutation invariant, and let $E_z$ be the event that no $(j+1)$-tuple of distinct points of $\eta$ lies in
$\mathcal N_z$ ($z$ is uncovered). Let
\[
  \mu_z=\mu(\mathcal N_z)=\frac{\bar n^{j+1}}{(j+1)!}\Pr(\dist(z,F)<\eps),\qquad
  \mu_{z,z'}=\mu(\mathcal N_z\cap\mathcal N_{z'}),
\]
so that $\mu_{z,z'}=\frac{\bar n^{j+1}}{(j+1)!}\Pr(\dist(z,F)<\eps,\ \dist(z',F)<\eps)$.

\paragraph{De-Poissonization.} Adding points only adds flats, so
$\rho_{A,j}^{(n)}$ is nonincreasing in $n$; on $\{N\le n\}$ every flat spanned by $\eta$ is spanned by $X_1,\dots,X_n$, and on $\{N\ge n\}$ the
converse holds. For $n\ge4$ both $n\mp n^{2/3}$ lie in $[1,2n]$, and by Chebyshev's inequality $\Pr(N>n)\le n^{-1/3}$ if $\bar n=n-n^{2/3}$
and $\Pr(N<n)\le2n^{-1/3}$ if $\bar n=n+n^{2/3}$. The bounds in Propositions~\ref{prop:upper} and~\ref{prop:lower} have the form $Cn^{-c'}$ for all $n\ge j+1$,
so it suffices to prove them for large $n$ and then enlarge $C$.

\begin{remark}[Why the restriction]\label{rem:clumps}
Without the restriction, that is, with $\mathcal T=\mathcal N_z$ in Lemma~\ref{lem:HJ} below, two tuples sharing a sample point within $\eps$
of $z$ both lie in $\mathcal N_z$, so the pair term $\Delta(\mathcal N_z)$ is at least $\bar n^{2j+1}\Pr(|U_1-z|<\eps)$. If $f>0$ near
$z\in\inter\Omega$ and $\bar n\asymp n$, this is of order $n^{2j+1}\eps^d=(c_0\log n)^{d/a}n^{j(d-2j-1)/a}$, much larger than $\mu_z\le C\log n$
when $j<d/2$ (by a power of $\log n$ if $j=(d-1)/2$), and \eqref{eq:HJ} says nothing. The restriction removes these pairs, as such tuples have $\sd_z\le\eps<\tau_n$ for large $n$. This remark
is not used in the proofs.
\end{remark}

The next lemma, Harris's and Janson's inequalities for a Poisson process, is proved directly from the perturbation formula, the
Harris--FKG inequality and the Mecke formula. For a Borel permutation-invariant $\mathcal T\subseteq\mathcal I_j$ let $E(\mathcal T)$
be the event that no $(j+1)$-tuple of distinct points of $\eta$ lies in $\mathcal T$, and let
$\Delta(\mathcal T)=\sum_{i=1}^j\bar n^{2(j+1)-i}\Pr((S,V)\in\mathcal T,\ (S,V')\in\mathcal T)$, with $S,V,V'$ as in Lemma~\ref{lem:share}(b) for this $i$;
thus $\Delta(\mathcal T)$ bounds the expected number of ordered pairs of distinct $(j+1)$-sets of points of $\eta$ in $\mathcal T$ that share
at least one point.

\begin{lemma}[Harris and Janson inequalities]\label{lem:HJ}
For every Borel permutation-invariant $\mathcal T\subseteq\mathcal I_j$,
\begin{equation}\label{eq:HJ}
  \exp\bigl(-\mu(\mathcal T)\bigr)\le\Pr(E(\mathcal T))\le\exp\bigl(-\mu(\mathcal T)+\Delta(\mathcal T)\bigr).
\end{equation}
\end{lemma}

\begin{proof}
Write $k=j+1$ and $\Gamma(dx)=\bar n f(x)\,dx$, so that $\mu=\Gamma^k/k!$, and let $\eta_t$ be a Poisson process with intensity measure $t\Gamma$, $0\le t\le1$; $\eta_1$
has the law of $\eta$. Call a $k$-set of points of $\eta_t$ \emph{bad} if, in some (hence every) order, it lies in $\mathcal T$; let $G_t$ be the
event that $\eta_t$ has no bad set, and $p(t)=\Pr(G_t)\ge\Pr(\eta_t=\emptyset)>0$. For $x\in\R^d$ let $W_x$ be the number of $(k-1)$-sets of points of
$\eta_t$ that form a bad set together with $x$. As $\Gamma$ has a density, $x$ is almost surely not a point of $\eta_t$, and adding $x$ to $\eta_t$
then destroys $G_t$ exactly when $W_x\ge1$; so the perturbation formula~\cite[Theorem~19.1]{LP}, applied with initial intensity $0$ (so that
$p$ is differentiable on $[0,1]$ and $p(0)=1$), gives
\[
  p'(t)=-\int\Pr\bigl(G_t\cap\{W_x\ge1\}\bigr)\,\Gamma(dx).
\]
The event $G_t$ is decreasing and $\{W_x\ge1\}$ is increasing in $\eta_t$, so by the Harris--FKG inequality for Poisson processes~\cite[Theorem~20.4]{LP} (for product measures it goes back to~\cite{Harris}), $\Pr(G_t\cap\{W_x\ge1\})\le p(t)\E W_x$; and by the multivariate Mecke formula~\cite[Theorem~4.4]{LP},
$\int\E W_x\,\Gamma(dx)=t^{k-1}\Gamma^k(\mathcal T)/(k-1)!=kt^{k-1}\mu(\mathcal T)$. So $(\log p)'\ge-kt^{k-1}\mu(\mathcal T)$, and integration over $[0,1]$
gives the lower bound in \eqref{eq:HJ}.

For the upper bound we use $\ind\{q\ge1\}\ge q-q(q-1)/2$ for integers $q\ge0$. By the Mecke formula,
$\E[\ind_{G_t}W_x]=\frac{t^{k-1}}{(k-1)!}\int\ind_{\mathcal T}(x,y)\Pr(G_t^y)\,\Gamma^{k-1}(dy)$, where $G_t^y$ is the event that $\eta_t+\delta_{y_1}+\dots+\delta_{y_{k-1}}$
has no bad set. For $\Gamma^{k-1}$-almost every $y$ (distinct entries, almost surely not points of $\eta_t$), $G_t^y=G_t\setminus B_y$, where $B_y$, the event that $\eta_t+\sum_i\delta_{y_i}$ has a bad set containing some $y_i$, is
increasing; by the Harris--FKG inequality, $\Pr(G_t^y)\ge p(t)(1-\Pr(B_y))\ge p(t)(1-Q_y)$, where $Q_y$ is the expected number of such bad sets.
As $W_x(W_x-1)$ is increasing in $\eta_t$ (it is a nondecreasing function of the integer $W_x$), the Harris--FKG inequality also gives (all moments are finite, as $W_x\le|\eta_t|^{k-1}$)
$\E[\ind_{G_t}W_x(W_x-1)]\le p(t)\E[W_x(W_x-1)]$. Hence
\[
  -(\log p)'(t)\ge kt^{k-1}\mu(\mathcal T)-R_1(t)-\tfrac12R_2(t),
\]
with $R_1(t)=\frac{t^{k-1}}{(k-1)!}\iint\ind_{\mathcal T}(x,y)Q_y\,\Gamma^{k-1}(dy)\,\Gamma(dx)$ and $R_2(t)=\int\E[W_x(W_x-1)]\,\Gamma(dx)$. Computing $Q_y$ and
$\E[W_x(W_x-1)]$ by the Mecke formula, $R_1(t)$ and $R_2(t)$ are sums over $i\in\{1,\dots,j\}$, the number of entries shared by two $k$-tuples
in $\mathcal T$, of $t^{2k-1-i}\bar n^{2k-i}\Pr((S,V)\in\mathcal T,(S,V')\in\mathcal T)$ times the factors $1/(i!\,(k-1-i)!\,(k-i)!)$ (for $R_1$, where the
shared entries are $i$ of the $y$'s) and $1/((i-1)!\,((k-i)!)^2)$ (for $R_2$, where they are $x$ and the $i-1\in\{0,\dots,j-1\}$ common points of two sets),
both at most $1$. Hence $R_1(t)+\frac12R_2(t)\le\frac32\sum_{i=1}^jt^{2k-1-i}\bar n^{2k-i}\Pr((S,V)\in\mathcal T,(S,V')\in\mathcal T)$,
and as $\int_0^1t^{2k-1-i}\,dt\le\frac12$ and $2k-i=2(j+1)-i$, integration over $[0,1]$ gives $-\log p(1)\ge\mu(\mathcal T)-\frac34\Delta(\mathcal T)$, which implies the upper bound in \eqref{eq:HJ}.
\end{proof}

The next lemma is the probabilistic core of the proof: it compares the probability that one point, or two points, are uncovered with
the Poisson prediction.

\begin{lemma}[Uncovered points]\label{lem:fam}
There is $C$, depending on $c_0$ only through its fixed lower and upper bounds (paragraph \emph{Constants}), such that for all $n\ge2$, $\bar n\in[1,2n]$ and $z,z'\in\R^d$,
$\Pr(E_z)\ge e^{-\mu_z}$ and
\[
  \Pr(E_z\cap E_{z'})\le\exp\bigl(-\mu_z-\mu_{z'}+\mu_{z,z'}+Cn^{-1/(3a)}\bigr);
\]
in particular, with $z'=z$ (where $\mu_{z,z}=\mu_z$), $\Pr(E_z)\le e^{-\mu_z+Cn^{-1/(3a)}}$.
\end{lemma}

The exponent is the Poisson prediction: the number of $(j+1)$-sets in $\mathcal N_z\cup\mathcal N_{z'}$ has mean
$\mu_z+\mu_{z'}-\mu_{z,z'}$.

\begin{proof}
As $E_z=E(\mathcal N_z)$, Lemma~\ref{lem:HJ} gives $\Pr(E_z)\ge e^{-\mu_z}$. For the pair bound let $\mathcal T=\mathcal T_z\cup\mathcal T_{z'}$; then $E_z\cap E_{z'}\subseteq E(\mathcal T)$.
(i) $\mathcal N_y\setminus\mathcal T_y\subseteq\{\sd_y\le\tau_n\}$, so by Lemma~\ref{lem:share}(a),
$\mu_y-\mu(\mathcal T_y)\le C\bar n^{j+1}\eps^a\tau_n^{1/2}\le Cc_0\log n\cdot n^{-1/(2a)}\le Cn^{-1/(3a)}$ for all $y$ and $n\ge2$. (ii) The event $\{(S,V)\in\mathcal T,\ (S,V')\in\mathcal T\}$ lies in the union of the four events defining $J$ in
Lemma~\ref{lem:share}(b) for the four pairs $(y,y')\in\{z,z'\}^2$ in place of $(z,z')$ and $\tau=\tau_n$. As
$\bar n^{2(j+1)-i}\le(2n)^{2j+1}$ for $1\le\bar n\le2n$, $\Delta(\mathcal T)\le Cn^{2j+1}\eps^{2a}\tau_n^{\frac12-a}
=Cc_0^2(\log n)^2n^{-1/(2a)}\le Cn^{-1/(3a)}$. (The choice $\tau_n=n^{-1/a}$
balances (i) and (ii): both are $n^{-1/(2a)}$ up to powers of $\log n$.) Since
$\mu(\mathcal T)=\mu(\mathcal T_z)+\mu(\mathcal T_{z'})-\mu(\mathcal T_z\cap\mathcal T_{z'})\ge\mu_z+\mu_{z'}-\mu_{z,z'}-2Cn^{-1/(3a)}$ by (i), Lemma~\ref{lem:HJ}
and (ii) give the pair bound.
\end{proof}

The two lemmas below carry out the net argument for the upper bound and the second-moment argument for the lower bound once,
for a parameter $c_0=c_0(n)$ with fixed positive bounds and a margin $L_n\ge0$; Propositions~\ref{prop:upper}, \ref{prop:lower}, \ref{prop:upper-rate}
and~\ref{prop:lower-rate} then only compute $\mu_z$.

\begin{lemma}[Covering]\label{lem:cover}
Let $A\subset\R^d$ be nonempty and compact, use the set-up with $\bar n=n-n^{2/3}$, and let $L_n\ge0$; constants may depend on $A$ only through $|A^{(1)}|$, where $A^{(1)}=\{x:\dist(x,A)\le1\}$, and on $c_0$
only through its fixed bounds. There is $n_0$, depending only on $d$, $j$, $\Omega$, $f$ and the bounds for $c_0$
(not on $A$ or $L_n$), such that for every $n\ge n_0$ at which $c_0=c_0(n)$ lies within its bounds: if
$\mu_z\ge\frac{(j+1)d}a\log n+d\log\log n+L_n$ whenever $\dist(z,A)\le\eps/(2\log n)$, then
\[
  \Pr\Bigl(\frac{n^{j+1}(\rho_{A,j}^{(n)})^a}{\log n}\ge\Bigl(1+\frac1{2\log n}\Bigr)^ac_0\Bigr)\le Ce^{-L_n}+n^{-1/3}.
\]
\end{lemma}

\begin{proof}
Let $s=\eps/(\sqrt d\log n)$ and let $\mathcal Z_A$ be the set of points of $s\Z^d$ within $\sqrt d\,s/2=\eps/(2\log n)$ of $A$; as every point
of $\R^d$ is within $\sqrt d\,s/2$ of $s\Z^d$, every point of $A$ is within $\eps/(2\log n)$ of $\mathcal Z_A$. For large $n$ the disjoint cubes
$x+[0,s)^d$, $x\in\mathcal Z_A$, which have diameter $\eps/\log n$, lie in $A^{(1)}$, and as $\eps^{-d}\le(n^{j+1}/c_0)^{d/a}$ for $n\ge3$,
$|\mathcal Z_A|\le|A^{(1)}|s^{-d}\le Cn^{(j+1)d/a}(\log n)^d$. By Lemma~\ref{lem:fam} and the hypothesis, for $n$ so large that $e^{Cn^{-1/(3a)}}\le2$, $\Pr(E_z)\le e^{Cn^{-1/(3a)}}e^{-\mu_z}\le
2n^{-(j+1)d/a}(\log n)^{-d}e^{-L_n}$ for $z\in\mathcal Z_A$, so the union of these $E_z$ has probability at most $Ce^{-L_n}$. Off this event every
point of $A$ is at distance $<(1+1/(2\log n))\eps$ from a flat spanned by points of $\eta$; on $\{N\le n\}$ these flats are spanned by
$X_1,\dots,X_n$, so $n^{j+1}(\rho_{A,j}^{(n)})^a/\log n<(1+1/(2\log n))^ac_0$. Finally $\Pr(N>n)\le n^{-1/3}$.
\end{proof}

\begin{lemma}[An uncovered point]\label{lem:uncover}
Let $\Lambda\subset\R^d$ be compact, use the set-up with $\bar n=n+n^{2/3}$, let $L_n\ge0$, and let $\ball(z_1,r_1)\subseteq\Lambda$ and $s_n>0$, with
$z_1$, $r_1$ and $s_n$ possibly depending on $n$ (constants do not depend on them or on $L_n$), satisfy $r_1/s_n\to\infty$ and $\omega_n=n^{j+1}\eps^{2a}s_n^{-a}\to0$; constants depend on $c_0$ only through its fixed bounds. There is $n_0$, depending only on $d$, $j$, $\Omega$, $f$, the bounds for $c_0$ and
the sequences $(r_1/s_n)$ and $(\omega_n)$ (not on $L_n$ or $z_1$), such that for every $n\ge n_0$ at which $c_0=c_0(n)$ lies within its
bounds: if
$\mu_z\le\frac{(j+1)d}a\log n-L_n$ for $z\in\ball(z_1,r_1)$, then
\[
  \Pr\Bigl(\frac{n^{j+1}(\rho_{\Lambda,j}^{(n)})^a}{\log n}<c_0\Bigr)\le C\Bigl(\frac{s_n}{r_1}\Bigr)^dn^{(j+1)d/a}e^{-L_n}+C\omega_n+Cn^{-1/(3a)}+2n^{-1/3}.
\]
\end{lemma}

\begin{proof}
Test points are spaced $s_n$ apart, so that few flats are near two of them (Lemma~\ref{lem:ig}(b)), but $r_1/s_n\to\infty$, so that there
are many. Let $k_n=\lfloor r_1/(\sqrt d\,s_n)\rfloor$ and $\mathcal Z=z_1+s_n\{0,\dots,k_n-1\}^d\subseteq\ball(z_1,r_1)$; distinct points of $\mathcal Z$ are
$\ge s_n$ apart and $|\mathcal Z|=k_n^d\ge c(r_1/s_n)^d$ for large $n$. For $z\in\mathcal Z$, Lemma~\ref{lem:fam} gives $\Pr(E_z)\ge e^{-\mu_z}\ge
n^{-(j+1)d/a}e^{L_n}$. For $z\ne z'$ in $\mathcal Z$, Lemma~\ref{lem:ig}(b) and $\bar n\le2n$ give $\mu_{z,z'}\le C\omega_n$, so by
Lemma~\ref{lem:fam}, $\Pr(E_z)\ge e^{-\mu_z}$ and $e^x\le1+2x$ for $0\le x\le1$, for large $n$
\[
  \Pr(E_z\cap E_{z'})\le e^{C\omega_n+Cn^{-1/(3a)}}e^{-\mu_z-\mu_{z'}}\le\bigl(1+C\omega_n+Cn^{-1/(3a)}\bigr)\Pr(E_z)\Pr(E_{z'}).
\]
Let $Y=\sum_{z\in\mathcal Z}\ind_{E_z}$, so that $\E Y\ge c(r_1/s_n)^dn^{-(j+1)d/a}e^{L_n}$. By the pair bound,
\[
  \operatorname{Var}Y=\sum_z\bigl(\Pr(E_z)-\Pr(E_z)^2\bigr)+\sum_{z\ne z'}\bigl(\Pr(E_z\cap E_{z'})-\Pr(E_z)\Pr(E_{z'})\bigr)\le\E Y+C(\omega_n+n^{-1/(3a)})(\E Y)^2,
\]
so by Chebyshev's inequality $\Pr(Y=0)\le1/\E Y+C\omega_n+Cn^{-1/(3a)}$. On $\{N\ge n\}\cap\{Y>0\}$ some point of $\mathcal Z\subseteq\Lambda$ is at
distance $\ge\eps$ from every flat spanned by points of $\eta\supseteq\{X_1,\dots,X_n\}$, so $\rho_{\Lambda,j}^{(n)}\ge\eps$, that is,
$n^{j+1}(\rho_{\Lambda,j}^{(n)})^a/\log n\ge c_0$; and $\Pr(N<n)\le2n^{-1/3}$.
\end{proof}

\begin{proposition}[Upper bound]\label{prop:upper}
Let $A\subset\R^d$ be nonempty and compact. For every $\xi>0$ there are $C,c'>0$ with
$\Pr\bigl(n^{j+1}(\rho_{A,j}^{(n)})^a/\log n>c_f(A)+\xi\bigr)\le Cn^{-c'}$ for all $n\ge j+1$.
\end{proposition}

\begin{proof}
Let $m=m_f(A)$ and $c_+=c_f(A)+\xi/2$. Since $mc_+/(j+1)!=(j+1)d/a+m\xi/(2(j+1)!)$, we can fix $\zeta\in(0,\frac13)$ with
$(m-\zeta)c_+/(j+1)!\ge(j+1)d/a+3\zeta$. By Lemma~\ref{lem:ig}(c) and the uniform continuity of $h_f$ on $A^{(1)}$, there are $t_0,r_A\in(0,1]$
with $\Pr(\dist(z,F)<t)\ge(m-\zeta)t^a$ whenever $\dist(z,A)\le r_A$ and $t\le t_0$. Use the set-up with $c_0=c_+$ and $\bar n=n-n^{2/3}$. For large $n$,
$\eps\le t_0$ and $\eps/(2\log n)\le r_A$, and for $z$ within $\eps/(2\log n)$ of $A$
\[
  \begin{aligned}
  \mu_z&\ge(1-n^{-1/3})^{j+1}\frac{(m-\zeta)c_+}{(j+1)!}\log n\ge\Bigl(\frac{(j+1)d}a+2\zeta\Bigr)\log n\\
  &\ge\frac{(j+1)d}a\log n+d\log\log n+\zeta\log n .
  \end{aligned}
\]
For large $n$, $(1+1/(2\log n))^ac_+\le c_f(A)+\xi$, so the event in the proposition is contained in the event of
Lemma~\ref{lem:cover}, which with $L_n=\zeta\log n$ has probability at most $Cn^{-\zeta}+n^{-1/3}\le Cn^{-\zeta}$ (as $\zeta<\frac13$); enlarge $C$ for the remaining $n$.
\end{proof}

\begin{proposition}[Lower bound]\label{prop:lower}
Let $\Lambda\subset\R^d$ be nonempty, compact and the closure of its interior. For every $\xi\in(0,c_f(\Lambda))$ there are $C,c'>0$ with
$\Pr\bigl(n^{j+1}(\rho_{\Lambda,j}^{(n)})^a/\log n<c_f(\Lambda)-\xi\bigr)\le Cn^{-c'}$ for all $n\ge j+1$.
\end{proposition}

\begin{proof}
Let $m=m_f(\Lambda)$ and $c_-=c_f(\Lambda)-\xi$. Since $mc_-/(j+1)!=(j+1)d/a-m\xi/(j+1)!$, we can fix $\zeta>0$ with
$(m+\zeta)c_-/(j+1)!\le(j+1)d/a-4\zeta$. Let $z_0\in\Lambda$ with $h_f(z_0)=m$. By Lemma~\ref{lem:ig}(c) there are $r_0,t_0>0$ with
$\Pr(\dist(z,F)<t)\le(m+\zeta)t^a$ for $z\in\ball(z_0,r_0)$ and $t\le t_0$, and as $\Lambda$ is the closure of its interior there is a ball
$\ball(z_1,r_1)\subseteq\Lambda\cap\ball(z_0,r_0)$ with $r_1>0$. Use the set-up with $c_0=c_-$ and $\bar n=n+n^{2/3}$. For large $n$, $\eps\le t_0$ and, for
$z\in\ball(z_1,r_1)$, $\mu_z\le(1+n^{-1/3})^{j+1}(m+\zeta)c_-\log n/(j+1)!\le((j+1)d/a-3\zeta)\log n$. Apply Lemma~\ref{lem:uncover} with
$L_n=3\zeta\log n$ and $s_n=\eps n^{\zeta/d}$, which tends to $0$ as $4\zeta<(j+1)d/a$ by the choice of $\zeta$; then $\omega_n=c_-\log n\cdot n^{-a\zeta/d}$ and
$(s_n/r_1)^dn^{(j+1)d/a}e^{-L_n}=r_1^{-d}(c_-\log n)^{d/a}n^{-2\zeta}$, so the probability is at most $Cn^{-c'}$ for large $n$, with
$c'=\min(\frac{a\zeta}{2d},\frac1{3a})$; enlarge $C$ for the remaining $n$.
\end{proof}

For a nonempty compact $A$ and $n\ge j+1$ let $\hat c_n(A)=n^{j+1}(\rho_{A,j}^{(n)})^a/\log n$. The next lemma passes from the
probability bounds above to almost sure statements, using the nesting of the samples.

\begin{lemma}[Sparse subsequence]\label{lem:sparse}
Let $A$ be nonempty and compact and $\gamma>0$. If for every $\xi\in(0,\gamma)$ there are $C,c'>0$ with
$\Pr(\hat c_n(A)>\gamma+\xi)\le Cn^{-c'}$ for $n\ge j+1$, then almost surely $\limsup_n\hat c_n(A)\le\gamma$; likewise with
$\hat c_n(A)<\gamma-\xi$ and $\liminf_n\hat c_n(A)\ge\gamma$.
\end{lemma}

\begin{proof}
Let $n_k=\lfloor e^{\sqrt k}\rfloor$, so that $n_{k+1}/n_k=1+O(k^{-1/2})$ and $\sum_kn_k^{-c'}<\infty$ for every $c'>0$. As $\rho_{A,j}^{(n)}$ is
nonincreasing in $n$, for $n_k\le n<n_{k+1}$ with $n_k\ge j+1$ we have $\rho_{A,j}^{(n_{k+1})}\le\rho_{A,j}^{(n)}\le\rho_{A,j}^{(n_k)}$ and
$\log n_k\le\log n\le\log n_{k+1}$, so
\begin{equation}\label{eq:interp}
  (n_k/n_{k+1})^{j+1}\hat c_{n_{k+1}}(A)\le\hat c_n(A)\le(n_{k+1}/n_k)^{j+1}\hat c_{n_k}(A).
\end{equation}
Apply Borel--Cantelli along $(n_k)$ (over the $k$ with $n_k\ge j+1$), then \eqref{eq:interp} with $n_{k+1}/n_k\to1$, and let $\xi\to0$
along a sequence.
\end{proof}

\begin{proof}[Proof of Theorem~\ref{thm:main}]
We prove (a) and (b) for $\Lambda$ as in Remark~\ref{rem:Lambda}; $\Lambda=\Omega$ is a special case, as a convex body is the
closure of its interior.

(a) By Propositions~\ref{prop:upper} (with $A=\Lambda$) and~\ref{prop:lower} and Lemma~\ref{lem:sparse}, $\hat c_n(\Lambda)\to c_f(\Lambda)$ almost surely.

(b) Fix $s>0$ and let $A=\{x\in\Lambda:\dist(x,M_f(\Lambda))\ge s\}$; we may
assume $A\ne\emptyset$. As $A$ is compact and disjoint from $M_f(\Lambda)$, and $h_f$ is continuous and positive
(Lemma~\ref{lem:ig}(c)), $m_f(A)>m_f(\Lambda)>0$, so $c_f(A)<c_f(\Lambda)$.
By Proposition~\ref{prop:upper} for $A$ and Lemma~\ref{lem:sparse}, almost surely $\limsup_n\hat c_n(A)\le c_f(A)<c_f(\Lambda)=\lim_n\hat c_n(\Lambda)$, so
$\rho_{A,j}^{(n)}<\rho_{\Lambda,j}^{(n)}$ for all large $n$; then no deepest point $x$ of $\Lambda$ lies in $A$ (otherwise $\rho_{A,j}^{(n)}\ge\rho_{\Lambda,j}^{(n)}$), and the maximum in (b) is $<s$. Let $s\to0$
along a sequence.
\end{proof}

\paragraph{Shrinking margins.} Throughout the rest of this section $f$ is Lipschitz on $\Omega$, $m=m_f(\Omega)$, which is positive by Lemma~\ref{lem:ig}(c), $c_*=c_f(\Omega)$ and
$\hat c_n=\hat c_n(\Omega)$.
We use the set-up above with $c_0=c_0(n)\to c_*$, so that $c_*/2\le c_0\le2c_*$ for large $n$, and let $\ball(o,r)\subseteq\Omega$
be the ball of Lemma~\ref{lem:quant}. For large $n$, $\eps\le2/e$ and $\eps\log(2/\eps)\le n^{-1/a}$, as $\eps=n^{-(j+1)/a+o(1)}$. We use that
$\delta\mapsto\delta\log(2/\delta)$ is increasing on $(0,2/e]$.

\begin{proposition}[Upper bound with a shrinking margin]\label{prop:upper-rate}
Let $K'>0$ and $K_1=\frac{(j+1)!}m(d+K'+1)+1$. There is $C$ such that for all large $n$,
$\Pr\bigl(\hat c_n>c_*+K_1\log\log n/\log n\bigr)\le C(\log n)^{-K'}$.
\end{proposition}

\begin{proof}
Use the set-up with $c_0=c_*+\frac{(j+1)!}{m}(d+K'+1)\frac{\log\log n}{\log n}$, so that $\frac{m\,c_0}{(j+1)!}\log n=\frac{(j+1)d}a\log n+(d+K'+1)\log\log n$.
Let $\delta_n=\eps/(2\log n)$, and let $\dist(z,\Omega)\le\delta_n$, with $z^*\in\Omega$ a nearest point, so that $h_f(z^*)\ge m$. By
Lemma~\ref{lem:quant} with $\delta=|z-z^*|\le\delta_n$ (part (b) is not needed if $z=z^*$), for large $n$, as $\delta_n\le\eps$,
\[
  \eps^{-a}\Pr(\dist(z,F)<\eps)\ge h_f(z^*)-C\delta_n\log(2/\delta_n)-C\eps\log(2/\eps)\ge m-Cn^{-1/a},
\]
as $\delta_n\log(2/\delta_n)\le\eps\log(2/\eps)\le n^{-1/a}$. As $\mu_z=\frac{\bar n^{j+1}}{(j+1)!}\Pr(\dist(z,F)<\eps)$ and $\eps^a=c_0\log n/n^{j+1}$, for
large $n$
\[
  \mu_z\ge(1-n^{-1/3})^{j+1}\bigl(1-Cn^{-1/a}\bigr)\frac{m\,c_0}{(j+1)!}\log n\ge\frac{(j+1)d}a\log n+(d+K')\log\log n .
\]
By Lemma~\ref{lem:cover} with $A=\Omega$ and $L_n=K'\log\log n$ (for $n$ at least its $n_0$ and so large that $c_*/2\le c_0\le2c_*$),
with probability at least $1-C(\log n)^{-K'}-n^{-1/3}\ge1-C(\log n)^{-K'}$, using $(1+x)^a\le e^{ax}\le1+2ax$ for
$0\le ax\le1$ and $c_0\le2c_*$,
\[
  \hat c_n<\Bigl(1+\frac1{2\log n}\Bigr)^ac_0\le c_0+\frac{2ac_*}{\log n}\le c_*+K_1\frac{\log\log n}{\log n}
\]
for large $n$ (once $\log\log n\ge2ac_*$).
\end{proof}

\begin{proposition}[Lower bound with a shrinking margin]\label{prop:lower-rate}
Let $K'>0$, $\theta_0=(K'+1)/a$ and $K_2=\frac{(j+1)!}m\bigl(K'+1+2d+\theta_0d+\frac da\bigr)$. There is $C$ such that for all large $n$,
$\Pr\bigl(\hat c_n<c_*-K_2\log\log n/\log n\bigr)\le C(\log n)^{-K'}$.
\end{proposition}

\begin{proof}
Let $r_n=(\log n)^{-2}$, and use the set-up with $c_0=c_*-K_2\log\log n/\log n$, so that
$\frac{m\,c_0}{(j+1)!}\log n=\frac{(j+1)d}a\log n-\frac{mK_2}{(j+1)!}\log\log n$. Let $z_0\in M_f(\Omega)$. For large $n$, $r_n\le\min(2/e,\diam\Omega)$, and the
ball $\ball(z_1,r_1)$ with $z_1=z_0+\frac{r_n}{2\diam\Omega}(o-z_0)$ and $r_1=\frac{r_n\,r}{2\diam\Omega}$ is the image of $\ball(o,r)$ under the homothety
with centre $z_0$ and ratio $\frac{r_n}{2\diam\Omega}$, so it lies in $\Omega$ by convexity, and in $\ball(z_0,r_n)$. For $z\in\ball(z_0,r_n)$,
Lemma~\ref{lem:quant} with $t=\eps$ and $\delta=|z-z_0|$ gives, for large $n$ (if $z=z_0$, (b) is not needed),
\[
  \eps^{-a}\Pr(\dist(z,F)<\eps)\le m+Cr_n\log(2/r_n)+C\eps\log(2/\eps)\le m+(\log n)^{-1},
\]
so, as $\bar n\le n(1+n^{-1/3})$ and $c_0\le c_*$,
\[
  \mu_z\le(1+n^{-1/3})^{j+1}\bigl(m+(\log n)^{-1}\bigr)\frac{c_0}{(j+1)!}\log n\le\frac{(j+1)d}a\log n-\frac{mK_2}{(j+1)!}\log\log n+C_4,
\]
for a constant $C_4$ depending only on the quantities in \emph{Constants}. Apply Lemma~\ref{lem:uncover} with $\Lambda=\Omega$ (for $n$ at least its $n_0$ and so large that
$c_*/2\le c_0\le2c_*$), $L_n=\frac{mK_2}{(j+1)!}\log\log n-C_4$ ($\ge0$ for large $n$) and $s_n=\eps(\log n)^{\theta_0}$. Then $r_1/s_n=n^{(j+1)/a-o(1)}\to\infty$,
$\omega_n=c_0\log n\,(\log n)^{-a\theta_0}=c_0(\log n)^{-K'}$ and, as $\eps^d\le C(\log n)^{d/a}n^{-(j+1)d/a}$,
\[
  \Bigl(\frac{s_n}{r_1}\Bigr)^dn^{(j+1)d/a}e^{-L_n}\le C(\log n)^{\frac da+\theta_0d+2d-\frac{mK_2}{(j+1)!}}=C(\log n)^{-K'-1}.
\]
So the probability is at most $C(\log n)^{-K'}$ for large $n$.
\end{proof}

\begin{proof}[Proof of Theorem~\ref{thm:rate}]
Let $\varphi(x)=\log\log x/\log x$, which is decreasing for $x\ge e^e$, and $K_3=\max(K_1,K_2)$. Apply Propositions~\ref{prop:upper-rate}
and~\ref{prop:lower-rate} with $K'=3$ (any $K'>2$ would do) along $n_k=\lfloor e^{\sqrt k}\rfloor$, as in the proof of
Lemma~\ref{lem:sparse}. As $\log n_k\ge\sqrt k-1$, $\sum_k(\log n_k)^{-3}<\infty$, so by Borel--Cantelli (over the $k$ for which the
propositions apply), almost surely $|\hat c_{n_k}-c_*|\le K_3\varphi(n_k)$ for all large $k$. For $n_k\le n<n_{k+1}$ we have
$\sqrt k-1\le\log n_k\le\log n<\sqrt{k+1}$, so, as $n_{k+1}/n_k=1+O(k^{-1/2})$, $(n_{k+1}/n_k)^{\pm(j+1)}=1+O(1/\log n)$, and $\varphi(n_{k+1})\le\varphi(n)\le\varphi(n_k)\le
(\log n/\log n_k)\varphi(n)$, with $\log n/\log n_k\to1$. By \eqref{eq:interp},
\[
  (1-C/\log n)\bigl(c_*-K_3\varphi(n)\bigr)\le\hat c_n\le(1+C/\log n)\bigl(c_*+K_3(1+o(1))\varphi(n)\bigr),
\]
where for large $n$ both factors on the left are positive, as $c_*>0$. As $1/\log n=o(\varphi(n))$, almost surely
$|\hat c_n-c_*|\le(K_3+1)\varphi(n)$ for all large $n$; so Theorem~\ref{thm:rate} holds with $K_0=K_3+1$. Here, with $K'=3$, $K_1=\frac{(j+1)!}m(d+4)+1$ and
$K_2=\frac{(j+1)!}m(4+2d+\frac{5d}a)$.
\end{proof}

(The factor $\log(2/\delta)$ in Lemma~\ref{lem:quant} is why $r_n$ in Proposition~\ref{prop:lower-rate} is taken smaller than
$(\log n)^{-1}$, namely $(\log n)^{-2}$.)

\section{Open problems}\label{sec:open}

\paragraph{The conjectures.}
\begin{enumerate}
\item\label{op:dim} Prove Conjecture~\ref{conj:asymp}, $\liminf_n\binom nd\lambda_d(n)\ge\frac\pi2$, even for $d=2$.
Even $\liminf_n\binom n2\lambda_2(n)>\bangc_2$ (Corollary~\ref{cor:bang-large-n}) would be progress.
\item\label{op:simplex} Conjecture~\ref{conj:simplex} for $d\ge4$, and a proof by hand for $d=3$. The planar proof
uses the cyclic order of the chord endpoints on the circle, which has no analogue for $d\ge3$, and for $d=4$ the
computer search of Appendix~\ref{app:tetra} is probably out of reach. A converse of
Proposition~\ref{prop:window} would settle each $d$: is there $\eta>0$ such that every simplex $P\subset\ball^d$ with
$\rho(P)\le{\sin(\pi/(2(d+1)))}+\eta$ satisfies its hypotheses?
\item\label{op:small} Small $n>d+1$. Is the square of Remark~\ref{rem:square} optimal, that is, is
$\lambda_2(4)=1/\sqrt{10+4\sqrt2}$? More generally, for which $d$ and $n>d+1$ is $\lambda_d(n)<\sin(\pi/(2\binom nd))$?
\item\label{op:limit} Does $\lim_n\binom nd\lambda_d(n)$ exist?
\end{enumerate}
\paragraph{Structure of near-optimal configurations.}
\begin{enumerate}[resume]
\item\label{op:stability} Stability. Let $P_n\subset\ball^d$ be $n$-point sets with
$\binom nd(\rho(P_n)-\lambda_d(n))\to0$.
(i) For every $\delta>0$, do all but $o(n^d)$ spanned hyperplanes pass within $\delta$ of the centre and, for some
$c_0\in(0,1)$, all but $o(n^{d/2})$ within $1-c_0$? If so, Corollary~\ref{cor:barrier} gives the lower bound of
Conjecture~\ref{conj:asymp}; by Corollary~\ref{cor:barrier-contra}, sets beating it need many spanned hyperplanes far
from the centre.
(ii) If so, do the normals of all but $o(n^d)$ spanned hyperplanes approach a great circle, with equidistributed
directions, as in our constructions? For $d=2$, equidistribution modulo $\pi$ of the directions of the spanned lines, counted with
multiplicity, would already give the bound $\frac\pi2$, by Lemma~\ref{lem:bang}.
(iii) Must all but $o(n)$ points of $P_n$ approach a $(d-2)$-flat through the centre, as in our constructions?
\end{enumerate}
\paragraph{Additive combinatorics.}
\begin{enumerate}[resume]
\item\label{op:sigma} Determine $\sigma_d$. Is it bounded away from $0$ as $d\to\infty$, which with Bang's bound
would give $\limsup_n\binom nd\lambda_d(n)=\Theta(1)$? We know $\sigma_2\ge7/9$ and $\sigma_d\ge(1+o(1))/(2d\log d)$, but as an
upper bound only $\sigma_d\le1$, from $p_d(n)\le\binom nd$; even
though $p_2(n)<\binom n2$ for $n\ge5$, by~\cite[Theorem~5]{GS} and, for all abelian groups,~\cite[Theorem~2.1]{Haanpaa},
we know of no asymptotic upper bound below $1$ for $\sigma_2$.
\end{enumerate}
\paragraph{Flats.}
\begin{enumerate}[resume]
\item\label{op:flats} For $1\le j\le d-2$, does $\lim_nn^{(j+1)/(d-j)}\lambda^{(j)}_{\ball^d}(n)$ exist, and what is
it? The bounds of~\eqref{eq:flats-bounds} are far apart, $\sqrt2$ and $6\sqrt2$ for $d=3$, $j=1$. Relatedly, does
the inequality $k\rho^{d-j}\ge\beta_{d,j}$ of Remark~\ref{rem:flats-lower} hold with $\beta_{d,j}$ replaced by $1$ for
$3\le j\le d-2$? There $\beta_{d,j}<1$, by strict log-convexity of $\Gamma$, and this is the case of equal round tubes in a conjecture of Akopyan, Karasev and
Petrov~\cite[Conjecture~8.4]{AKP}, which restates a problem of Bezdek~\cite{Bezdek}.
\end{enumerate}
\paragraph{Random points.} The next questions concern Sections~\ref{sec:rand-results}--\ref{sec:rand-proof}.
\begin{enumerate}[resume]
\item\label{op:minimizers} For uniform points, is $M_\Omega\subseteq\partial\Omega$ for every convex body $\Omega$ and every
$j$? This holds for balls (Corollary~\ref{cor:ball}) and for lines in the square (Corollary~\ref{cor:square}).
\item\label{op:indep} Let $F_1,F_2,\dots$ be independent copies of the spanned flat $F$ of Section~\ref{sec:rand-results}
and $\rho_n^{\mathrm{ind}}=\max_{x\in\Omega}\min_{i\le\binom n{j+1}}\dist(x,F_i)$. One expects
$n^{j+1}(\rho_n^{\mathrm{ind}})^{d-j}/\log n\to c_f(\Omega)$ in probability, by the arguments of Section~\ref{sec:rand-proof}
without the restriction. Are there constants $\theta_n$, presumably of order $\log\log n$ and depending on the geometry of
$M_f(\Omega)$, such that $\frac{m_f(\Omega)}{(j+1)!}n^{j+1}(\rho_n^{\mathrm{ind}})^{d-j}-\frac{(j+1)d}{d-j}\log n-\theta_n$
converges in distribution, and to what limit? Janson's theorem~\cite{Janson86} concerns small sets, whereas the
neighbourhoods of the flats cross the whole body.
\item\label{op:clumps} Does the spanned-flat model have the same second-order term and limit law as the independent
model of Open problem~\ref{op:indep}? In particular, do the clumps (Section~\ref{sec:rand-results}) change them when
$j<d/2$?
\item\label{op:rate} Is the order $\log\log n/\log n$ of the error in Theorem~\ref{thm:rate} sharp?
\end{enumerate}

\section{Computations}\label{sec:comp}

\begin{sloppypar}
Two results depend on a computer; all other proofs, including their numerical steps, are by hand. All links
point to commit \texttt{63f2fc1} of the repository
\href{https://github.com/michael-werman/planks/tree/63f2fc15b878109ff65953890578860f6b1b9ed7}{\nolinkurl{github.com/michael-werman/planks}}.
Programs and logs are in its folder
\href{https://github.com/michael-werman/planks/tree/63f2fc15b878109ff65953890578860f6b1b9ed7/certificates}{\nolinkurl{certificates/}},
and every script, path, parameter and runtime is listed in its file
\href{https://github.com/michael-werman/planks/blob/63f2fc15b878109ff65953890578860f6b1b9ed7/paper1/COMPUTATIONS.md}{\nolinkurl{paper1/COMPUTATIONS.md}}.
\begin{itemize}[nosep,leftmargin=*]
\item \emph{Computer-dependent results.} Theorem~\ref{thm:tetra} (Appendix~\ref{app:tetra}), and the bound
$\lambda_2(5)\le0.1705$ below, which is used nowhere else.
\item \emph{Confirmation only.} Exact rational arithmetic confirms the case comparisons in the proof of
Proposition~\ref{prop:alld}, and the numerical facts of Corollary~\ref{cor:bang-large-n} (\nolinkurl{check_one_case.py} in
\href{https://github.com/michael-werman/planks/tree/63f2fc15b878109ff65953890578860f6b1b9ed7/certificates/second_moment}{\nolinkurl{certificates/second_moment/}})
and of Lemma~\ref{lem:B-seed}. For Proposition~\ref{prop:three}, an exact enumeration of the vertices of the four pieces
I--IV of the proof of Lemma~\ref{lem:sixarc}, taken without the condition $t_i<\frac13$, checks that
$F^1_k,F^2_k,F^3_k\ge\frac14$ at each vertex for the arc $k$ chosen there; by log-concavity, as in the proof of
Lemma~\ref{c4:lem:sine}, each piece then lies in $\mathcal G_k$. Two independent rigorous branch-and-bound checks, the
first in exact rational arithmetic and the second also with interval arithmetic, confirm Proposition~\ref{prop:three} away from its equality cases.
\item \emph{Not used in any proof.} The exact values in Table~\ref{tab:ball}, which follow from
Corollary~\ref{cor:ball}, were evaluated by the scripts in the folder
\href{https://github.com/michael-werman/planks/tree/63f2fc15b878109ff65953890578860f6b1b9ed7/experiments/ball_constants}{\nolinkurl{experiments/ball_constants/}}
of the repository, with their output.
\item \emph{Evidence only (floating point).} All the rest, such as the search for simplices below.
\end{itemize}
\end{sloppypar}

\paragraph{The bound $\lambda_2(5)\le0.1705$.} For $n=5$ the Construction Theorem gives $\lambda_2(5)\le\sin(\pi/18)\approx0.1736$, since $p_2(5)=9$: the sums of two
distinct elements of $\{0,1,2,4,7\}$ cover $\Z_9$, and $p_2(5)\le9$ by~\cite[Theorem~5]{GS}. A tiny cluster of five
points not on a circle does better: the set
\[
  10^{-12}\{(0,0),(10^6,0),(686808,111689),(134167,-477248),(619207,-873598)\}
\]
has covering radius at most $0.1705$, so $\lambda_2(5)\le0.1705$. The script
\href{https://github.com/michael-werman/planks/blob/63f2fc15b878109ff65953890578860f6b1b9ed7/certificates/lambda2_five/cert_lambda2_five.py}{\nolinkurl{certificates/lambda2_five/cert_lambda2_five.py}}
checks this in exact integer arithmetic. It covers the square $[-1,1]^2$ by dyadic boxes, discards those that
miss~$\ball^2$, and accepts a box when its four corners lie in the closed $0.1705$-neighbourhood of one of the ten
lines, which is convex; boxes of side $2^{-14}$ suffice, and the run takes less than a second. This does not settle whether angles with unequally spaced $d$-sums can beat $\pi/p_d(n)$,
since the five points are not of the form of Lemma~\ref{lem:B-moment}.

\paragraph{Simplices (floating point; evidence only).} For Conjecture~\ref{conj:simplex} with $d=4$, and as a check for
$d=3$ (Theorem~\ref{thm:tetra}), we minimized $\rho$ over simplices by differential evolution followed by
Nelder--Mead ($64$ runs for $d=3$, $40$ for $d=4$). The best values found, $0.38307$ for $d=3$ and $0.31170$ for
$d=4$, are above $\sin(\pi/8)=0.38268\ldots$ and $\sin(\pi/10)=0.30902\ldots$. The best simplices have all vertices close to a line ($d=3$) or a $2$-plane
($d=4$) through the centre, as in Corollary~\ref{cor:simplex}.

\appendix
\section{Blow-up of seeds: proof of Proposition~\ref{prop:B-blowup}(b)}\label{app:blowup}

\emph{Idea of the proof.} We blow up a seed $\{l_1,\dots,l_{n_0}\}\subset\Z_{N_0}$ into a subset of
$\Z_{N_0}\times\Z_M\cong\Z_{N_0M}$, where $M=M_1\cdots M_d$ is a product of pairwise coprime moduli $M_k\approx\nu$, by
replacing each $l_j$ with $\{l_j\}\times X_j$. Here $X_j\subset\Z_M$ is an arithmetic progression of length about $\nu$
whose generator is $\equiv j^{k-1}\pmod{M_k}$ for each $k$. For the $d$ seed indices representing a residue, these
generators form a Vandermonde system that is invertible mod $M$, and then the $d$ progressions add up to all of $\Z_M$
(Lemma~\ref{lem:box-cosets}). So about $n_0\nu$ elements cover a group of order about
$N_0\nu^d$, which gives $p_d(n)/n^d\gtrsim N_0/n_0^d$.

\begin{lemma}\label{lem:box-cosets}
Let $M\ge1$, let $\chi:\Z^d\to\Z_M$ be a surjective homomorphism, and let $\Theta$ be an integral $d\times d$ matrix with
$\det\Theta\ne0$ and $\Theta\Z^d\subseteq\ker\chi$. Let $T_k$ be the $\ell^1$-norm of row $k$ of $\Theta$, let $T$ be an
integer with $T\ge1+\max_kT_k$, and let $B_T=\{0,\dots,T-1\}^d$. Then $\chi(B_T)=\Z_M$.
\end{lemma}

\begin{proof}
Let $T^-_k$ be the sum of the negative entries of row $k$ of $\Theta$. Since $\det\Theta\ne0$, a coset $z_0+\Theta\Z^d$
($z_0\in\Z^d$) contains $z=z_0-\Theta\lfloor\Theta^{-1}z_0\rfloor=\Theta v$ with
$v=\Theta^{-1}z_0-\lfloor\Theta^{-1}z_0\rfloor\in[0,1)^d$. Each $z_k=\sum_s\Theta_{ks}v_s$ is an integer, since
$z\in z_0+\Theta\Z^d\subseteq\Z^d$, and lies in $[T^-_k,T^-_k+T_k]$. Let $b=(T^-_1,\dots,T^-_d)$. Since $T-1\ge T_k$ for
every $k$, the box $b+B_T$ meets every coset of $\Theta\Z^d$, hence of $\ker\chi$. So $\chi(b+B_T)=\chi(\Z^d)=\Z_M$
and, translating, $\chi(B_T)=\Z_M$.
\end{proof}

\begin{proof}[Proof of Proposition~\ref{prop:B-blowup}(b)]
\emph{Set-up.} Let $\{l_1,\dots,l_{n_0}\}\subset\Z_{N_0}$ be the seed $(n_0,N_0)$, with distinct $l_j$. For each
$r\in\Z_{N_0}$ fix a $d$-subset $J_r\subset\{1,\dots,n_0\}$ with $\sum_{j\in J_r}l_j=r$, and let
$\mathcal J=\{J_r\}$. Put $u_j=(1,j,\dots,j^{d-1})$ ($1\le j\le n_0$), and for $J=\{j_1<\dots<j_d\}$ let $V_J$ be the
$d\times d$ matrix with columns $u_{j_1},\dots,u_{j_d}$, that is, $(V_J)_{ks}=j_s^{k-1}$. Let $D_J=\abs{\det V_J}$, a
positive integer (a Vandermonde determinant in distinct integers), and $W_0=\lcm(N_0,(d-1)!,D_J:J\in\mathcal J)$. The
seed, the sets $J_r$, $W_0$ and $C_0$ below are fixed; only $\nu$ varies.

\emph{Moduli.} For $\nu\ge1$ with $\nu\equiv1\pmod{W_0}$ put $M_k=\nu+(k-1)W_0$ ($1\le k\le d$) and $M=M_1\cdots M_d$.
Each $M_k$ is $\equiv1\pmod{W_0}$, so it is coprime to $W_0$ and hence to $N_0$ and to every $D_J$. A prime dividing
$M_k$ and $M_{k'}$, $k<k'$, divides $(k'-k)W_0$ but not $W_0$, so it divides $k'-k\le d-1$ and hence $(d-1)!$, which
divides $W_0$: a contradiction. So the $M_k$ are pairwise coprime, and $\gcd(M,N_0)=1$.

\emph{The homomorphisms $\chi_J$.} By the Chinese remainder theorem, $\Z_M\cong\prod_k\Z_{M_k}$. Let $g_j\in\Z_M$
satisfy $g_j\equiv(u_j)_k\pmod{M_k}$ for every $k$, and for $J\in\mathcal J$ let $\chi_J:\Z^d\to\Z_M$,
$\chi_J(z)=\sum_sz_sg_{j_s}$, whose $k$th component is $(V_Jz)_k\bmod M_k$. Since $\gcd(\det V_J,M)=1$, $V_J$ is
invertible mod $M$. So for an integer $w$ some $z\in\Z^d$ has $V_Jz\equiv(w,\dots,w)\pmod M$; then
$\chi_J(z)\equiv w\pmod{M_k}$ for every $k$, so $\chi_J(z)=w$, and $\chi_J$ is onto.

\emph{A sublattice of the kernel.} With $\Upsilon=\operatorname{diag}(0,\dots,d-1)$ and
$\mathcal D=\operatorname{diag}(M_1,\dots,M_d)$ we have
$\mathcal D=\nu I+W_0\Upsilon$. So $\Theta_J=V_J^{-1}\mathcal DV_J=\nu I+W_0V_J^{-1}\Upsilon V_J$
is integral, since $V_J^{-1}=\adj(V_J)/\det V_J$ and $D_J\mid W_0$. Coordinate $k$ of
$V_J\Theta_Jz=\mathcal DV_Jz$ is $\equiv0\pmod{M_k}$, so $\Theta_J\Z^d\subseteq\ker\chi_J$.

\emph{A box meets every coset.} Let $T_{J,k}$ be the $\ell^1$-norm of row $k$ of $\Theta_J$, $T=1+\max_{J,k}T_{J,k}$
and $B_T=\{0,\dots,T-1\}^d$. For $J\in\mathcal J$, $\chi_J$ is onto, $\Theta_J\Z^d\subseteq\ker\chi_J$ and $\det\Theta_J=M\ne0$, so
Lemma~\ref{lem:box-cosets} gives $\chi_J(B_T)=\Z_M$. That is, with $X_j=\{i\,g_j:0\le i<T\}\subset\Z_M$,
$X_{j_1}+\dots+X_{j_d}=\Z_M$ for every $J\in\mathcal J$. Also $T\le\nu+C_0$ with
$C_0=1+W_0\max_{J,k}\sum_s\abs{(V_J^{-1}\Upsilon V_J)_{ks}}$ independent of $\nu$.

\emph{Lift.} Since $\gcd(N_0,M)=1$, $\Z_{N_0}\times\Z_M\cong\Z_{N_0M}$. Let $S=\{(l_j,x):1\le j\le n_0,\ x\in X_j\}$, so
$\abs S\le n_0T$. Given $(r,w)$, write $w=x_1+\dots+x_d$ with $x_s\in X_{j_s}$, where $J_r=\{j_1<\dots<j_d\}$; then
$(r,w)=\sum_s(l_{j_s},x_s)$, and the summands are distinct because their first coordinates are. Adding elements of
$\Z_{N_0M}$ to $S$ keeps every element a sum of $d$ distinct elements. So $p_d(n)\ge N_0M\ge N_0\nu^d$ whenever
$n\ge d+1$ and $n_0(\nu+C_0)\le n\le N_0M$. For $n\ge\max\{d+1,n_0(1+C_0)\}$ take the largest $\nu\equiv1\pmod{W_0}$
with $n_0(\nu+C_0)\le n$; then $\nu\ge1$ and $\nu\ge n/n_0-C_0-W_0$. If $n\le N_0M$, then $p_d(n)\ge N_0M\ge N_0\nu^d$,
since $n\ge d+1$ and $n_0(\nu+C_0)\le n\le N_0M$; otherwise $p_d(n)\ge n>N_0M\ge N_0\nu^d$ by Proposition~\ref{prop:B-blowup}(a). Hence
\[
  \frac{p_d(n)}{n^d}\ \ge\ N_0\Bigl(\frac1{n_0}-\frac{C_0+W_0}n\Bigr)^d\qquad(n\ge n_0(C_0+W_0)).
\]
Here $n\ge n_0(C_0+W_0)$ implies $n\ge\max\{d+1,n_0(1+C_0)\}$, since $C_0,W_0\ge1$ and $n_0\ge d\ge1$. Letting
$n\to\infty$ gives $\liminf p_d(n)/n^d\ge N_0/n_0^d$.
\end{proof}

\section{Random seeds: proof of Lemma~\ref{lem:B-random}}\label{app:random}

We use Suen's inequality~\cite{Suen} in Janson's
form~\cite[Theorem~2]{Janson98}: if events $A_i$ have a dependency graph $\Gamma$, then
$\Pr(\text{no }A_i)\le\exp(-\mu+\bar\Delta e^{2\bar\delta})$. Here $\Gamma$ is a dependency graph if, for disjoint
index sets $I,I'$ with no edge of $\Gamma$ between them, the families $(A_i)_{i\in I}$ and $(A_{i'})_{i'\in I'}$ are
independent. In the bound, $\mu=\sum_i\Pr(A_i)$, $\bar\Delta$ is the sum of
$\Pr(A_i\cap A_{i'})$ over the edges $\{i,i'\}$ of $\Gamma$ (unordered pairs, as in~\cite{Janson98}), and
$\bar\delta=\max_i\sum_{i'\sim i}\Pr(A_{i'})$.

\begin{proof}[Proof of Lemma~\ref{lem:B-random}]
Let $x_1,\dots,x_{n_0}$ be independent and uniform in $\Z_N$, fix $b\in\Z_N$, and for each $d$-subset
$J\subseteq\{1,\dots,n_0\}$ let $A_J$ be the event $\sum_{i\in J}x_i=b$. Then $\Pr(A_J)=1/N$, so Janson's $\mu$ is the
$\mu=\binom{n_0}d/N$ of the lemma. For $J\ne J'$, conditioning on $(x_j)_{j\ne i}$ for some $i\in J\setminus J'$
gives $\Pr(A_J\cap A_{J'})=1/N^2$. Join $J\ne J'$ by an edge if $J\cap J'\ne\emptyset$. If two disjoint families of
$d$-subsets have no edge between them, the unions of their members are disjoint, so the two families of events are
independent: this is a dependency graph.

Since $N\ge1$, (H1) gives $\mu\ge(1+2\delta)\log(2N)\ge\log2$. So, by (H2) and $\delta\le\frac14$,
$n_0-d+1\ge\mu d^2/\delta\ge4\log2\cdot d^2\ge d+1$, that is, $n_0\ge2d$. Hence $d/(n_0-d+1)\le1$, as Bernoulli's
inequality below requires. Each $J$ meets $\binom{n_0}d-\binom{n_0-d}d-1\le\binom{n_0}d d^2/(n_0-d+1)$ other
$d$-subsets, since
$\binom{n_0-d}d/\binom{n_0}d=\prod_{i<d}\frac{n_0-d-i}{n_0-i}\ge\bigl(1-\frac d{n_0-d+1}\bigr)^d\ge1-\frac{d^2}{n_0-d+1}$.
Hence, by (H2), $\bar\delta\le\mu d^2/(n_0-d+1)\le\delta$ and
$\bar\Delta\le\frac12\binom{n_0}d\cdot\binom{n_0}d\frac{d^2}{n_0-d+1}\cdot\frac1{N^2}\le\frac{\delta\mu}2$. Since
$e^{2\delta}\le e^{1/2}<1.65$, we have
$(1+2\delta)(1-\frac\delta2e^{2\delta})\ge(1+2\delta)(1-0.825\delta)=1+1.175\delta-1.65\delta^2\ge1$; in particular,
$1-\frac\delta2e^{2\delta}>0$. So Suen's inequality and (H1) give
\[
  \Pr(\text{no }A_J)\le\exp\bigl(-\mu+\bar\Delta e^{2\bar\delta}\bigr)\le\exp\bigl(-\mu(1-\tfrac\delta2e^{2\delta})\bigr)
  \le\exp(-\log(2N))=\frac1{2N}.
\]
By the union bound over $b$, some residue is not a sum of $x_i$ over $d$ distinct indices with probability at most
$\frac12$, while, by (H3), $\Pr(x_i=x_j\text{ for some }i<j)\le\binom{n_0}2/N<\frac12$. So some outcome has distinct
$x_i$ whose sums of $d$ distinct elements cover $\Z_N$.
\end{proof}

\section{The tetrahedron: proof of Theorem~\ref{thm:tetra}}\label{app:tetra}

Let $K=4$, so that $s_K=s_4=\sin(\pi/8)$. Planes are written $H=\{y:\ip yu=m\}$ with $|u|=1$, so that
$\dist(x,H)=|\ip xu-m|$.

\emph{Outline.} As in Section~\ref{sec:tetra}, a tetrahedron gives a point $p$ of a box $D\subset\R^9$ satisfying
(F), (N) and (O1)--(O3) below. We bisect $D$ until every box $Q$ passes one of five tests, checked in exact arithmetic:
\begin{center}\small
\begin{tabular}{@{}lll@{}}
\toprule
Test & name & conclusion, at every point of $Q$\\
\midrule
DOM & domain & (N) fails\\
ORD & order & (O1), (O2) or (O3) fails\\
INF & infeasible & (F) fails\\
WIT & witness point & $\rho\ge s_4$\\
WIN & window (Lemma~\ref{lem:caps}) & $\rho\ge s_4$\\
\bottomrule
\end{tabular}
\end{center}

\emph{Degenerate sets.} If $P$ is collinear, it spans no plane, so $\rho(P)=\infty$. If $P$ is affinely dependent but
not collinear, it lies in a plane $H_0=\{\ip yu=m\}$, and every affinely independent triple of $P$ spans $H_0$; so
$\rho(P)=\max_{|x|\le1}|\ip xu-m|=1+|m|>s_4$. Now let $P$ be a tetrahedron. Its spanned planes are its four facet planes
$H_1,\dots,H_4$. Since $H_i$ contains a vertex, $|m_i|\le1$; and any three facet planes have a common point in
$\ball^3$, the vertex they share.

\emph{Normalization.} Relabel so that $|\ip{u_1}{u_2}|\le|\ip{u_i}{u_j}|$ for all $i\ne j$, $|m_1|\ge|m_2|$ and
$|m_3|\ge|m_4|$. Replacing $(u_i,m_i)$ by $(-u_i,-m_i)$ does not
change $H_i$, and an orthogonal map $g$ fixes $\ball^3$ and sends $\{\ip yu=m\}$ to $\{\ip y{gu}=m\}$; neither changes
$\rho(P)$ or the common points of the planes in $\ball^3$. So we may apply, in order:
\begin{enumerate}[label=(\roman*),nosep,leftmargin=*]
  \item a sign change of $(u_1,m_1)$ so that $m_1\ge0$, and a rotation taking $u_1$ to $e_3=(0,0,1)$;
  \item sign changes of $(u_i,m_i)$, $i=2,3,4$, so that $u_2,u_3,u_4$ have nonnegative third coordinates;
  \item a rotation about $e_3$ after which $u_2$ has second coordinate $0$ and nonnegative first coordinate;
  \item if needed, $(y_1,y_2,y_3)\mapsto(y_1,-y_2,y_3)$, which fixes $e_3$, $u_2$, the offsets and the third
    coordinates, so that $u_3$ has nonnegative second coordinate.
\end{enumerate}
A unit vector with nonnegative third coordinate is $\operatorname{St}(a,b)=(2a,2b,1-a^2-b^2)/(1+a^2+b^2)$ for exactly
one $(a,b)$ with $a^2+b^2\le1$. So $P$ gives a point $p=(m_1,m_2,m_3,m_4,a_2,a_3,b_3,a_4,b_4)$ of the box
\[
  D=[0,1]\times[-1,1]^3\times[0,1]\times[-1,1]\times[0,1]\times[-1,1]^2,
\]
with $u_2=\operatorname{St}(a_2,0)$, $u_3=\operatorname{St}(a_3,b_3)$ and $u_4=\operatorname{St}(a_4,b_4)$. It satisfies:
\begin{itemize}[nosep]
  \item[(F)] For each set $L$ of three indices, the equations $\ip x{u_l}=m_l$ ($l\in L$) have a common solution
    $x\in\ball^3$.
  \item[(N)] $a_3^2+b_3^2\le1$ and $a_4^2+b_4^2\le1$.
  \item[(O1)] $|\ip{u_i}{u_j}|\ge\ip{u_1}{u_2}=(1-a_2^2)/(1+a_2^2)$ for all $i\ne j$.
  \item[(O2)] $m_1\ge|m_2|$.
  \item[(O3)] $|m_3|\ge|m_4|$.
\end{itemize}
Moreover $\rho(P)=\rho(p):=\max_{x\in\ball^3}\min_i|\ip x{u_i}-m_i|$. So it suffices to show $\rho(p)\ge s_4$ for every
$p\in D$ that satisfies (F), (N) and (O1)--(O3). Since boundary cases such as $a_2=1$, $m_1=0$, $a_3^2+b_3^2=1$
and equality in (O1)--(O3) occur, DOM, ORD and INF below discard a box only when a condition fails strictly at every
point of the closed box.

\emph{Boxes.} Let $Q\subset D$ be a closed box with centre $p^0$ and half-side lengths $h$. A superscript $0$ denotes a
quantity at $p^0$, and $h_{m_i}$, $h_{a_i}$, $h_{b_i}$ are the half-side lengths in the coordinates $m_i$, $a_i$,
$b_i$, with $b_2=h_{b_2}=0$. For $p\in Q$, $|m_i-m_i^0|\le h_{m_i}$ and $|u_i-u_i^0|\le r_i$, where $r_1=0$ and, for
$i=2,3,4$,
\[
  r_i=\frac{2\sqrt{h_{a_i}^2+h_{b_i}^2}}{1+\min_Qa_i^2+\min_Qb_i^2}.
\]
Indeed $\operatorname{St}$ is conformal, with $|d\operatorname{St}|=2|d(a,b)|/(1+a^2+b^2)$. Integrate along the segment
from $(a_i^0,b_i^0)$ to $(a_i,b_i)$, which lies in the projection of $Q$, has length at most
$\sqrt{h_{a_i}^2+h_{b_i}^2}$, and on which $a_i^2\ge\min_Qa_i^2$ and $b_i^2\ge\min_Qb_i^2$.

\emph{Tests.} A box $Q$ is \emph{certified} if one of the following holds.
\begin{itemize}[nosep]
  \item[DOM:] $\min_Qa_3^2+\min_Qb_3^2>1$, or the same for $(a_4,b_4)$.
  \item[ORD:] $|\ip{u_i^0}{u_j^0}|+r_i+r_j<(1-\bar a^2)/(1+\bar a^2)$ for some pair $\{i,j\}\ne\{1,2\}$, where
    $\bar a=\max_Qa_2$; or $\min_Q|m_2|>\max_Qm_1$; or $\max_Q|m_3|<\min_Q|m_4|$. For the first case, note that
    $\bigl||\ip uv|-|\ip{u^0}{v^0}|\bigr|\le|\ip{u-u^0}v|+|\ip{u^0}{v-v^0}|\le|u-u^0|+|v-v^0|$ for unit vectors, and
    that $(1-a^2)/(1+a^2)$ decreases on $[0,1]$.
  \item[INF:] for some set $L$ of three indices and some rationals $\xi_l$ ($l\in L$),
    $\sum_{l\in L}(\xi_lm_l^0-|\xi_l|h_{m_l})>|\sum_{l\in L}\xi_lu_l^0|+\sum_{l\in L}|\xi_l|r_l$. A common point $y\in\ball^3$ of the three planes would give
    $\sum\xi_lm_l=\ip y{\sum\xi_lu_l}\le|\sum\xi_lu_l|$, whereas
    $\sum\xi_lm_l\ge\sum(\xi_lm_l^0-|\xi_l|h_{m_l})>|\sum\xi_lu_l^0|+\sum|\xi_l|r_l\ge|\sum\xi_lu_l|$. One $\xi_l$ may
    vanish; then two of the planes have no common point in $\ball^3$.
  \item[WIT:] for some $x\in\ball^3$ with rational coordinates ($|x|\le1$ checked exactly),
    $|\ip x{u_i^0}-m_i^0|-h_{m_i}-|x|r_i\ge s_4$ for $i=1,\dots,4$. Then $\dist(x,H_i)\ge s_4$ for all $i$ on $Q$, since $|\ip x{u_i}-m_i|\ge|\ip x{u_i^0}-m_i^0|-|x|\,|u_i-u_i^0|-|m_i-m_i^0|$; so $\rho\ge s_4$ on $Q$.
  \item[WIN:] $\max_Q|m_i|\le\frac35$ for all $i$, and there is a labelling $(\iota,\zeta)$ as in
    Lemma~\ref{lem:caps}, fixed for the whole box, such that for every $k\in\Z_8$ and $j\in\{k+1,k+2\}$ there are
    $\gamma,\gamma'\ge0$ with
    \[
      \gamma(\tau_k^0-\tilde h_k-\tilde r_k)+\gamma'(\tau_{k+3}^0-\tilde h_{k+3}-\tilde r_{k+3})-|c_j^0-\gamma c_k^0-\gamma'c_{k+3}^0|
      \ \ge\ \tau_j^0+\tilde h_j+\tilde r_j .
    \]
    Here $c_k=\zeta_ku_{\iota(k)}$ and $\tau_k=s_4+\zeta_km_{\iota(k)}$ as in Lemma~\ref{lem:caps}, $c_k^0,\tau_k^0$ are
    their values at $p^0$, $\tilde h_k=h_{m_{\iota(k)}}$ and $\tilde r_k=r_{\iota(k)}$; since $K=4$, the indices $k+K-1$
    and $k+1,\dots,k+K-2$ of~\eqref{eq:caps-G} are $k+3$ and $k+1,k+2$. Since $\tau_k\ge \tau_k^0-\tilde h_k$,
    $\tau_j\le \tau_j^0+\tilde h_j$ and
    $|c_j-\gamma c_k-\gamma'c_{k+3}|\le|c_j^0-\gamma c_k^0-\gamma'c_{k+3}^0|+\tilde r_j+\gamma\tilde r_k+\gamma'\tilde r_{k+3}$,
    condition~\eqref{eq:caps-G} then holds at every point of $Q$, with the same $\gamma,\gamma'$. Since $\frac35$ is
    admissible by Lemma~\ref{lem:W}(b), so is $\max_i|m_i|$, and Lemma~\ref{lem:caps} gives $\rho\ge s_4$ on $Q$.
\end{itemize}

\emph{The computation.} The program bisects $D$ at exact dyadic midpoints (coordinates in $2^{-50}\Z$) until every box
is certified. To guarantee termination, a box with all sides below $2^{-30}$ is never split; an uncertified box of
that size would make the run fail. No box with all sides below $2^{-5}$ needed splitting. Floating-point arithmetic only chooses the
coordinate to bisect, which test to try, and the test's data ($x$, $\xi$, the labelling and $\gamma,\gamma'$). Every test
is then checked in exact rational arithmetic (Python integers and fractions). Since $p^0$ is dyadic and
$\operatorname{St}$ is a rational map, the $u_i^0$, $m_i^0$ and $h$ are rational. The only irrational quantities are
$s_4$ and the Euclidean norms: in $r_i$, in INF and WIN, and $|x|$ in WIT. Each one is replaced by a rational upper or
lower bound, chosen so that the rational inequality implies the real one; for $s_4$ the two bounds are less than
$10^{-30}$ apart. A proposal that fails the exact check leads to a further bisection. The certified boxes are the
leaves of the bisection tree of $D$, so they cover $D$, with disjoint interiors.

\emph{The run} (not needed for the proof). Its bisection tree has $27\,066\,615$ nodes, of which
$13\,533\,308$ are leaves, that is, certified boxes (DOM $137\,686$, ORD $2\,272\,016$, INF $2\,923\,504$, WIT $8\,131\,320$, WIN $68\,782$). As
consistency checks, there is one more leaf than splits, and the exact leaf volumes add up to the volume of $D$. It took
about 40 minutes on four cores. A second, independently written exact checker (with a sharper radius bound for
$\operatorname{St}$), which shares the floating-point proposal code but with a different bisection, also certifies
all of $D$ ($13\,372\,144$ certified boxes). Programs and logs are in
\href{https://github.com/michael-werman/planks/tree/63f2fc15b878109ff65953890578860f6b1b9ed7/certificates/lambda3_four}{\nolinkurl{certificates/lambda3_four/}};
the log of the main run records the SHA-256 hashes of its script and of the modules it imports, and that of the
second checker the hash of its script.

\emph{Conclusion.} Every $p\in D$ satisfying (F), (N) and (O1)--(O3) lies in a certified box, which is not a DOM, ORD
or INF box, since these exclude the whole closed box. So $p$ lies in a WIT or WIN box, and $\rho(p)\ge s_4$. With Corollary~\ref{cor:simplex}, $\lambda_3(4)=\sin(\pi/8)$.\qed
\section{The grid construction for flats}\label{app:flats}

We use the notation of Section~\ref{sec:flats}.

\emph{Idea.} By Lemma~\ref{lem:B-lemma2-flats}(ii) and~(iii), clusters near $E_0$ give limiting flats
$E_0\oplus\R(0,w)$, whose covering radius is governed by how well the lines $\R w\subset\R^m$ approximate every line
of $\R^m$. We cover these lines by $m$ charts and give each chart a block of $j+1$ groups of $M^{m-1}$ points. A
transversal of a block (one point from each group) spans a $j$-flat whose $w$ is a sum with one term from each group.
With group $l$ supplying base-$M$ digit $l$, these sums run over a grid of step about $2M^{-(j+1)}$ in
the chart (Lemma~\ref{lem:chart-sumset}). So $n_M=m(j+1)M^{m-1}$ points give lines within angle of order
$n_M^{-(j+1)/(m-1)}$ of every line of $\R^m$, the order of Theorem~\ref{thm:flats}(a), since $m-1=d-j$.

\emph{Charts.} Let $\mathcal S$ be the cyclic shift of coordinates of $\R^m$. For $i=0,\dots,m-1$, \emph{chart} $i$
consists of the lines $\R\,\mathcal S^i(x',x_m)$ with $(x',x_m)\in\R^{m-1}\times\R$, $x_m>0$ and $|x_h|\le x_m$ for
$h<m$; the \emph{chart coordinate} of such a line is $x'/x_m\in[-1,1]^{m-1}$. Every line through $0$ lies in some chart:
move a coordinate of largest absolute value to the last place and make it positive.

\begin{lemma}[Chart sumset]\label{lem:chart-sumset}
For integers $j\ge1$, $m\ge2$, $M\ge2$ let $\Gamma_M=\{0,\dots,M-1\}^{m-1}$, $\nu=(M^{j+1}-1)/2$ (a half-integer if $M$ is
even) and $X=\{k-\nu:0\le k<M^{j+1}\}$. In $\R^m=\R^{m-1}\times\R$, with $\mathbf 1=(1,\dots,1)\in\R^{m-1}$, let
$\mathcal B_0=\{(g-\nu\mathbf 1,\nu):g\in\Gamma_M\}$ and $\mathcal B_l=\{(M^lg,0):g\in\Gamma_M\}$ ($1\le l\le j$). Then
$\mathcal B_0+\dots+\mathcal B_j=\{(\xi,\nu):\xi\in X^{m-1}\}$, and each $p\in[-1,1]^{m-1}$ has some $\xi\in X^{m-1}$
with $|p-\xi/\nu|\le\sqrt{m-1}/(2\nu)$.
\end{lemma}

\begin{proof}
For $b_0=(g_0-\nu\mathbf1,\nu)$ and $b_l=(M^lg_l,0)$, $g_l\in\Gamma_M$, $\sum_lb_l=(g_0+Mg_1+\dots+M^jg_j-\nu\mathbf1,\nu)$.
By base-$M$ expansion, in each coordinate $g_0+Mg_1+\dots+M^jg_j$ runs exactly over the integers $0\le k<M^{j+1}$,
independently of the other coordinates. Since $2\nu=M^{j+1}-1$, $X/\nu$ is the grid of step $1/\nu$ from $-1$ to $1$, so
some $\xi\in X^{m-1}$ has $|p_h-\xi_h/\nu|\le1/(2\nu)$ for all $h$.
\end{proof}

\begin{proposition}\label{prop:flats-constr}
Let $\Omega$, $j$, $m$ and $R_j(\Omega)$ be as in Section~\ref{sec:flats}, let $M\ge2$ be an integer, and put
$n_M=m(j+1)M^{m-1}$ and $\vartheta_M=\sqrt{m-1}/(M^{j+1}-1)$. Then
$\lambda^{(j)}_\Omega(n_M)\le R_j(\Omega)\,\vartheta_M$.
\end{proposition}

\begin{proof}
\emph{Reduction to the ball.} Fix $o\in\inter\Omega$ and a $(j-1)$-dimensional linear subspace $E$, and let $V$, $r_0$,
$\Psi$ and $\Omega'$ be as in Section~\ref{sec:flats}. For $0<s\le s_*$, with $s_*$ chosen below, we find sets
$P_s\subset\ball^d$ of at most $n_M$ points with
$\limsup_{s\to0}\rho_{\Omega',j}(P_s)\le R_{E_0}(\Omega')\,\vartheta_M$.

\emph{The points.} Let $t_l=\eta(l,l^2,\dots,l^{j-1})\in\R^{j-1}$ and $c_l=1/\prod_{l'\ne l}(l-l')$
($0\le l,l'\le j$), with $\eta>0$ fixed below. The $t_l$ affinely span $\R^{j-1}$ (Vandermonde), and
$\sum_lc_l=\sum_lc_lt_l=0$, since $\sum_lc_lf(l)$ is the $j$th divided difference of $f$, which vanishes for polynomials
of degree below $j$. With $\Gamma_M$, $\nu$, $X$, $\mathcal B_l$ as in Lemma~\ref{lem:chart-sumset}, $P_s$ has $m$ blocks
$i=0,\dots,m-1$ (one per chart) of $j+1$ groups $l=0,\dots,j$; group $l$ of block $i$ is the set of points
$\bigl(t_l,s\mathcal S^ib/c_l\bigr)$, $b\in\mathcal B_l$. Choose $\eta$ with all $|t_l|<1$ (no condition if $j=1$) and
then $s_*>0$ so that for $0<s\le s_*$ all points lie in $\ball^d$; some of them may coincide.

\emph{Transversals.} One point from each group of block $i$, with $b_l\in\mathcal B_l$, gives a transversal $T$. Let
$\mathcal I$ be the set of all transversals of all blocks. Each $T\in\mathcal I$ plays the role of $F$ in
Lemma~\ref{lem:B-lemma2-flats}(iii) (we write $w_T$ for $w_F$), with $a_l=\mathcal S^ib_l/c_l$, so
$w_T=\mathcal S^i\sum_lb_l$. By Lemma~\ref{lem:chart-sumset}, the $w_T$ of block $i$ are exactly the
$\mathcal S^i(\xi,\nu)$, $\xi\in X^{m-1}$. So $w_T\ne0$, since $\nu>0$, and $T$ spans a flat of $\mathcal F_j(P_s)$
by Lemma~\ref{lem:B-lemma2-flats}(i).

\emph{$\sin\phi_*\le\vartheta_M$.} Recall
$\phi_*=\max_{v\in\Sph^{m-1}}\min_{T\in\mathcal I}\angle(v,\R w_T)$ from Lemma~\ref{lem:B-lemma2-flats}(iii). Let
$v\in\Sph^{m-1}$. For some $i$ and some sign, $u=\pm \mathcal S^{-i}v$ has $|u_h|\le u_m$ for $h<m$, so
$u_m=\max_h|u_h|>0$, and $u$ is a positive multiple of $q=(p,1)$ with $p\in[-1,1]^{m-1}$. Take $\xi$ as in
Lemma~\ref{lem:chart-sumset} and $q'=(\xi/\nu,1)$. Since $|q|\ge1$ and $2\nu=M^{j+1}-1$,
$\sin\angle(v,\R \mathcal S^iq')=\sin\angle(q,\R q')=\dist(q,\R q')/|q|\le|q-q'|\le\sqrt{m-1}/(2\nu)=\vartheta_M$, and
$\mathcal S^iq'$ is a positive multiple of one of the $w_T$. Since $\sin$ is increasing on $[0,\pi/2]$, this gives
$\sin\phi_*\le\vartheta_M$.

\emph{Covering.} The transversal flats form a subfamily of $\mathcal F_j(P_s)$, and enlarging a family does not increase
its covering radius; so by Lemma~\ref{lem:B-lemma2-flats}(iii)
$\limsup_{s\to0}\rho_{\Omega',j}(P_s)\le R_{E_0}(\Omega')\sin\phi_*\le R_{E_0}(\Omega')\,\vartheta_M$. A transversal is
affinely independent, so $|\Psi(P_s)|=|P_s|\ge j+1$; also $\Psi(P_s)\subset\Omega$. Since $\lambda^{(j)}_\Omega$ is
nonincreasing, $\lambda^{(j)}_\Omega(n_M)\le\lambda^{(j)}_\Omega(|P_s|)\le\rho_{\Omega,j}(\Psi(P_s))=r_0\rho_{\Omega',j}(P_s)$
for $0<s\le s_*$. Hence
$\lambda^{(j)}_\Omega(n_M)\le r_0\limsup_{s\to0}\rho_{\Omega',j}(P_s)\le R_{o,E}(\Omega)\,\vartheta_M$, since
$r_0R_{E_0}(\Omega')=R_{o,E}(\Omega)$, and we take the
infimum over $o$ and $E$.
\end{proof}
\section*{A note on the use of AI}

This paper was prepared with  help from Claude (Anthropic).

\section*{Statements and Declarations}

\paragraph{Funding.} The author received no specific funding for this work.

\paragraph{Competing interests.} The author has no competing interests to declare.

\paragraph{Data and code availability.} No external datasets were used. The certificates, scripts and
floating-point experiments described in Section~\ref{sec:comp} (with parameters, logs and file hashes), and the scripts
behind the exact values in Table~\ref{tab:ball} (\nolinkurl{experiments/ball_constants/}), are available in the
repository \url{https://github.com/michael-werman/planks}; Section~\ref{sec:comp} links them at commit \texttt{63f2fc1}.

{\raggedright
}

\end{document}

%% file: fig_clump.tex
\begin{tikzpicture}[scale=1.25]
  \draw[gray!55, line width=0.35pt] (2.888,0.514) -- (0.511,1.872);
  \draw[gray!55, line width=0.35pt] (2.472,1.076) -- (0.214,-1.895);
  \draw[gray!55, line width=0.35pt] (2.353,1.178) -- (1.926,-1.457);
  \draw[gray!55, line width=0.35pt] (2.715,0.809) -- (-2.189,1.299);
  \draw[gray!55, line width=0.35pt] (0.924,1.808) -- (0.364,-1.886);
  \draw[gray!55, line width=0.35pt] (0.827,1.826) -- (2.138,-1.333);
  \draw[gray!55, line width=0.35pt] (1.302,1.712) -- (-2.397,1.143);
  \draw[gray!55, line width=0.35pt] (-0.205,-1.896) -- (2.806,-0.673);
  \draw[gray!55, line width=0.35pt] (0.557,-1.867) -- (-1.871,1.485);
  \draw[gray!55, line width=0.35pt] (2.327,-1.199) -- (-1.986,1.424);
  \draw[blue!70!black, line width=0.7pt] (-2.951,-0.340) -- (2.622,0.923);
  \draw[blue!70!black, line width=0.7pt] (-2.675,-0.860) -- (1.076,1.774);
  \draw[blue!70!black, line width=0.7pt] (-2.560,0.990) -- (0.632,-1.857);
  \draw[blue!70!black, line width=0.7pt] (-2.923,0.427) -- (2.421,-1.122);
  \draw[blue!70!black, line width=0.7pt] (-1.096,-1.769) -- (-1.758,1.540);
  \draw[line width=0.7pt] (0,0) ellipse (3.0 and 1.9);
  \draw[dashed, line width=0.6pt] (-1.25,0.3) circle (0.75);
  \fill (2.3,0.85) circle (1.7pt);
  \fill (0.9,1.65) circle (1.7pt);
  \fill (0.4,-1.65) circle (1.7pt);
  \fill (2.0,-1.0) circle (1.7pt);
  \fill (-1.7,1.25) circle (1.7pt);
  \fill[blue!70!black] (-1.45,0.0) circle (2.2pt);
  \node[font=\small, text=blue!70!black, fill=white, inner sep=1pt] at (-1.77,-0.18) {$X_1$};
  \filldraw[fill=white, line width=0.6pt] (-1.25,0.3) circle (1.8pt);
  \node[font=\small, fill=white, inner sep=1pt] at (-1.25,0.55) {$z$};
  \draw[line width=0.4pt] (-1.25,0.3) -- (-0.5,0.3);
  \node[font=\small, fill=white, inner sep=1pt] at (-0.3,0.25) {$\eps$};
  \node[font=\small] at (2.65,1.6) {$\Omega$};
\end{tikzpicture}